\documentclass[11pt]{amsart}

\usepackage{graphicx}
\usepackage{amssymb}
\usepackage{amsmath}
\usepackage{mathtools}
\usepackage[letterpaper,hcentering,textwidth=170mm,top=20mm,bottom=20mm,footskip=9mm]{geometry}
\usepackage{color}
\usepackage{bm}
\usepackage{booktabs}
\usepackage{enumitem}
\usepackage[hypertexnames=false]{hyperref}
\usepackage{float}
\hypersetup{colorlinks=true,linkcolor=blue,citecolor=blue,urlcolor=blue,
  pdftitle={A variational formulation of the hierarchical Poincar\'e--Steklov method},
  pdfauthor={Per-Gunnar Martinsson and Mats G. Larson}}

\newcommand{\vct}[1]{\bm{#1}}
\newcommand{\mtx}[1]{\pmb{\mathsf{#1}}}

\newtheorem{thm}{Theorem}[section]
\newtheorem{lemma}[thm]{Lemma}
\newtheorem{prop}[thm]{Proposition}

\numberwithin{figure}{section}
\numberwithin{table}{section}
\theoremstyle{definition}

\numberwithin{definition}{section}

\newcommand{\calL}{\mathcal{L}}

\newcommand{\calE}{\mathcal{E}}

\newcommand{\calT}{\mathcal{T}}
\newcommand{\calV}{\mathcal{V}}
\newcommand{\RR}{\mathbb{R}}

\newcommand{\PP}{\mathbb{P}}

\newcommand{\dd}{\mathrm{d}}

\newcommand{\sci}[2]{#1\cdot10^{#2}}

\newcommand{\norm}[1]{\left\|#1\right\|}
\newcommand{\abs}[1]{\left|#1\right|}
\newcommand{\seminorm}[1]{\left|#1\right|}

\newcommand{\diag}{\operatorname{diag}}

\begin{document}

\begin{center}
{\large\textsc{A variational formulation of the hierarchical Poincar\'e--Steklov method}}\\[2mm]
Per-Gunnar Martinsson\footnote{University of Texas at Austin, USA} \&
Mats G.~Larson\footnote{University of Ume{\aa}, Sweden}

\vspace{3mm}

\begin{minipage}{0.85\textwidth}
\textsc{Abstract:}
A variational formulation of the hierarchical Poincar\'e--Steklov (HPS) method for second-order elliptic boundary value problems in two dimensions is introduced.
Variational HPS (vHPS) retains local spectral collocation and hierarchical elimination, but replaces pointwise flux equilibrium by energy pairings of the local discrete harmonic extensions.
For symmetric coercive problems, if the local collocation problems are uniquely solvable, the global trace matrix is symmetric positive definite after imposing the Dirichlet data, and remains so under hierarchical elimination.
The conforming ``closed-edge'' formulation retains shared corner unknowns and yields the best approximation in energy among the admissible fields generated by the local collocation solves.
The ``lifted open-edge'' formulation removes independent corner unknowns to preserve the block structure of corner-free classical HPS.
For scalar-diffusion problems with smooth coefficients and solutions on tensor-product rectangular meshes of the unit square, we prove convergence of order $h^q$ in energy and $h^{q+1}$ in $L^2$ at fixed degree, where $q$ is the degree of the independent edge data. The leaf degree is $p=q$ for the closed-edge formulation and $p=q+2$ for the lifted formulation.
For Poisson problems, the closed-edge $L^2$ convergence order is one (for even $q$) or two (for odd $q$) higher than that established for certain classical HPS discretizations at the same leaf degree.
Numerical experiments show stable behavior at degrees $q=20$ and higher, and typically lower rounding-error floors than classical HPS on problems with nonidentical leaves.
For the Helmholtz problems tested, both variational methods often attain a prescribed accuracy on coarser meshes than classical HPS.
Compression experiments indicate that both formulations retain the rank structure exploited by accelerated HPS solvers.
Experiments on triangular patches illustrate the geometric flexibility of the coupling and the potential for local refinement.
\end{minipage}

\end{center}

\section{Introduction}

The hierarchical Poincar\'e--Steklov (HPS) method is a family of high-order direct solvers for elliptic boundary value problems. A domain is divided into small patches, local solution operators are constructed by spectral collocation, and the patches are coupled through their boundary data. The global system is posed on the mesh skeleton, the union of the patch boundaries. Hierarchical elimination of the interface unknowns produces a direct solver that can be reused for different boundary data and body loads. This combination of high-order local approximation and direct solution has proved effective for smooth variable-coefficient problems and for highly oscillatory Helmholtz problems~\cite{2012_spectralcomposite,2013_martinsson_DtN_linearcomplexity,2013_martinsson_ItI,2016_martinsson_HPS_3D,2019_martinsson_fast_direct_solvers}.

The aim of this paper is to place this computational strategy on a variational foundation. We retain the local spectral collocation solves and replace the pointwise interface equations of classical HPS by an equation defined through the energy of the local solutions. The resulting \emph{variational HPS} (vHPS) method inherits the symmetry and, for coercive problems, the positive definiteness of the continuous problem. It retains the boundary-operator structure used by HPS direct solvers, while providing a direct route to stability and convergence analysis.

\subsection{Variational Poincar\'e--Steklov coupling}

Classical HPS builds local Dirichlet-to-Neumann (DtN) maps by solving the PDE at interior collocation nodes and evaluating normal fluxes at boundary nodes. Neighboring patches are joined by requiring continuity of the solution and pointwise equilibrium of these fluxes. The discrete interface equation does not in general inherit the symmetry or positive definiteness of the continuous problem, even in the coercive case.

The starting point for vHPS is the energy representation of the DtN map. On a patch $\Omega_\tau$ (with index $\tau$), let $H_\tau\lambda$ denote the exact solution of the homogeneous local PDE with Dirichlet trace $\lambda$, let $\calT_\tau\lambda$ be its outward normal flux (the conormal derivative), and let $a_\tau$ be the local energy form. Green's identity gives
\begin{equation}
\label{eq:intro_dtn_energy}
 \langle\calT_\tau\lambda,\mu\rangle_{\partial\Omega_\tau}
 =a_\tau(H_\tau\lambda,H_\tau\mu).
\end{equation}
While classical HPS constructs a discrete DtN map by approximating the normal fluxes, vHPS discretizes the right-hand side of~\eqref{eq:intro_dtn_energy} directly, using harmonic extensions computed by spectral collocation.

Let $H_\tau^{\rm col}$ be the local harmonic extension obtained by spectral collocation on the patch $\Omega_\tau$. For the conforming formulation, let $\lambda_h$ and $\mu_h$ be trial and test traces on the mesh skeleton. With their restrictions to patch boundaries implicit and with $\mathcal I_h$ denoting the set of patch indices, define
\begin{equation}
\label{eq:intro_skel_form}
 s_h(\lambda_h,\mu_h)
 =\sum_{\tau\in\mathcal I_h}
 a_\tau(H_\tau^{\rm col}\lambda_h,H_\tau^{\rm col}\mu_h).
\end{equation}
For a trace that vanishes on the physical boundary, the local extensions join to a function $H_h^{\rm col}\lambda_h\in H^1_0(\Omega)$. Its global energy is exactly the skeleton energy:
\[
 s_h(\lambda_h,\lambda_h)
 =a(H_h^{\rm col}\lambda_h,H_h^{\rm col}\lambda_h)
 =\norm{H_h^{\rm col}\lambda_h}_a^2.
\]
Once the local solution maps are well defined, coercivity of the continuous problem gives stability of the skeleton equation. In Section~\ref{sec:stability}, we show that the computed solution is the best approximation in the energy norm among the admissible fields generated by the local collocation solves.

For both trace formulations developed below, the global coefficient matrix inherits the symmetry of the energy form. For coercive problems, the matrix is positive definite after imposing the Dirichlet data, provided that the local collocation problems are uniquely solvable. All merges can then be executed using Cholesky factorization. The spectral condition number of each elimination block is bounded by that of the global skeleton matrix (Proposition~\ref{prop:spd_merges}).

The variational coupling does not require pointwise evaluation of normal fluxes
at patch boundaries: derivatives of the local solutions enter the coupling only
through the energy integral.

\subsection{Closed-edge and lifted formulations}

The \emph{closed-edge} formulation uses continuous polynomial traces on closed edges, including their endpoints. Values at a mesh vertex are shared by all incident patches, so the local extensions form a globally conforming field. This formulation provides the simplest setting for the analysis. With local tensor-product polynomials of degree $p$ in each coordinate, the degree $q$ of the independent edge data equals the \emph{leaf degree} $p$.

The \emph{lifted open-edge} formulation (hereafter the lifted formulation) uses as its independent unknowns the values at $q+1$ Gauss--Legendre nodes on each edge, with $q=p-2$. A local lifting constructs a continuous trace of degree $p$ around the boundary of each patch, to which we apply the same collocation extension and energy form as in the closed-edge method. The lifting preserves the Gauss values, so although the lifted traces may differ between these nodes on a shared edge, their jump is orthogonal to polynomials of degree at most $q-1$. The energy of the nonconforming field is defined by summing the patch energies. As we show in Sections~\ref{sec:stability} and~\ref{sec:lifted}, the two formulations attain the same convergence orders at equal trace degree $q$, but the lifted formulation requires a leaf degree two higher. The resulting system has the same number of unknowns and block sparsity pattern as corner-free classical HPS at equal leaf degree. This organization is particularly attractive for an extension to three dimensions, where placing the unknowns exclusively on open faces, rather than also on edges and corners, simplifies the structure of accelerated direct solvers.

\subsection{Relation to spectral elements and other trace methods}

The closed-edge formulation is closely related to statically condensed spectral element methods~\cite{patera_1984,maday_patera_1989,2007_canouto_spectral}. Static condensation of a spectral element discretization eliminates the interior unknowns of each element and leaves a variational system on its boundary traces. That system has the form~\eqref{eq:intro_skel_form}, with the local collocation extension replaced by a local Galerkin extension. The methods differ in the choice of local solver: the Galerkin extension satisfies the local weak equations, whereas the vHPS extension satisfies the PDE at the interior collocation nodes. Section~\ref{sec:closed} shows that the difference between the two skeleton forms is quadratic in the difference between the local extensions, and identifies a quadrature-based setting in which the two constructions coincide.

Hierarchical merging of boundary operators in vHPS is algebraically equivalent to multifrontal elimination of the assembled skeleton matrix with the corresponding elimination ordering. On rectangular meshes this is a nested-dissection ordering. In Section~\ref{sec:numerics} we compare the HPS hierarchy with a general-purpose sparse direct solver.

Classical HPS belongs to the broader family of multidomain spectral collocation and patching methods~\cite{orszag_1980,funaro_1988,2003_pfeiffer_spectralmultidomain}. Convergence results for such methods~\cite{funaro_1986,funaro_1988,fdez_munin_munoz_1999} do not directly cover the fixed-degree, many-patch regime studied here.
Methods that combine collocation in the interior of each element with Galerkin
equations for the unknowns shared between elements were introduced
for two-point boundary value problems~\cite{dunn_wheeler_1976} and for Poisson's
equation on the unit square~\cite{diaz_1979}, with optimal orders of convergence
in $L^2$ and $H^1$. There the Galerkin equations are tested against piecewise
linear functions; in vHPS the test functions are the collocation extensions
themselves, which yields the symmetric form~\eqref{eq:intro_skel_form}.
For the Poisson problem, the recent work~\cite{2026_martinsson_HPS_proof} proves the rate $O(h^{2\lfloor p/2\rfloor})$ in both energy and $L^2$ for a closely related strong-form collocation scheme on Chebyshev points that retains vertex unknowns, and the optimal rates $h^p$ in energy and $h^{p+1}$ in $L^2$ for the corresponding Gauss scheme. Classical HPS with Chebyshev nodes (HPS-Cheb) exhibits the paired rate in the experiments of Section~\ref{sec:num_rates}.

The lifted formulation is related to Crouzeix--Raviart-type nonconforming finite element methods~\cite{1973_crouzeix_raviart}, where orthogonality of jumps across element boundaries is used to control the consistency error. Other related approaches include hybridized and HDG methods~\cite{cockburn_gopalakrishnan_lazarov_2009,nguyen_peraire_cockburn_2009}, which also reduce global coupling to a skeleton, and mortar methods~\cite{bernardi_maday_patera_1994}, which impose weak interface conditions. The ultraspherical spectral element method of Fortunato, Hale, and Townsend~\cite{2021_townsend_ultraspherical} uses an HPS-type hierarchy with functions represented by expansion coefficients.

\subsection{Main theoretical and numerical results}

\begin{itemize}[leftmargin=5mm,itemsep=2mm]
\item \textbf{Stability and convergence.}
For symmetric coercive problems, both formulations are stable, assuming that the local collocation problems are uniquely solvable. The conforming formulation additionally yields the best approximation in energy among the admissible fields generated by the local collocation solves. For smooth scalar-diffusion problems on tensor-product rectangular meshes of the unit square, we prove convergence of order $h^q$ in energy and $h^{q+1}$ in $L^2$ for both formulations. For the lifted method, the analysis controls the nonconforming consistency error using the orthogonality of the jumps. The closed-edge $L^2$ order is one or two orders higher than the classical Poisson rate quoted above. The estimates are for mesh refinement at fixed degree; we do not track the dependence of the constants on $p$.

\item \textbf{Accuracy and numerical stability.}
We compare the two vHPS formulations with classical HPS using Chebyshev and Gauss--Legendre edge nodes, using the same Chebyshev--Lobatto leaf grids and hierarchical solver organization. At equal leaf degree, the closed-edge method is often substantially more accurate than the classical methods. The lifted method is typically less accurate than HPS-Cheb on smooth coercive problems but often more accurate on Helmholtz problems. Both variational methods work well at leaf degrees as high as $p=30$ in our tests. On problems with nonidentical leaves, the rounding-error floors are typically about an order of magnitude lower than for classical HPS. The tests also examine the conditioning of the skeleton systems and the effect of replacing the collocation leaf solver by a Galerkin solver.

\item \textbf{Computational performance.}
At equal mesh size the variational methods are somewhat more expensive to build than classical HPS. For the zero-body-load timing experiments, the solve times and storage requirements are comparable. In the Helmholtz tests, the variational methods often attain a given accuracy on coarser meshes, which can offset the higher build cost. In one Helmholtz test with about 400 wavelengths across the domain and $p=20$, both variational methods attain a relative maximum error of about $2\times10^{-11}$ on a composite grid of 26 million points. Once the factorization has been constructed, a solve takes about two seconds on a standard desktop. A general-purpose sparse direct solver is often faster than our hierarchical elimination for the same variational skeleton system, but uses more memory in the reported comparisons.

\item \textbf{Rank structure and extensions.}
In the compression experiments, the Schur complements of both variational formulations exhibit rapid off-diagonal singular-value decay. The numerical ranks are moderately higher than for classical HPS but vary similarly with accuracy and separator size over the range tested. This suggests that the rank-structured acceleration of classical HPS~\cite{2013_martinsson_DtN_linearcomplexity} carries over to vHPS, although no accelerated implementation is developed here. Experiments with triangular patches illustrate the geometric flexibility of the variational coupling and the potential for local refinement. Both variational formulations work well for indefinite Helmholtz problems but, like classical HPS, can lose accuracy near Dirichlet resonances of intermediate boxes.
\end{itemize}

\subsection{Outline} Section~\ref{sec:model} states the model problem and notation. Section~\ref{sec:closed} defines the closed-edge formulation, and Section~\ref{sec:stability} proves its stability and convergence. Section~\ref{sec:lifted} develops and analyzes the lifted formulation. Section~\ref{sec:conditioning} describes hierarchical elimination, establishes positive definiteness of the merges for coercive problems, and discusses rank-structured acceleration. Section~\ref{sec:numerics} presents the numerical experiments, and Section~\ref{sec:discussion} gives an outlook. The appendices supply local collocation estimates and additional analysis and experiments.

\section{Model problem and notation}
\label{sec:model}

In this section we specify the class of boundary value problems considered and introduce the notation used in the variational formulations and their analysis.

Let $\Omega\subset\RR^2$ be a bounded polygonal domain. We consider the boundary value problem
\begin{equation}
\label{eq:model_problem}
 \left\{
 \begin{aligned}
 [\calL u](x)  &= g(x), && x\in\Omega,\\
 u(x)&=f(x), && x\in\partial\Omega,
 \end{aligned}
 \right.
\end{equation}
where $\calL$ is a self-adjoint second-order elliptic operator of the form
\begin{equation}
\label{eq:general_L}
 [\calL u](x)=-\nabla\cdot(A(x)\nabla u(x))+c(x)u(x).
\end{equation}
We assume that $A(x)$ is symmetric and uniformly positive definite and that $c(x)\ge0$: for some $a_0>0$,
\begin{equation}
\label{eq:coef_assump}
 A(x)=A(x)^T,
 \qquad
 \xi^T A(x)\xi\ge a_0\abs{\xi}^2
 \quad\forall \xi\in\RR^2.
\end{equation}
The coefficients are assumed sufficiently smooth for the arguments in which they are used; precise regularity assumptions are stated with the corresponding results.

For $u,v\in H^1(\Omega)$, define the energy bilinear form
\begin{equation}
\label{eq:global_energy}
 a(u,v)=\int_\Omega A\nabla u\cdot\nabla v\,\dd x
       +\int_\Omega c u v\,\dd x.
\end{equation}
We write $(u,v)$ for the $L^2(\Omega)$ inner product. The weak formulation of \eqref{eq:model_problem} is to find $u\in H^1(\Omega)$ with trace $f$ on $\partial\Omega$ such that
\[
 a(u,v)=(g,v)\qquad\forall v\in H_0^1(\Omega).
\]
Ellipticity and the Poincar\'e inequality imply that $a$ is coercive on $H_0^1(\Omega)$. We define
\begin{equation}
 \norm{v}_a:=\sqrt{a(v,v)},
\end{equation}
which gives a seminorm on $H^1(\Omega)$ and a norm on $H_0^1(\Omega)$.

Let $\mathcal{T}=\{\Omega_\tau:\tau\in\mathcal{I}\}$ denote a conforming partition of $\Omega$ into patches,
where $\mathcal{I}$ is an index set.
The patches are open polygons, and the closures of two distinct patches meet in a common edge, a common vertex, or not at all.
Let $h_\tau=\operatorname{diam}(\Omega_\tau)$, and set $h=\max_{\tau\in\mathcal{I}}h_\tau$. We refer to the union of the patch boundaries, including the physical boundary, as the mesh skeleton.
We use the term \emph{patch} or \emph{leaf} for a member of $\mathcal{T}$.
(In the HPS direct solver, the patches form the leaves of a hierarchical tree whose root corresponds to the full domain.)
When considering a family of partitions, we write \(\mathcal T_h\) and \(\mathcal I_h\) to make the dependence on the mesh size $h$ explicit.

For a patch $\Omega_\tau\in\mathcal{T}$, define the local energy form and seminorm
\begin{equation}
\label{eq:local_energy}
 a_\tau(u,v)=\int_{\Omega_\tau} A\nabla u\cdot\nabla v\,\dd x
       +\int_{\Omega_\tau} c u v\,\dd x,
 \qquad
 \norm{v}_{a,\tau}:=\sqrt{a_\tau(v,v)}.
\end{equation}
We write $(u,v)_\tau$ for the $L^2(\Omega_\tau)$ inner product. The local seminorm is a norm on $H_0^1(\Omega_\tau)$. Since the patches partition $\Omega$, for all $u,v\in H^1(\Omega)$,
\begin{equation}
\label{eq:energy_decomposition}
 a(u,v)=\sum_{\tau\in\mathcal{I}}a_\tau(u,v),
 \qquad
 (u,v)=\sum_{\tau\in\mathcal{I}}(u,v)_\tau,
\end{equation}
and in particular $\norm{v}_a^2=\sum_{\tau\in\mathcal{I}}\norm{v}_{a,\tau}^2$.

The variational formulation and the best-approximation result for the closed-edge method in Section~\ref{sec:galerkin_structure} apply to the general operator \eqref{eq:general_L}. For the convergence estimates we restrict attention to scalar diffusion,
\begin{equation}
\label{eq:scalar_diffusion_common}
 \calL u=-\nabla\cdot(a(x)\nabla u)+c(x)u,
 \qquad
 0<a_0\le a(x)\le a_1,
 \qquad
 c(x)\ge0,
\end{equation}
that is, $A(x)=a(x)I$. There we take $\Omega=(0,1)^2$ with tensor-product rectangular meshes of bounded aspect ratio. Each patch in these meshes is an axis-aligned affine image of the reference square $\widehat K=(-1,1)^2$. The full assumptions for the convergence estimates are stated in Section~\ref{sec:convergence_setting}. The numerical experiments also include matrix-valued coefficients, more general geometries, and indefinite Helmholtz problems. For Helmholtz problems, where $c<0$, the algebraic construction is unchanged, but the coercive energy arguments do not apply.

Two polynomial degrees appear throughout. The \emph{leaf degree} $p$ is the local polynomial degree in each coordinate direction on a rectangular patch. The \emph{trace degree} $q$ is the degree of the independent polynomial data on each edge of the mesh skeleton. In the closed-edge formulation of Sections~\ref{sec:closed} and~\ref{sec:stability} the two coincide, $q=p$, and only $p$ is used. In the lifted formulation of Section~\ref{sec:lifted}, $q=p-2$, while the continuous trace produced by the lifting has degree $p$. In our convergence analysis, convergence rates are governed by the trace degree $q$.

\section{The conforming closed-edge vHPS discretization}
\label{sec:closed}

We first develop the conforming closed-edge formulation of vHPS, both in terms of functions and in matrix form. The node layout is that of the original HPS scheme~\cite{2012_spectralcomposite}, with the corner nodes retained. The lifted formulation of Section~\ref{sec:lifted} modifies the trace representation to recover the block structure of corner-free classical HPS.

\subsection{Variational representation of the DtN operator}

Consider a patch $\Omega_\tau$. Let
\[
 H_\tau:H^{1/2}(\partial\Omega_\tau)\longrightarrow H^1(\Omega_\tau)
\]
be the exact harmonic extension operator: $H_\tau\lambda$ solves $\calL(H_\tau\lambda)=0$ with boundary trace $\lambda$. The associated Dirichlet-to-Neumann (DtN) operator is
\[
 \calT_\tau:H^{1/2}(\partial\Omega_\tau)\longrightarrow H^{-1/2}(\partial\Omega_\tau),
 \qquad
 \calT_\tau\lambda=n\cdot A\nabla(H_\tau\lambda)\big|_{\partial\Omega_\tau},
\]
where $n$ is the outward unit normal and the conormal derivative is understood in the weak sense. Green's identity and the homogeneous PDE give
\[
 \langle\calT_\tau\lambda,\mu\rangle_{\partial\Omega_\tau}
 =a_\tau(H_\tau\lambda,H_\tau\mu),
\]
where the brackets denote the duality pairing between $H^{-1/2}(\partial\Omega_\tau)$ and $H^{1/2}(\partial\Omega_\tau)$. This is the identity~\eqref{eq:intro_dtn_energy} that motivates vHPS. Classical HPS approximates the DtN map by evaluating the normal fluxes of local collocation solutions; vHPS instead evaluates the energy pairing of these solutions.

\subsection{Local collocation solves}

Fix the leaf degree $p\ge 1$; in this section and the next the trace degree equals $p$. On an axis-aligned rectangular patch $\Omega_\tau$, let
\begin{equation}
 Q_p(\Omega_\tau)=\{\mbox{polynomials of degree at most $p$ in each coordinate}\}.
\end{equation}
The closed-edge trace space is
\begin{equation}
 M_p(\partial\Omega_\tau)=\gamma(Q_p(\Omega_\tau)),
\end{equation}
where $\gamma$ denotes the boundary trace. The edge polynomials share their endpoint values at each corner of the patch. The trace may be represented by nodal values or modal coefficients.

We use tensor-product collocation grids with $p+1$ nodes in each coordinate direction, including the endpoints, and matching nodes along shared edges. We number the distinct nodes of the composite grid globally and let $x_i$ denote the node with index $i$. Let $J_\tau^{\rm int}$ denote the indices of the $(p-1)^2$ interior nodes of patch $\Omega_\tau$. The convergence analysis below uses Chebyshev--Lobatto nodes.

Given $\lambda_\tau\in M_p(\partial\Omega_\tau)$, the local collocation harmonic extension $H_\tau^{\rm col}\lambda_\tau\in Q_p(\Omega_\tau)$ is defined by
\begin{equation}
\label{eq:local_H_collocation}
 \gamma(H_\tau^{\rm col}\lambda_\tau)=\lambda_\tau,
 \qquad
 \calL(H_\tau^{\rm col}\lambda_\tau)(x_i)=0,
 \quad i\in J_\tau^{\rm int}.
\end{equation}
Similarly, the local zero-boundary particular solution $w_{\tau,g}^{\rm col}\in Q_p(\Omega_\tau)$ is defined by
\begin{equation}
\label{eq:particular}
 \gamma(w_{\tau,g}^{\rm col})=0,
 \qquad
 \calL w_{\tau,g}^{\rm col}(x_i)=g(x_i),
 \quad i\in J_\tau^{\rm int}.
\end{equation}
We assume that these local collocation problems are uniquely solvable. Appendix~\ref{app:local} verifies this in the rectangular convergence setting of Section~\ref{sec:convergence_setting}. By linearity, the local polynomial solution with trace $\lambda_\tau$ and body load $g$ is
\[
 u_\tau=H_\tau^{\rm col}\lambda_\tau+w_{\tau,g}^{\rm col}.
\]

\subsection{The variational skeleton equation}

Define the conforming polynomial space
\begin{equation}
 V_h^p=\{v\in H^1(\Omega): v|_{\Omega_\tau}\in Q_p(\Omega_\tau)\mbox{ for every }\tau\in\mathcal{I}_h\}.
\end{equation}
Let $\widetilde M_h$ be the space of traces of functions in $V_h^p$ on the mesh skeleton. An interior edge carries a single polynomial trace, and the value at a vertex is shared by all incident patches. Let $I_h^{\partial}f$ denote the interpolation of the Dirichlet data into the trace space on $\partial\Omega$. The trial and test spaces are
\begin{align}
 M_h^f&=\{\lambda_h\in\widetilde M_h:\lambda_h=I_h^{\partial}f\mbox{ on }\partial\Omega\},\\
 M_{h,0}&=\{\mu_h\in\widetilde M_h:\mu_h=0\mbox{ on }\partial\Omega\}.
\end{align}
Thus the physical boundary condition is imposed directly in the skeleton space.

For $\lambda_h\in\widetilde M_h$, write $\lambda_{h,\tau}=\lambda_h|_{\partial\Omega_\tau}$ and define the global collocation extension and particular field by
\begin{align}
 (H_h^{\rm col}\lambda_h)|_{\Omega_\tau}&=H_\tau^{\rm col}\lambda_{h,\tau},\\
 w_g^{\rm col}|_{\Omega_\tau}&=w_{\tau,g}^{\rm col}.
\end{align}
Both fields belong to $V_h^p$: the extensions have matching traces and the particular field vanishes on all patch boundaries.

Motivated by the variational representation of the DtN operator, we define the skeleton bilinear form and right-hand side by
\begin{align}
\label{eq:skeleton_form}
 s_h(\lambda_h,\mu_h)
 &=\sum_{\tau\in\mathcal I_h}
 a_\tau(H_\tau^{\rm col}\lambda_{h,\tau},H_\tau^{\rm col}\mu_{h,\tau})\\[-1mm]
 &\hspace{0pt}=a(H_h^{\rm col}\lambda_h,H_h^{\rm col}\mu_h),\notag\\
\label{eq:skeleton_rhs}
 F_h(\mu_h)
 &=\sum_{\tau\in\mathcal I_h}
 \left[(g,H_\tau^{\rm col}\mu_{h,\tau})_\tau
 -a_\tau(w_{\tau,g}^{\rm col},H_\tau^{\rm col}\mu_{h,\tau})\right]\\[-1mm]
 &\hspace{0pt}=(g,H_h^{\rm col}\mu_h)-a(w_g^{\rm col},H_h^{\rm col}\mu_h).\notag
\end{align}
The equalities with the global forms follow from~\eqref{eq:energy_decomposition}. The skeleton problem is to find $\lambda_h\in M_h^f$ such that
\begin{equation}
\label{eq:skeleton_problem}
 s_h(\lambda_h,\mu_h)=F_h(\mu_h)
 \quad\forall\mu_h\in M_{h,0}.
\end{equation}
The approximation is then reconstructed by
\begin{equation}
\label{eq:reconstruction}
 u_h|_{\Omega_\tau}=H_\tau^{\rm col}\lambda_{h,\tau}+w_{\tau,g}^{\rm col}.
\end{equation}

\subsection{Matrix formulation}

Let $\vct{d}_\tau$ be the vector of trace degrees of freedom on $\partial\Omega_\tau$. The matrix $\mtx{S}_\tau$ represents $H_\tau^{\rm col}$ in the chosen coordinates, and $\vct{w}_\tau$ represents $w_{\tau,g}^{\rm col}$. The local solution is represented by
\begin{equation}
\label{eq:local_matrix_solve}
 \vct{u}_\tau=\mtx{S}_\tau\vct{d}_\tau+\vct{w}_\tau.
\end{equation}
In the nodal implementation, $\vct{d}_\tau$ contains the $n_{\rm tr}=4p$ distinct boundary values, and $\vct{u}_\tau$ contains the $n_{\rm loc}=(p+1)^2$ values at all local nodes. Thus $\mtx{S}_\tau\in\RR^{n_{\rm loc}\times n_{\rm tr}}$.

Let $\mtx{K}_\tau\in\RR^{n_{\rm loc}\times n_{\rm loc}}$ be the local energy matrix and $\vct{g}_\tau\in\RR^{n_{\rm loc}}$ the local load vector. For the local Lagrange basis $\{\ell_i\}_{i=1}^{n_{\rm loc}}$, indexed in the same order as the entries of $\vct{u}_\tau$, their entries are $(\mtx{K}_\tau)_{ij}=a_\tau(\ell_i,\ell_j)$ and $(\vct{g}_\tau)_i=(g,\ell_i)_\tau$. In particular, $\vct{g}_\tau$ is not the vector of point samples of $g$ used in the collocation solve. In the numerical experiments, the integrals defining these entries are evaluated by Gaussian quadrature.

The local contributions to the skeleton matrix and right-hand side are
\begin{align}
\label{eq:local_skel_matrix}
 \mtx{A}_\tau&=\mtx{S}_\tau^T\mtx{K}_\tau\mtx{S}_\tau,\\
\label{eq:local_skel_rhs}
 \vct{b}_\tau&=\mtx{S}_\tau^T\vct{g}_\tau-\mtx{S}_\tau^T\mtx{K}_\tau\vct{w}_\tau.
\end{align}
Here $\mtx{A}_\tau\in\RR^{n_{\rm tr}\times n_{\rm tr}}$ is the discrete weak DtN matrix. For the operator~\eqref{eq:general_L} under the assumptions of Section~\ref{sec:model}, it is symmetric positive semidefinite. For pure diffusion ($c=0$), the constant trace spans its null space.

The matrix $\mtx{A}_\tau$ is not in general a mass-weighted version of the nodal DtN matrix of classical HPS. For sufficiently smooth functions $v,w$ on the patch, integration by parts gives
\begin{equation}
\label{eq:local_green_residual}
 a_\tau(v,w)=\int_{\partial\Omega_\tau}(n\cdot A\nabla v)w\,\dd s
             +\int_{\Omega_\tau}(\calL v)w\,\dd x.
\end{equation}
For a collocation extension $v=H_\tau^{\rm col}\lambda_\tau$, the residual $\calL v$ vanishes at the interior collocation nodes but not in general throughout the patch, so the volume term in~\eqref{eq:local_green_residual} does not vanish.

Enumerate the degrees of freedom on the mesh skeleton separately from the composite grid nodes, and let $\vct{d}$ be the global trace vector. Let $J_\tau$ be the local-to-global index vector for the trace degrees of freedom on patch $\Omega_\tau$, ordered so that $\vct{d}_\tau=\vct{d}(J_\tau)$. Starting with zero arrays, the assembly is
\[
 \mtx{A}(J_\tau,J_\tau)\leftarrow\mtx{A}(J_\tau,J_\tau)+\mtx{A}_\tau,
 \qquad
 \vct{b}(J_\tau)\leftarrow\vct{b}(J_\tau)+\vct{b}_\tau.
\]
These formulas also apply in other nodal or modal representations with consistent trace coordinates and index vectors. Partition $\vct{d}$ into unknowns on the interior skeleton and prescribed values on the physical boundary, denoted by $\vct{d}_{\rm int}$ and $\vct{d}_{\rm bnd}$, respectively. The linear system to be solved is
\begin{equation}
\label{eq:global_skel_matrix}
 \mtx{A}_{\rm int,int}\vct{d}_{\rm int}
 =\vct{b}_{\rm int}-\mtx{A}_{\rm int,bnd}\vct{d}_{\rm bnd}.
\end{equation}
For the coercive problems considered here, the coefficient matrix $\mtx{A}_{\rm int}:=\mtx{A}_{\rm int,int}$ is symmetric positive definite, as shown in Section~\ref{sec:stability}.

\subsection{Relation to spectral element methods}
\label{sec:sem}

The closed-edge method is closely related to the spectral element method~\cite{patera_1984,maday_patera_1989,2007_canouto_spectral}, which uses the Galerkin formulation in $V_h^p$. Static condensation of the interior degrees of freedom gives a skeleton equation of the form~\eqref{eq:skeleton_problem}, with the collocation extension and particular solution replaced by their local Galerkin counterparts. The Galerkin extension $H_\tau^{\rm Gal}\lambda\in Q_p(\Omega_\tau)$ satisfies
\[
 \gamma(H_\tau^{\rm Gal}\lambda)=\lambda,
 \qquad a_\tau(H_\tau^{\rm Gal}\lambda,b)=0
 \quad\forall b\in Q_p(\Omega_\tau)\cap H_0^1(\Omega_\tau).
\]
Its local skeleton matrix $\mtx{A}_\tau^{\rm Gal}$ is the Schur complement of the interior block of $\mtx{K}_\tau$.

Set $D_\tau\lambda=H_\tau^{\rm col}\lambda-H_\tau^{\rm Gal}\lambda$. Since $D_\tau\lambda$ has zero boundary trace, Galerkin orthogonality gives
\[
 a_\tau(H_\tau^{\rm col}\lambda,H_\tau^{\rm col}\mu)
 =a_\tau(H_\tau^{\rm Gal}\lambda,H_\tau^{\rm Gal}\mu)
 +a_\tau(D_\tau\lambda,D_\tau\mu).
\]
In the same coordinates, with $\mtx{D}_\tau$ representing $D_\tau$ and $\mtx{A}_\tau^{\rm col}=\mtx{A}_\tau$, this reads
\begin{equation}
\label{eq:sem_correction}
 \mtx{A}_\tau^{\rm col}=\mtx{A}_\tau^{\rm Gal}+\mtx{D}_\tau^T\mtx{K}_\tau\mtx{D}_\tau.
\end{equation}
For coercive problems the correction is positive semidefinite; the difference between the skeleton forms is quadratic in the difference between the local extensions.

The collocation and Galerkin constructions coincide in one classical setting. Suppose that the coefficients are constant, the patches are rectangles, and the Legendre--Gauss--Lobatto nodes serve both as the collocation grid and as the quadrature rule for all energy forms and load functionals, in vHPS as well as in the spectral element method. Then the interior Galerkin equations are the collocation equations scaled by the quadrature weights~\cite[Sec.~3.8.2]{canuto_hussaini_quarteroni_zang_2006}, and vHPS reduces to the statically condensed spectral element method with numerical integration.

For the Chebyshev grids and exactly evaluated energy forms considered here, the two extensions do not in general coincide. The body-load term $a_\tau(w_{\tau,g}^{\rm col},H_\tau^{\rm col}\mu_{h,\tau})$ in~\eqref{eq:skeleton_rhs}, which vanishes for a Galerkin extension, must be retained. Appendix~\ref{app:numerics} compares the collocation and Galerkin variants numerically.

\section{Stability and convergence of the closed-edge formulation}
\label{sec:stability}

In this section, we first use coercivity of the energy form to establish stability and best approximation for the closed-edge formulation, assuming that the local collocation problems are uniquely solvable. We then prove convergence in energy and in $L^2$, using the results of Appendix~\ref{app:local}, where we establish local solvability on sufficiently small rectangular patches and derive estimates for the local approximation error. Throughout the analysis in Sections~\ref{sec:stability} and~\ref{sec:lifted}, we assume that the energy form and load functional are evaluated exactly.

\subsection{Well-posedness} We first show that the skeleton problem is well posed and identify the norm in which it is stable.

\begin{lemma}[Well-posedness]
\label{lem:skeleton_coercivity}
Assume that the local collocation problems are uniquely solvable. Then $s_h$ is symmetric positive definite on $M_{h,0}$, and the skeleton problem \eqref{eq:skeleton_problem} has a unique solution.
\end{lemma}

\begin{proof}
Symmetry follows from that of the energy form. By \eqref{eq:skeleton_form},
\[
 s_h(\mu_h,\mu_h)=\norm{H_h^{\rm col}\mu_h}_a^2.
\]
For $\mu_h\in M_{h,0}$, the extension $H_h^{\rm col}\mu_h$ belongs to $H^1_0(\Omega)$, so zero energy implies that the extension, and hence its skeleton trace $\mu_h$, is zero. Positive definiteness gives unique solvability of the finite-dimensional system after the prescribed Dirichlet data have been imposed.
\end{proof}

The proof identifies the norm in which the skeleton equation is stable. With
\begin{equation}
\label{eq:skeleton_norm}
 \norm{\mu_h}_{S,h}:=\norm{H_h^{\rm col}\mu_h}_a,
\end{equation}
which is a norm on $M_{h,0}$, the form $s_h$ is coercive and bounded with constant one: for all $\lambda_h,\mu_h\in M_{h,0}$,
\[
 s_h(\mu_h,\mu_h)=\norm{\mu_h}_{S,h}^2,
 \qquad
 |s_h(\lambda_h,\mu_h)|\le\norm{\lambda_h}_{S,h}\norm{\mu_h}_{S,h}.
\]
With the Dirichlet data fixed, a perturbation $\delta F_h$ of the right-hand side produces a change $\delta\lambda_h$ in the solution satisfying
\[
 \norm{\delta\lambda_h}_{S,h}
 \le \sup_{\substack{\mu_h\in M_{h,0}\\\norm{\mu_h}_{S,h}\le 1}}|\delta F_h(\mu_h)|.
\]
This follows by testing the perturbed equation minus the original equation with $\delta\lambda_h$.

\subsection{Galerkin structure and best approximation}
\label{sec:galerkin_structure}

Let
\begin{align}
\label{eq:Vcol}
 \calV_h^{\rm col}&=\{H_h^{\rm col}\mu_h:\mu_h\in M_{h,0}\}\subset H^1_0(\Omega),\\
\label{eq:Ucol}
 \mathcal U_h^f&=\{H_h^{\rm col}\lambda_h+w_g^{\rm col}:\lambda_h\in M_h^f\}\subset H^1(\Omega).
\end{align}
The set $\mathcal U_h^f$ is an affine space: for any $v_0\in\mathcal U_h^f$ we have $\mathcal U_h^f=v_0+\calV_h^{\rm col}$. Using the global forms of $s_h$ and $F_h$ in \eqref{eq:skeleton_form} and \eqref{eq:skeleton_rhs}, we find that the skeleton problem \eqref{eq:skeleton_problem} with reconstruction \eqref{eq:reconstruction} is equivalent to the following Galerkin problem: find $u_h\in\mathcal U_h^f$ such that
\begin{equation}
\label{eq:galerkin_form}
 a(u_h,v_h)=(g,v_h)
 \qquad \forall v_h\in\calV_h^{\rm col}.
\end{equation}

\begin{thm}[Galerkin orthogonality and best approximation]
\label{thm:best_approx}
Assume that the local collocation problems are uniquely solvable. Let $u$ solve \eqref{eq:model_problem}, and let $u_h$ be the closed-edge vHPS solution. Then
\begin{equation}
\label{eq:closed_edge_exact_orthogonality}
 a(u-u_h,v_h)=0
 \qquad \forall v_h\in\calV_h^{\rm col},
\end{equation}
and $u_h$ is the unique minimizer of the energy error over $\mathcal U_h^f$:
\begin{equation}
\label{eq:best_approx}
 \norm{u-u_h}_a=\min_{v\in\mathcal U_h^f}\norm{u-v}_a.
\end{equation}
\end{thm}

\begin{proof}
Since $\calV_h^{\rm col}\subset H^1_0(\Omega)$, the weak formulation of \eqref{eq:model_problem} gives $a(u,v_h)=(g,v_h)$ for every $v_h\in\calV_h^{\rm col}$. Subtracting \eqref{eq:galerkin_form} gives \eqref{eq:closed_edge_exact_orthogonality}. For any $v\in\mathcal U_h^f$ we have $u_h-v\in\calV_h^{\rm col}$, and orthogonality therefore gives
\[
 \norm{u-v}_a^2=\norm{u-u_h}_a^2+\norm{u_h-v}_a^2.
\]
This proves best approximation. Equality requires $\norm{u_h-v}_a=0$; since $u_h-v\in H^1_0(\Omega)$, we have $u_h=v$.
\end{proof}

The closed-edge method is thus a Ritz--Galerkin method on the affine space $\mathcal U_h^f$, with approximation constant one. The result holds also for interpolated Dirichlet data, when the error $u-u_h$ need not vanish on the physical boundary.

For constant coefficients on rectangular patches, the energy form can be evaluated exactly by tensor-product Gauss quadrature. For smooth variable coefficients and loads, the analysis of numerical integration in finite element methods (see, e.g., Ciarlet~\cite[Section~4.1]{ciarlet_1978}) provides a starting point for estimating quadrature errors in vHPS. We do not pursue these estimates here.

\subsection{Setting and energy convergence}
\label{sec:convergence_setting}

For the convergence estimates in Sections~\ref{sec:stability} and~\ref{sec:lifted}, we use the scalar-diffusion model \eqref{eq:scalar_diffusion_common} on $\Omega=(0,1)^2$, with $a,c\in C^\infty(\overline\Omega)$, $a\ge a_0>0$, and $c\ge0$. The partitions are tensor-product meshes of axis-aligned rectangles, without hanging nodes. If $\ell_{\tau,1},\ell_{\tau,2}$ are the side lengths of $\Omega_\tau$, we assume
\begin{equation}
\label{eq:mesh_assumptions}
 C_{\rm ar}^{-1}\le\frac{\ell_{\tau,1}}{\ell_{\tau,2}}\le C_{\rm ar},
\end{equation}
with a fixed constant $C_{\rm ar}\ge1$. Comparing patches in the same row or column shows that the ratio of any two grid spacings in the same direction is at most $C_{\rm ar}^2$. Thus the meshes are quasi-uniform,
\begin{equation}
\label{eq:mesh_quasi_uniform}
 C_{\rm ar}^{-2}h\le h_\tau\le h,
\end{equation}
and there are $O(h^{-2})$ patches and edges.

We fix the leaf degree $p\ge2$, use Chebyshev--Lobatto collocation and boundary interpolation, and take $h\le h_0$, where $h_0$ is the threshold for local solvability in Appendix~\ref{app:local}. We assume that $u\in C^2(\overline\Omega)$, so that the PDE can be evaluated pointwise. Additional regularity assumptions are stated in the individual convergence theorems. Constants may depend on $p$, the coefficients, and $C_{\rm ar}$, but not on $h$. We do not track the dependence of the constants or of $h_0$ on $p$, nor do we seek minimal regularity assumptions. The estimates concern mesh refinement at fixed degree, rather than increasing $p$ on a fixed mesh.

\begin{thm}[Energy convergence]
\label{thm:energy}
In the setting above, let $u\in W^{p+1,\infty}(\Omega)$ solve \eqref{eq:model_problem}, and let $u_h$ be the closed-edge vHPS solution. Then
\begin{equation}
\label{eq:energy_estimate}
 \norm{u-u_h}_a
 \le C h^p\norm{u}_{W^{p+1,\infty}(\Omega)}.
\end{equation}
\end{thm}

\begin{proof}
Define $u_h^*$ by $u_h^*|_{\Omega_\tau}=R_\tau u$, where $R_\tau u$ is the local collocation reconstruction of Appendix~\ref{app:local}. It solves the collocation equations with body load $g=\calL u$ and with the interpolated exact trace as boundary data. The traces agree on shared edges, and the trace on $\partial\Omega$ is $I_h^\partial f$, so $u_h^*\in\mathcal U_h^f$. The local estimate \eqref{eq:local_reconstruction_winf_appendix} gives
\[
 \norm{u-u_h^*}_{a,\tau}
 \le C h_\tau^{p+1}\norm{u}_{W^{p+1,\infty}(\Omega_\tau)}.
\]
Since $|\Omega_\tau|\asymp h_\tau^2$, we have $\sum_\tau h_\tau^2\le C|\Omega|$. By Theorem~\ref{thm:best_approx},
\begin{align*}
 \norm{u-u_h}_a^2
 &\le\norm{u-u_h^*}_a^2
 \le C\sum_\tau h_\tau^{2p+2}\norm{u}_{W^{p+1,\infty}(\Omega_\tau)}^2\\
 &\le C h^{2p}\norm{u}_{W^{p+1,\infty}(\Omega)}^2.\qedhere
\end{align*}
\end{proof}

\subsection{\texorpdfstring{$L^2$}{L2} convergence}
\label{sec:l2_estimate}

To establish convergence of order $h^{p+1}$ in $L^2$, we use an Aubin--Nitsche argument. The key step is to approximate the dual solution to first order in energy by a function in $\calV_h^{\rm col}$.

Let $V_{h,1}\subset H^1_0(\Omega)$ be the conforming bilinear finite element space on the rectangular mesh, and let $I_h^1$ be its nodal interpolation operator. Define $\mathcal C_h:V_{h,1}\to\calV_h^{\rm col}$ by
\[
 (\mathcal C_h v_1)|_{\Omega_\tau}=H_\tau^{\rm col}(v_1|_{\partial\Omega_\tau}).
\]
Thus $\mathcal C_h v_1$ has the same skeleton trace as $v_1$ and is collocation-harmonic in each patch.

\begin{lemma}[First-order approximation of the dual solution]
\label{lem:dual_low_order_approx}
Under the assumptions of Section~\ref{sec:convergence_setting}, for every $z\in H^2(\Omega)\cap H^1_0(\Omega)$,
\begin{equation}
\label{eq:dual_low_order_approx}
 \norm{z-\mathcal C_h I_h^1 z}_a
 \le C h\norm{z}_{H^2(\Omega)}.
\end{equation}
\end{lemma}

\begin{proof}
Set $v_1=I_h^1z$ and split $z-\mathcal C_hv_1=(z-v_1)+(v_1-\mathcal C_hv_1)$. Standard bilinear interpolation estimates~\cite[Theorems 3.1.5--3.1.6]{ciarlet_1978} give
\[
 \norm{z-v_1}_a\le Ch\norm{z}_{H^2(\Omega)},
 \qquad \norm{v_1}_{H^1(\Omega)}\le C\norm{z}_{H^2(\Omega)}.
\]
On each patch, set $\delta_\tau=(\mathcal C_hv_1-v_1)|_{\Omega_\tau}\in Q_p(\Omega_\tau)\cap H^1_0(\Omega_\tau)$. At the interior collocation nodes, $\calL\delta_\tau=-\calL v_1$. Since $\Delta v_1=0$ on the patch, we have $\calL v_1=-\nabla a\cdot\nabla v_1+cv_1$. The local inverse estimate \eqref{eq:local_inverse_appendix}, the fixed number of collocation nodes per patch, and polynomial inverse inequalities on the rectangle give
\begin{align*}
 \norm{\delta_\tau}_{a,\tau}
 &\le Ch_\tau^2\max_{i\in J_\tau^{\rm int}}|\calL v_1(x_i)|\\
 &\le Ch_\tau^2\bigl(\norm{\nabla v_1}_{L^\infty(\Omega_\tau)}+\norm{v_1}_{L^\infty(\Omega_\tau)}\bigr)\\
 &\le Ch_\tau\norm{v_1}_{H^1(\Omega_\tau)}.
\end{align*}
Summing the squares over the patches gives
\[
 \norm{v_1-\mathcal C_hv_1}_a\le Ch\norm{v_1}_{H^1(\Omega)}\le Ch\norm{z}_{H^2(\Omega)}.
\]
The triangle inequality proves \eqref{eq:dual_low_order_approx}.
\end{proof}

For Poisson's equation, bilinear functions are already locally harmonic, so $\mathcal C_h I_h^1z=I_h^1z$ and the lemma reduces to the standard interpolation estimate.

The duality argument also uses $H^2$ regularity of the dual problem, which holds in the present setting: for smooth uniformly elliptic scalar coefficients on the square and $\phi\in L^2(\Omega)$, the solution of the homogeneous Dirichlet problem satisfies
\begin{equation}
\label{eq:h2_dual_regular_l2}
 \norm{z}_{H^2(\Omega)}\le C_{\rm reg}\norm{\phi}_{L^2(\Omega)},
 \qquad \calL z=\phi,\quad z|_{\partial\Omega}=0;
\end{equation}
see Grisvard~\cite[Chapter~3]{grisvard_1985}.

\begin{thm}[$L^2$ convergence]
\label{thm:l2}
Assume the hypotheses of Theorem~\ref{thm:energy}. Then the closed-edge vHPS solution satisfies
\begin{equation}
\label{eq:l2_estimate_new}
 \norm{u-u_h}_{L^2(\Omega)}
 \le C h^{p+1}\norm{u}_{W^{p+1,\infty}(\Omega)}.
\end{equation}
\end{thm}

\begin{proof}
Let $e=u-u_h$, and solve the dual problem $\calL z=e$ with $z=0$ on $\partial\Omega$. Since $e=f-I_h^\partial f$ on $\partial\Omega$, integration by parts gives
\begin{equation}
\label{eq:l2_duality_identity}
 \norm{e}_{L^2(\Omega)}^2
 =a(e,z)-\int_{\partial\Omega}(f-I_h^\partial f)\,a\,\partial_n z\,\dd s.
\end{equation}
By Galerkin orthogonality \eqref{eq:closed_edge_exact_orthogonality} and Lemma~\ref{lem:dual_low_order_approx},
\[
 |a(e,z)|=|a(e,z-\mathcal C_h I_h^1z)|
 \le Ch\norm{e}_a\norm{z}_{H^2(\Omega)}.
\]
The trace estimate $\norm{a\,\partial_n z}_{L^2(\partial\Omega)}\le C\norm{z}_{H^2(\Omega)}$ bounds the boundary term. Using \eqref{eq:h2_dual_regular_l2} and dividing by $\norm{e}_{L^2(\Omega)}$ (if nonzero), we obtain
\begin{equation}
\label{eq:l2_energy_boundary_bound}
 \norm{e}_{L^2(\Omega)}
 \le C\bigl(h\norm{e}_a+\norm{f-I_h^\partial f}_{L^2(\partial\Omega)}\bigr).
\end{equation}
The fixed-degree interpolation estimate on the boundary edges gives
\[
 \norm{f-I_h^\partial f}_{L^2(\partial\Omega)}
 \le Ch^{p+1}\norm{u}_{W^{p+1,\infty}(\Omega)}.
\]
Combining this with the energy estimate of Theorem~\ref{thm:energy} proves \eqref{eq:l2_estimate_new}.
\end{proof}

When the Dirichlet data are represented exactly in the trace space, in particular for homogeneous data, \eqref{eq:l2_energy_boundary_bound} reduces to $\norm{u-u_h}_{L^2(\Omega)}\le Ch\norm{u-u_h}_a$.

\section{The lifted open-edge formulation}
\label{sec:lifted}

\begin{figure}[H]
\centering
\begin{tabular}{ccc}
\textit{\small{The computational domain}}
&&
\textit{\small{Sparsity pattern of the skeleton matrix}}\\[2mm]
\raisebox{10mm}{\includegraphics[width=0.35\textwidth]{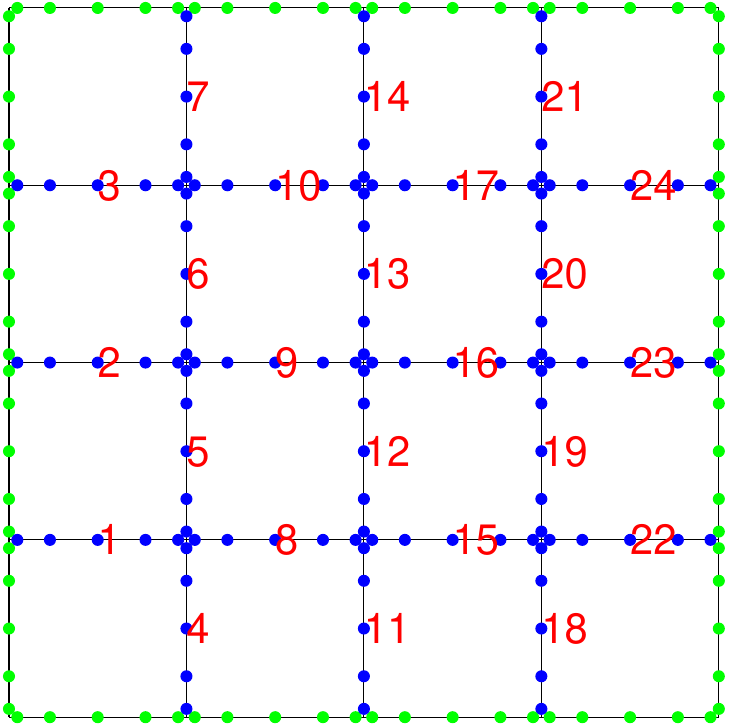}}
&\mbox{}\hspace{5mm}\mbox{}&
\includegraphics[width=0.45\textwidth]{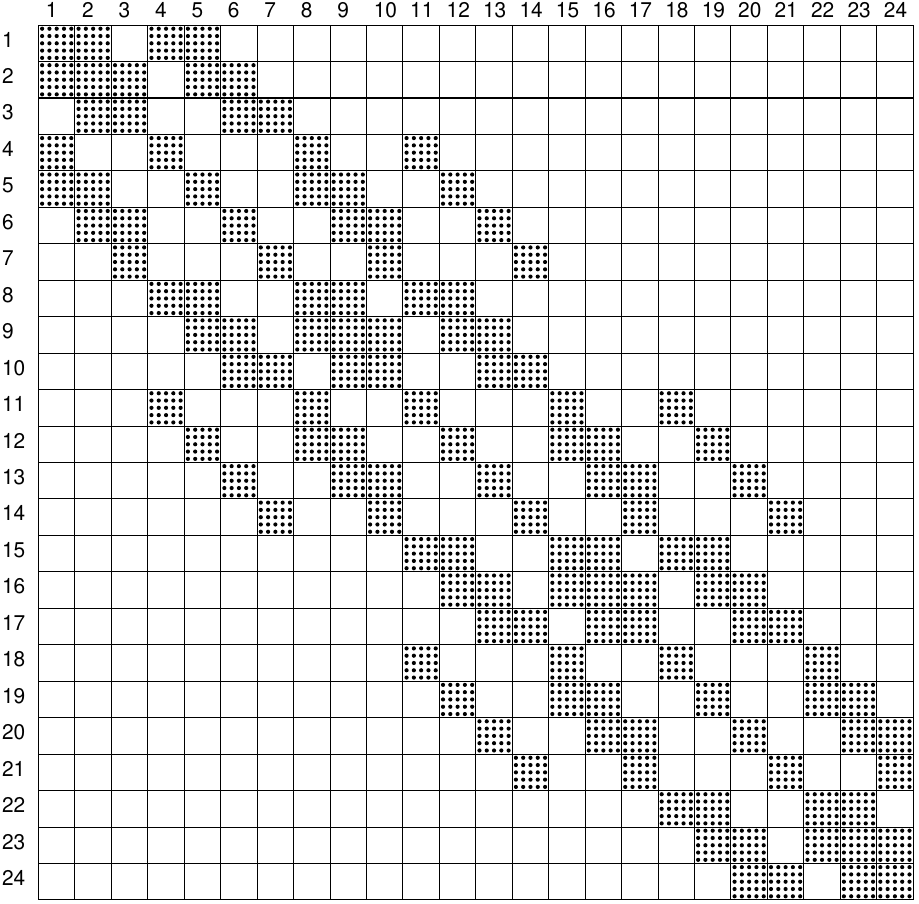}
\end{tabular}
\caption[Block structure of the lifted skeleton matrix]{Block structure of the lifted skeleton matrix for a $4\times4$ patch grid, with 5 Gauss--Legendre nodes on each edge ($q=4$). Left: the geometry. Dirichlet values are prescribed at the green nodes on physical boundary edges. The blue nodes are open-edge trace unknowns on interior edges. Right: the sparsity pattern of the resulting skeleton matrix. Each displayed block corresponds to one edge trace. An interior edge couples to itself and at most six neighboring edge blocks.}
\label{fig:block_structure}
\end{figure}

In the lifted formulation, the independent trace unknowns are associated with open edges, as in corner-free classical HPS. Each edge carries a block of $q+1$ unknowns, and each rectangular patch couples four such blocks. An interior edge therefore couples to itself and at most six neighboring edge blocks; see Figure~\ref{fig:block_structure}. In three dimensions, the corresponding organization by open faces, without independent edge or corner variables, is particularly attractive for accelerated direct solvers.

\subsection{The lifted skeleton equation}

Fix the trace degree $q\ge1$ and take the leaf degree to be $p=q+2$. On each open edge $e$, the independent data are a polynomial in $\PP_q(e)$, represented by its values at the $q+1$ Gauss--Legendre nodes. The local open-edge trace space is
\begin{equation}
 M_q^{\rm open}(\partial\Omega_\tau)=\bigoplus_{e\subset\partial\Omega_\tau}\PP_q(e).
\end{equation}
The edge polynomials need not agree at their endpoints. Let $M_h^{\rm open}$ be the global space of single-valued open-edge data on the mesh skeleton, and write $\lambda_{h,\tau}$ for the restriction of $\lambda_h\in M_h^{\rm open}$ to the edges of patch $\Omega_\tau$. We impose the Dirichlet data at the Gauss nodes on the physical boundary edges. The homogeneous test space $M_{h,0}^{\rm open}$ consists of open-edge traces that vanish at the Gauss nodes on the physical boundary.

\begin{figure}[H]
\centering
\begin{tabular}{ccc}
\textit{\small{Nodes in global system}}
&&
\textit{\small{Nodes used for local computation}}\\[2mm]
\includegraphics[width=35mm]{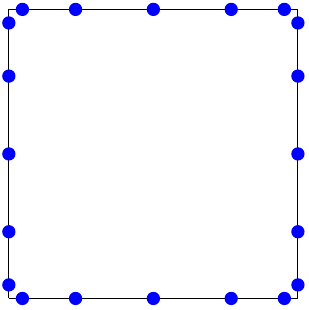}
&\mbox{}\hspace{5mm}\mbox{}&
\includegraphics[width=35mm]{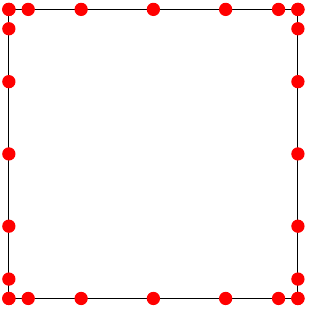}
\end{tabular}
\caption[Open-edge trace representation]{Open-edge trace representation on one square patch.
Left: the global unknowns live on open edges, tabulated here for $q=4$, resulting in $q+1=5$ Gauss--Legendre nodes on each edge. Right: the local lifting produces a continuous degree-$p$ boundary trace represented on a Chebyshev--Lobatto grid that includes the corner nodes. In the analysis and experiments we use $p=q+2$, so the example shown has $p+1=7$ Chebyshev--Lobatto nodes on each edge.}
\label{fig:open_edge_geometry}
\end{figure}

To use the local collocation solves of Section~\ref{sec:closed}, we introduce a linear lifting
\begin{equation}
\label{eq:lifting_def}
 E_\tau:M_q^{\rm open}(\partial\Omega_\tau)\longrightarrow M_p(\partial\Omega_\tau)
\end{equation}
that preserves the prescribed Gauss values on each edge. Thus the lifted trace is continuous around the boundary of a patch but need not agree with that of a neighboring patch between the Gauss nodes (Figure~\ref{fig:open_edge_geometry}). In Section~\ref{sec:mincorr_lifting} we explain the choice $p=q+2$ and construct a lifting.

Define the local and global lifted collocation extensions by
\begin{align*}
 H_{\tau,E}^{\rm col}\lambda_\tau&:=H_\tau^{\rm col}(E_\tau\lambda_\tau),\\
 (H_{E,h}^{\rm col}\lambda_h)|_{\Omega_\tau}&:=H_{\tau,E}^{\rm col}\lambda_{h,\tau}.
\end{align*}
The global extension is in general only patchwise $H^1$. For such fields, define the broken energy form and seminorm by
\begin{equation}
\label{eq:broken_energy}
 a_h(v,w):=\sum_{\tau\in\mathcal I_h}a_\tau(v|_{\Omega_\tau},w|_{\Omega_\tau}),
 \qquad \norm{v}_{a,h}:=\sqrt{a_h(v,v)}.
\end{equation}
For conforming fields these agree with $a$ and $\norm{\cdot}_a$. The lifted skeleton form and right-hand side are
\begin{align}
\label{eq:lifted_skel_form}
 s_h^{\rm lift}(\lambda_h,\mu_h)&=a_h(H_{E,h}^{\rm col}\lambda_h,H_{E,h}^{\rm col}\mu_h),\\
\label{eq:lifted_rhs}
 F_h^{\rm lift}(\mu_h)&=(g,H_{E,h}^{\rm col}\mu_h)-a_h(w_g^{\rm col},H_{E,h}^{\rm col}\mu_h),
\end{align}
where the particular field $w_g^{\rm col}$ is unchanged from the closed-edge formulation at the same leaf degree $p$. We seek $\lambda_h\in M_h^{\rm open}$ with the prescribed boundary data such that
\begin{equation}
\label{eq:lifted_skeleton_problem}
 s_h^{\rm lift}(\lambda_h,\mu_h)=F_h^{\rm lift}(\mu_h)
 \qquad\forall\mu_h\in M_{h,0}^{\rm open}.
\end{equation}
The approximation is then reconstructed as
\begin{equation}
\label{eq:lifted_reconstruction}
 u_h^E=H_{E,h}^{\rm col}\lambda_h+w_g^{\rm col}.
\end{equation}

\paragraph{Matrix formulation.}
Let $\mtx{E}_\tau\in\RR^{4p\times4(q+1)}$ represent the lifting in nodal trace coordinates. With the matrices of Section~\ref{sec:closed}, the lifted local solution operator, skeleton matrix, and load vector are
\begin{align*}
 \mtx{S}_{\tau,E}&=\mtx{S}_\tau\mtx{E}_\tau,\\
 \mtx{A}_{\tau,E}&=\mtx{S}_{\tau,E}^T\mtx{K}_\tau\mtx{S}_{\tau,E}
                 =\mtx{E}_\tau^T\mtx{A}_\tau\mtx{E}_\tau,\\
 \vct{b}_{\tau,E}&=\mtx{E}_\tau^T\vct{b}_\tau.
\end{align*}
Assembly and imposition of the Dirichlet data proceed as in Section~\ref{sec:closed}, now with local-to-global index vectors for the open-edge trace coordinates.

\subsection{Construction and properties of the lifting}
\label{sec:mincorr_lifting}

We construct the lifting $\widehat E$ on the reference square $\widehat K=(-1,1)^2$ and obtain $E_\tau$ by affine transformation. Given $\widehat\lambda\in M_q^{\rm open}(\partial\widehat K)$, denote its edge polynomials by $\widehat\lambda_e$.

\paragraph{Choice of leaf degree.}
The trace of a tensor-product polynomial of degree $p\ge1$ has $4p$ degrees of freedom, whereas the open-edge data have $4(q+1)$. Although these dimensions coincide when $p=q+1$, the sampling map is singular: the polynomial $P_{q+1}(x)P_{q+1}(y)$, where $P_{q+1}$ is the Legendre polynomial, has a nonzero trace that vanishes at every open-edge Gauss node. Thus arbitrary independent Gauss data cannot be lifted with $p=q+1$. The degree $p=q+2$ suffices: prescribe any four corner values and interpolate the $q+1$ Gauss values and the two endpoints on each edge by a polynomial of degree at most $p$. The four compatible edge polynomials are the trace of a member of $Q_p(\widehat K)$, as follows, for example, by transfinite interpolation. Thus $p=q+2$ is the smallest degree for which arbitrary open-edge Gauss data can be lifted, and the four remaining trace degrees of freedom are precisely the corner values. The open-edge representation thus requires a leaf degree two higher than the trace degree. The convergence rates proved below, $h^q$ in energy and $h^{q+1}$ in $L^2$, are those of the closed-edge formulation with the same trace degree; at equal leaf degree $p$ they are two orders lower.

\paragraph{Minimum-correction lifting.}
Let $x_{e,i}^G$, $i=1,\ldots,q+1$, be the Gauss nodes on edge $e$. The admissible traces form the affine space
\begin{equation}
\label{eq:affine_lift_space}
 \calV_p(\widehat\lambda)=\{\widehat\eta\in M_p(\partial\widehat K):
 \widehat\eta(x_{e,i}^G)=\widehat\lambda_e(x_{e,i}^G)\ \text{for all }e,i\}.
\end{equation}
In the numerical experiments we primarily use the lifting
\begin{equation}
\label{eq:mincorr_lift_def}
 \widehat E\widehat\lambda
 =\mathop{\rm argmin}_{\widehat\eta\in\calV_p(\widehat\lambda)}
 \sum_{e\subset\partial\widehat K}\int_e
 \left(\abs{\widehat\eta-\widehat\lambda_e}^2
 +\theta^2\abs{\partial_s(\widehat\eta-\widehat\lambda_e)}^2\right)\,\dd s.
\end{equation}
Here $s$ is arclength on the reference edge, and $\theta\ge0$ is a fixed, dimensionless parameter; the experiments of Section~\ref{sec:numerics} use $\theta=0.2$. For $\theta=0$ the correction is minimized in $L^2$; positive $\theta$ also penalizes its tangential derivative. The minimization can equivalently be carried out over the four corner values alone.

\begin{lemma}[Properties of the minimum-correction lifting]
\label{lem:mincorr_properties}
For fixed $q\ge1$, $p=q+2$, and $\theta\ge0$, the lifting \eqref{eq:mincorr_lift_def} is well defined, linear, and injective. It reproduces compatible degree-$q$ traces: if $\widehat\lambda$ consists of the edge restrictions of $\widehat\varphi\in Q_q(\widehat K)$, then
\begin{equation}
\label{eq:lifting_reproduces_Qq}
 \widehat E\widehat\lambda=\gamma(\widehat\varphi).
\end{equation}
\end{lemma}

\begin{proof}
The constraint space is nonempty, and the objective is strictly convex in the trace coefficients. The unique minimizer depends linearly on the data, as follows from the linear optimality system. Preservation of the Gauss values implies injectivity. For compatible data from $\widehat\varphi\in Q_q(\widehat K)$, the trace $\gamma(\widehat\varphi)$ is admissible and gives zero correction, proving \eqref{eq:lifting_reproduces_Qq}.
\end{proof}

Among fixed linear reference liftings into $M_p(\partial\widehat K)$, with $p=q+2$, the convergence analysis requires only preservation of the Gauss values and the reproduction property \eqref{eq:lifting_reproduces_Qq}. Boundedness follows from finite dimensionality. These conditions are also satisfied by a simpler lifting that takes the average of the two extrapolated edge values at each corner and then interpolates along each edge. Appendix~\ref{app:lifting_choices} compares this and other choices numerically.

\paragraph{Approximation properties.}
On a patch $\Omega_\tau$ of diameter $h_\tau$, use the scaled trace norm
\begin{equation}
\label{eq:scaled_trace_norm}
 \norm{\xi}_{1/2,\partial\Omega_\tau}^2
 :=\seminorm{\xi}_{H^{1/2}(\partial\Omega_\tau)}^2+h_\tau^{-1}\norm{\xi}_{L^2(\partial\Omega_\tau)}^2.
\end{equation}
For rectangles of bounded aspect ratio, this is equivalent to the $H^{1/2}(\partial\widehat K)$ norm of the pulled-back trace, with constants independent of $h_\tau$. Write $I_q^{\rm open}\gamma(u)$ for the degree-$q$ edge interpolants of the trace of $u$ at the Gauss nodes.

\begin{lemma}[Approximation by the lifted trace]
\label{lem:lifting_approx}
Let $\Omega_\tau$ be an axis-aligned rectangle with bounded aspect ratio, and let $E_\tau$ be obtained from a fixed linear reference lifting as above. For $u\in H^{q+1}(\Omega_\tau)$,
\begin{equation}
\label{eq:lifting_approx}
 \norm{\gamma(u)-E_\tau I_q^{\rm open}\gamma(u)}_{1/2,\partial\Omega_\tau}
 \le Ch_\tau^q\seminorm{u}_{H^{q+1}(\Omega_\tau)}.
\end{equation}
The constant depends on the reference lifting, the fixed degree, and the aspect-ratio bound, but not on $h_\tau$.
\end{lemma}

\begin{proof}
On the reference square the map $\widehat u\mapsto\gamma(\widehat u)-\widehat E\widehat I_q^{\rm open}\gamma(\widehat u)$ is bounded from $H^{q+1}(\widehat K)$ to $H^{1/2}(\partial\widehat K)$ by the trace theorem, Sobolev embedding ($q\ge1$), and boundedness of the reference lifting. It vanishes on $Q_q(\widehat K)$ by polynomial reproduction, and hence on all polynomials of total degree at most $q$. The Bramble--Hilbert lemma bounds its norm by $C\seminorm{\widehat u}_{H^{q+1}(\widehat K)}$. Scaling to the physical patch gives \eqref{eq:lifting_approx}.
\end{proof}

\subsection{Well-posedness and energy convergence}

As in the closed-edge formulation, positive definiteness follows from the energy representation once the local collocation problems are uniquely solvable. The proof must account for the nonconforming traces.

\begin{prop}[Well-posedness of lifted vHPS]
\label{prop:lifted_stability}
Assume that the local collocation problems are uniquely solvable and that the lifting preserves the Gauss values. Then $s_h^{\rm lift}$ is symmetric positive definite on $M_{h,0}^{\rm open}$, and the skeleton problem \eqref{eq:lifted_skeleton_problem} has a unique solution.
\end{prop}

\begin{proof}
Symmetry follows from that of $a_h$. If $s_h^{\rm lift}(\mu_h,\mu_h)=0$, the field $H_{E,h}^{\rm col}\mu_h$ has zero energy on each patch and is therefore patchwise constant. Since the lifting preserves the Gauss values, constants on adjacent patches agree. The homogeneous data on the physical boundary force these constants to be zero, and taking the traces at the Gauss nodes gives $\mu_h=0$. Positive definiteness gives unique solvability after the Dirichlet data are imposed.
\end{proof}

As in Section~\ref{sec:stability}, the skeleton form is bounded and coercive with constant one in the norm
\begin{equation}
\label{eq:lifted_skel_norm}
 \norm{\mu_h}_{S,E}:=\norm{H_{E,h}^{\rm col}\mu_h}_{a,h},\qquad \mu_h\in M_{h,0}^{\rm open}.
\end{equation}
The same right-hand side perturbation estimate applies. In what follows, we work directly with the corresponding broken energy seminorm of the extended fields. Write
\[
 \calV_{h,E}^{\rm col}=\{H_{E,h}^{\rm col}\mu_h:\mu_h\in M_{h,0}^{\rm open}\}.
\]
By \eqref{eq:lifted_skel_form}--\eqref{eq:lifted_reconstruction}, the lifted solution satisfies
\begin{equation}
\label{eq:lifted_galerkin_form}
 a_h(u_h^E,v_h)=(g,v_h)\qquad\forall v_h\in\calV_{h,E}^{\rm col}.
\end{equation}

We now adopt the convergence setting of Section~\ref{sec:convergence_setting}, with fixed $q\ge1$, $p=q+2$, and a fixed reference lifting satisfying the properties above. Unlike the closed-edge test functions, the fields in $\calV_{h,E}^{\rm col}$ may jump across patch boundaries and may have a nonzero trace between the Gauss nodes on the physical boundary.

\paragraph{Jumps and consistency.}
Let $\calE_h$ denote the set of all mesh edges, including the physical boundary edges. For an interior edge $e$ shared by patches $\Omega_{\tau^+}$ and $\Omega_{\tau^-}$, orient the unit normal $n_e$ from $\Omega_{\tau^+}$ to $\Omega_{\tau^-}$. For a patchwise $H^1$ field $v$, let $[v]_e$ denote the trace from $\Omega_{\tau^+}$ minus that from $\Omega_{\tau^-}$. On a physical boundary edge, use the outward normal and set $[v]_e$ equal to the one-sided trace. Write $\overline v_e=|e|^{-1}\int_e v\,\dd s$ for the mean of a trace on $e$.

For a side $e$ of a rectangular patch, the trace and Poincar\'e inequalities on the reference square give, after scaling,
\begin{equation}
\label{eq:trace_poincare}
 \norm{v-\overline v_e}_{L^2(e)}\le Ch_\tau^{1/2}\norm{\nabla v}_{L^2(\Omega_\tau)},
 \qquad v\in H^1(\Omega_\tau),
\end{equation}
with $C$ depending only on the aspect-ratio bound.

\begin{lemma}[Gauss orthogonality and jump stability]
\label{lem:lifted_jump_orthogonality}
For $v_h\in\calV_{h,E}^{\rm col}$,
\begin{equation}
\label{eq:jump_orthogonality}
 \int_e\rho[v_h]_e\,\dd s=0\qquad\forall\rho\in\PP_{q-1}(e),\quad e\in\calE_h,
\end{equation}
and
\begin{equation}
\label{eq:jump_stability}
 \sum_{e\in\calE_h}\norm{[v_h]_e}_{L^2(e)}^2\le Ch\norm{v_h}_{a,h}^2.
\end{equation}
Here $C$ depends only on the ellipticity and aspect-ratio bounds.
\end{lemma}

\begin{proof}
On every edge, $[v_h]_e\in\PP_{q+2}(e)$ vanishes at the $q+1$ Gauss nodes, by preservation of the common edge data (or the zero boundary data). The Gauss rule is exact for $\rho[v_h]_e$, whose degree is at most $(q-1)+(q+2)=2q+1$. Since all its samples vanish, \eqref{eq:jump_orthogonality} follows.

Taking $\rho=1$ shows that the two traces on an interior edge have the same mean, or that the one-sided trace on a boundary edge has mean zero. Subtract these means and apply \eqref{eq:trace_poincare} to each adjacent patch. The squared jump norm is bounded by $Ch$ times the sum of the squared gradient norms on the adjacent patches. Summing over edges and using ellipticity gives \eqref{eq:jump_stability}.
\end{proof}

Orthogonality of the jumps to polynomials of lower degree is a characteristic feature of Crouzeix--Raviart-type nonconforming finite elements~\cite{1973_crouzeix_raviart}. Here it follows directly from agreement at the Gauss nodes.

\begin{lemma}[Consistency]
\label{lem:lifted_consistency}
Let $u\in W^{q+1,\infty}(\Omega)$ solve \eqref{eq:model_problem} in the convergence setting above. Then
\begin{equation}
\label{eq:lifted_consistency_bound}
 \abs{(g,v_h)-a_h(u,v_h)}\le Ch^q\norm{u}_{W^{q+1,\infty}(\Omega)}\norm{v_h}_{a,h},
 \qquad v_h\in\calV_{h,E}^{\rm col}.
\end{equation}
\end{lemma}

\begin{proof}
Integrating by parts on each patch and using the continuity of the exact normal flux across interior edges gives
\[
 (g,v_h)-a_h(u,v_h)=-\sum_{e\in\calE_h}\int_e\psi_e[v_h]_e\,\dd s,
 \qquad \psi_e=a\nabla u\cdot n_e.
\]
By \eqref{eq:jump_orthogonality} we can subtract the $L^2(e)$ projection $\pi_{q-1}^e\psi_e$ onto $\PP_{q-1}(e)$ from each flux. Standard one-dimensional approximation gives
\[
 \norm{\psi_e-\pi_{q-1}^e\psi_e}_{L^2(e)}
 \le Ch^{q+1/2}\norm{\psi_e}_{W^{q,\infty}(e)}
 \le Ch^{q+1/2}\norm{u}_{W^{q+1,\infty}(\Omega)}.
\]
The last inequality uses bounds on the derivatives of $a$ through order $q$. Since there are $O(h^{-2})$ edges, Cauchy--Schwarz and \eqref{eq:jump_stability} yield
\begin{align*}
 \abs{(g,v_h)-a_h(u,v_h)}
 &\le\left(\sum_e\norm{\psi_e-\pi_{q-1}^e\psi_e}_{L^2(e)}^2\right)^{1/2}
      \left(\sum_e\norm{[v_h]_e}_{L^2(e)}^2\right)^{1/2}\\
 &\le Ch^{q-1/2}\norm{u}_{W^{q+1,\infty}(\Omega)}\,h^{1/2}\norm{v_h}_{a,h}.
\end{align*}
This proves \eqref{eq:lifted_consistency_bound}.
\end{proof}

\begin{thm}[Energy convergence of lifted vHPS]
\label{thm:lifted_energy}
In the convergence setting above, let $u\in W^{q+1,\infty}(\Omega)$ solve \eqref{eq:model_problem}. Then the lifted vHPS solution satisfies
\begin{equation}
\label{eq:lifted_energy_estimate}
 \norm{u-u_h^E}_{a,h}\le Ch^q\norm{u}_{W^{q+1,\infty}(\Omega)}.
\end{equation}
The constant may depend on $q$, the reference lifting, the coefficient bounds, and the aspect-ratio bound, but is independent of $h$.
\end{thm}

\begin{proof}
Define the lifted reconstruction $u_h^{*,E}$ on each patch by
\[
 u_h^{*,E}|_{\Omega_\tau}=H_\tau^{\rm col}(E_\tau I_q^{\rm open}\gamma(u))+w_{\tau,g}^{\rm col},
\]
where $\gamma(u)$ is the local exact trace. Its Gauss data are single-valued on interior edges and agree with the prescribed data on the physical boundary. Both $u_h^{*,E}|_{\Omega_\tau}$ and the local reconstruction $R_\tau u$ of Appendix~\ref{app:local} solve the same inhomogeneous collocation equations. Their difference is therefore the homogeneous collocation extension of the difference of their traces. The trace of $R_\tau u$ is $\gamma(\Pi_\tau u)$, where $\Pi_\tau u\in Q_p(\Omega_\tau)$ is the tensor-product Chebyshev--Lobatto interpolant of $u$ used in Appendix~\ref{app:local}. Lemma~\ref{lem:extension_stability} gives
\begin{align*}
 \norm{u_h^{*,E}-R_\tau u}_{a,\tau}
 &\le C\norm{E_\tau I_q^{\rm open}\gamma(u)-\gamma(\Pi_\tau u)}_{1/2,\partial\Omega_\tau}\\
 &\le C\norm{\gamma(u)-E_\tau I_q^{\rm open}\gamma(u)}_{1/2,\partial\Omega_\tau}
      +C\norm{\gamma(u-\Pi_\tau u)}_{1/2,\partial\Omega_\tau}.
\end{align*}
By Lemma~\ref{lem:lifting_approx}, the first term is bounded by $Ch_\tau^q\seminorm{u}_{H^{q+1}(\Omega_\tau)}\le Ch_\tau^{q+1}\norm{u}_{W^{q+1,\infty}(\Omega_\tau)}$. The scaled trace inequality
\[
 \norm{\gamma(w)}_{1/2,\partial\Omega_\tau}\le C\bigl(\seminorm{w}_{H^1(\Omega_\tau)}+h_\tau^{-1}\norm{w}_{L^2(\Omega_\tau)}\bigr)
\]
and the interpolation estimate \eqref{eq:interp_reduced} with $s=q+1$ give the same bound for the second term. Applying \eqref{eq:local_reconstruction_reduced} with $s=q+1$ to $u-R_\tau u$ and using the triangle inequality gives
\[
 \norm{u-u_h^{*,E}}_{a,\tau}\le Ch_\tau^{q+1}\norm{u}_{W^{q+1,\infty}(\Omega_\tau)}.
\]
Summing the squared local bounds and using $\sum_\tau h_\tau^2\le C|\Omega|$ yields
\begin{equation}
\label{eq:lifted_exact_reconstruction_proved}
 \norm{u-u_h^{*,E}}_{a,h}\le Ch^q\norm{u}_{W^{q+1,\infty}(\Omega)}.
\end{equation}

Now set $v_h=u_h^E-u_h^{*,E}$. Both fields satisfy the same local inhomogeneous collocation equations and the same prescribed open-edge boundary data, so $v_h\in\calV_{h,E}^{\rm col}$. Testing \eqref{eq:lifted_galerkin_form} with $v_h$ gives
\begin{align*}
 \norm{v_h}_{a,h}^2&=(g,v_h)-a_h(u,v_h)+a_h(u-u_h^{*,E},v_h)\\
 &\le \bigl(Ch^q\norm{u}_{W^{q+1,\infty}(\Omega)}+\norm{u-u_h^{*,E}}_{a,h}\bigr)\norm{v_h}_{a,h},
\end{align*}
by Lemma~\ref{lem:lifted_consistency} and Cauchy--Schwarz. Dividing by $\norm{v_h}_{a,h}$ if nonzero, then using the triangle inequality and \eqref{eq:lifted_exact_reconstruction_proved}, proves \eqref{eq:lifted_energy_estimate}.
\end{proof}

\subsection{\texorpdfstring{$L^2$}{L2} convergence}
\label{sec:lifted_l2}

The reproduction property of the lifting implies that the collocation-harmonic extensions of conforming bilinear traces, used in Lemma~\ref{lem:dual_low_order_approx}, also belong to the lifted test space. We use this conforming subspace in the duality argument.

\begin{thm}[$L^2$ convergence of lifted vHPS]
\label{thm:lifted_l2}
Assume the hypotheses of Theorem~\ref{thm:lifted_energy}. Then
\begin{equation}
\label{eq:lifted_l2_estimate}
 \norm{u-u_h^E}_{L^2(\Omega)}\le Ch^{q+1}\norm{u}_{W^{q+1,\infty}(\Omega)}.
\end{equation}
\end{thm}

\begin{proof}
Set $\varepsilon=u-u_h^E$, let $z$ solve $\calL z=\varepsilon$ with homogeneous Dirichlet data, and put $z_h=\mathcal C_h I_h^1z$ as in Lemma~\ref{lem:dual_low_order_approx}. Since $I_h^1z$ is conforming, vanishes on the physical boundary, and lies in $Q_1(\Omega_\tau)\subset Q_q(\Omega_\tau)$ on each patch, the lifting of its Gauss data reproduces its exact trace. Thus $z_h\in\calV_{h,E}^{\rm col}\cap H^1_0(\Omega)$. Subtracting \eqref{eq:lifted_galerkin_form} from the continuous weak equation, with test function $z_h$, and invoking Lemma~\ref{lem:dual_low_order_approx} give
\begin{equation}
\label{eq:lifted_dual_test}
 a_h(\varepsilon,z_h)=0,\qquad \norm{z-z_h}_a\le Ch\norm{z}_{H^2(\Omega)}.
\end{equation}
Integrating by parts on each patch, we obtain
\begin{equation}
\label{eq:lifted_duality_identity}
 \norm{\varepsilon}_{L^2(\Omega)}^2=a_h(\varepsilon,z-z_h)-\sum_e\int_e\chi_e[\varepsilon]_e\,\dd s,
 \qquad \chi_e=a\nabla z\cdot n_e.
\end{equation}

On interior edges, $[\varepsilon]_e=-[u_h^E]_e$ has degree at most $q+2$ and vanishes at the $q+1$ Gauss nodes. Hence its mean is zero by Gauss exactness. On a physical boundary edge $e$, the trace of $u_h^E$ has degree at most $q+2$ and agrees with $f$ at those nodes, so its integral equals $Q_ef$, where $Q_e$ denotes the $(q+1)$-point Gauss quadrature rule on $e$. Thus
\begin{equation}
 \overline{[\varepsilon]}_e=m_e:=\frac{1}{|e|}\left(\int_e f\,\dd s-Q_ef\right),\qquad e\subset\partial\Omega.
\end{equation}
Applying \eqref{eq:trace_poincare} to the error on adjacent patches and to $a\nabla z\cdot n_e$ on one adjacent patch (with $n_e$ held constant) gives
\begin{align*}
 \sum_e\norm{[\varepsilon]_e-\overline{[\varepsilon]}_e}_{L^2(e)}^2&\le Ch\norm{\varepsilon}_{a,h}^2,\\
 \sum_e\norm{\chi_e-\overline\chi_e}_{L^2(e)}^2&\le Ch\norm{z}_{H^2(\Omega)}^2.
\end{align*}
Subtracting edge means in the flux term in \eqref{eq:lifted_duality_identity}, we have
\[
 \sum_e\int_e\chi_e[\varepsilon]_e\,\dd s
 =\sum_e\int_e(\chi_e-\overline\chi_e)([\varepsilon]_e-\overline{[\varepsilon]}_e)\,\dd s
 +\sum_{e\subset\partial\Omega}|e|\,\overline\chi_e\,m_e.
\]
Cauchy--Schwarz and the preceding trace estimates bound the first sum by $Ch\norm{\varepsilon}_{a,h}\norm{z}_{H^2(\Omega)}$. For the second, the boundary trace estimate for $a\nabla z$ gives a bound of $C\delta_\partial\norm{z}_{H^2(\Omega)}$, where $\delta_\partial=(\sum_{e\subset\partial\Omega}|e|m_e^2)^{1/2}$. Combining with \eqref{eq:lifted_dual_test} and the dual regularity estimate \eqref{eq:h2_dual_regular_l2} yields, after division by $\norm{\varepsilon}_{L^2(\Omega)}$ if nonzero,
\begin{equation}
\label{eq:lifted_l2_transfer}
 \norm{\varepsilon}_{L^2(\Omega)}\le C\bigl(h\norm{\varepsilon}_{a,h}+\delta_\partial\bigr).
\end{equation}
Since the Gauss rule is exact on $\PP_q(e)$ and its positive weights sum to $|e|$, polynomial approximation of $f$ on each boundary edge gives $|m_e|\le Ch^{q+1}\norm{u}_{W^{q+1,\infty}(\Omega)}$. Hence $\delta_\partial\le Ch^{q+1}\norm{u}_{W^{q+1,\infty}(\Omega)}$, and the energy estimate \eqref{eq:lifted_energy_estimate} proves \eqref{eq:lifted_l2_estimate}.
\end{proof}

For homogeneous Dirichlet data, or whenever the Gauss rule integrates $f$ exactly on each boundary edge, $\delta_\partial=0$ and \eqref{eq:lifted_l2_transfer} reduces to $\norm{u-u_h^E}_{L^2(\Omega)}\le Ch\norm{u-u_h^E}_{a,h}$. The additional order of convergence in $L^2$ uses only the zero mean of the interior jumps, whereas the energy estimate uses the moments in \eqref{eq:jump_orthogonality} through degree $q-1$.

\section{Hierarchical elimination and fast direct solvers}
\label{sec:conditioning}

The variational formulation preserves the computational structure of classical HPS, while symmetry and, for coercive problems, positive definiteness simplify the elimination. In this section, we describe these benefits and discuss the compatibility of vHPS with rank-structured acceleration.

\subsection{Hierarchical elimination}

The global skeleton matrix can be assembled in sparse form and factored by a general-purpose sparse direct solver. Alternatively, the HPS direct solver performs the elimination directly on the local boundary operators, without assembling the global matrix. We compare the two approaches in Section~\ref{sec:numerics}.

In the HPS solver, the patches form the leaves of a binary tree whose root corresponds to the full domain. Each internal node represents the union of its two children. We use $\tau$ to index nodes of the tree and $\Omega_\tau$ to denote the corresponding subdomains; in the rectangular setting we refer to the rectangular subdomains at any level as \emph{boxes}. The operators associated with a box are constructed by merging the operators of its two children, proceeding from the leaves toward the root; see~\cite{2019_martinsson_fast_direct_solvers} for a detailed description of the HPS solver. For vHPS, the merge is an exact Schur-complement elimination on the assembled skeleton system.

Consider a merge after the matrices and load vectors of the two children have been assembled. Partition the trace vector into $\vct{d}_{\rm e}$, the degrees of freedom on the parent boundary, and $\vct{d}_{\rm i}$, those to be eliminated. In the closed-edge formulation, the endpoints of the common interface that lie on the parent boundary are retained in $\vct{d}_{\rm e}$. Partition the assembled matrix and load vector accordingly,
\[
 \begin{bmatrix}
 \mtx{A}_{\rm ee} & \mtx{A}_{\rm ei}\\
 \mtx{A}_{\rm ie} & \mtx{A}_{\rm ii}
 \end{bmatrix},
 \qquad
 \begin{bmatrix}
 \vct{b}_{\rm e}\\ \vct{b}_{\rm i}
 \end{bmatrix}.
\]
Assuming that $\mtx{A}_{\rm ii}$ is invertible, the equations associated with the interior degrees of freedom give
\[
 \vct{d}_{\rm i}
 =\mtx{S}\vct{d}_{\rm e}+\mtx{A}_{\rm ii}^{-1}\vct{b}_{\rm i},
 \qquad
 \mtx{S}=-\mtx{A}_{\rm ii}^{-1}\mtx{A}_{\rm ie}.
\]
Eliminating $\vct{d}_{\rm i}$ gives the boundary operator and load vector of the parent,
\[
 \mtx{A}_{\rm ee}+\mtx{A}_{\rm ei}\mtx{S},
 \qquad
 \vct{b}_{\rm e}-\mtx{A}_{\rm ei}\mtx{A}_{\rm ii}^{-1}\vct{b}_{\rm i}
 =\vct{b}_{\rm e}+\mtx{S}^T\vct{b}_{\rm i},
\]
where the last equality follows from symmetry. The operator used to propagate the body load toward the root is thus the transpose of the solution operator used in the downward pass. In contrast to classical HPS, where these are generally distinct operators, vHPS does not require a separate load propagation matrix to be stored. Our implementation exploits this identity for problems with body loads, retaining $\mtx{S}$ and the inverse of $\mtx{A}_{\rm ii}$ at each internal node for subsequent solves. This benefit of symmetry applies also to indefinite problems. At the leaves, the interior equations are collocation equations rather than Galerkin equations, and the construction of the load vector from the body load remains a separate operation, as specified in~\eqref{eq:local_skel_rhs}.

\subsection{Positive definiteness and conditioning}

Recall that $\mtx{A}_{\rm int}$ denotes the global skeleton matrix restricted to the unknown trace degrees of freedom. We consider exact hierarchical elimination, keeping the remaining degrees of freedom in their original coordinates and eliminating only unknowns interior to the parent. The matrices factored in the merges are distinct from the boundary operators passed up the tree: for pure diffusion, the latter are positive semidefinite and have the constant trace in their null space when no boundary data have been imposed.

\begin{prop}[Positive definite merges]
\label{prop:spd_merges}
Under the coefficient assumptions of Section~\ref{sec:model}, assume that the local collocation problems are uniquely solvable. Then, for both the closed-edge and lifted formulations:
\begin{enumerate}[label=(\roman*)]
\item The matrix $\mtx{A}_{\rm int}$ is symmetric positive definite.
\item At every merge, the matrix $\mtx{A}_{\rm ii}$ used to eliminate the shared-interface unknowns interior to the parent is symmetric positive definite.
\item The spectral condition number of each such matrix is bounded by $\kappa_2(\mtx{A}_{\rm int})$.
\end{enumerate}
\end{prop}

\begin{proof}
Part (i) follows from Lemma~\ref{lem:skeleton_coercivity} and Proposition~\ref{prop:lifted_stability}, which establish positive definiteness of the respective skeleton forms on the homogeneous trace spaces.

The matrix $\mtx{A}_{\rm ii}$ at a merge is a principal submatrix of a Schur complement of $\mtx{A}_{\rm int}$: after elimination of the child interiors, all contributions to the equations associated with $\vct{d}_{\rm i}$ are contained in the parent. If $\mtx{C}$ is such a Schur complement, then, with the coordinates ordered accordingly,
\[
 \vct{y}^T\mtx{C}\vct{y}
 =\min_{\vct{x}}
 \begin{bmatrix}\vct{x}\\\vct{y}\end{bmatrix}^{\!T}
 \mtx{A}_{\rm int}
 \begin{bmatrix}\vct{x}\\\vct{y}\end{bmatrix}.
\]
The lower spectral bound for $\mtx{A}_{\rm int}$ and, for the upper bound, the choice $\vct{x}=0$, give
\[
 \lambda_{\min}(\mtx{A}_{\rm int})\norm{\vct{y}}_2^2
 \le \vct{y}^T\mtx{C}\vct{y}
 \le \lambda_{\max}(\mtx{A}_{\rm int})\norm{\vct{y}}_2^2.
\]
Principal submatrices inherit these bounds, proving (ii) and (iii).
\end{proof}

All merges can therefore be carried out by Cholesky factorization without pivoting, with the conditioning of each elimination block controlled by that of the global skeleton matrix. These conclusions do not concern the local interior collocation solves and do not apply to indefinite problems. For the Helmholtz equation, for instance, an elimination block may become ill-conditioned near a Dirichlet resonance of the parent box.

The numerical experiments in Appendix~\ref{sec:num_conditioning} indicate that, at fixed $p$, the condition number of the skeleton matrix grows like $h^{-2}$. Its growth with $p$ at fixed mesh size is moderate over the range tested. The lifted system is typically somewhat worse conditioned than the closed-edge system, and diagonal scaling has only a modest effect in these tests.

\subsection{Rank-structured acceleration}

On regular meshes at fixed polynomial degree, nested-dissection factorization requires $O(N^{3/2})$ operations in two dimensions and $O(N^2)$ in three dimensions, where $N$ denotes the number of discretization points. Accelerated HPS solvers reduce these costs by exploiting low-rank off-diagonal blocks in the dense Schur complements, using, for instance, HBS/HSS matrices~\cite{2019_martinsson_fast_direct_solvers,chandrasekaran2006fast} or $\mathcal{H}$-matrices~\cite{2016_hackbusch_iterative_book,2010_borm_book,2008_bebendorf_book}. For fixed elliptic PDEs in two dimensions, linear complexity can often be attained~\cite{2013_martinsson_DtN_linearcomplexity,2019_martinsson_fast_direct_solvers}. The ranks need not remain bounded when the wavenumber increases at a fixed number of points per wavelength.

The lifted formulation is particularly convenient for this purpose. Each open edge carries its own block of trace unknowns, so the separator unknowns can be grouped into complete spectral panels without shared vertex variables. The corresponding organization in three dimensions, with independent unknowns associated exclusively with open faces, avoids having to assign shared edge and corner unknowns to face blocks. These are precisely the block structures exploited in accelerated classical HPS solvers.

There is a structural reason to expect vHPS to inherit the rank structure of classical HPS. By~\eqref{eq:intro_dtn_energy}, the continuum energy pairing between traces supported on different parts of the boundary of a box is governed by the kernel of its DtN operator. The variational coupling approximates this pairing using discrete extensions, whereas classical HPS approximates the action of the same operator by pointwise flux evaluation. One therefore expects the two discretizations to exhibit similar off-diagonal rank structure.
The compression experiments in Appendix~\ref{app:schur_compress} show rapid singular-value decay for both variational formulations. Their ranks are moderately higher than those of classical HPS, but exhibit similar dependence on the requested accuracy and on the size of the separator. These results support the use of rank-structured acceleration for vHPS. We do not implement an accelerated solver here.

\providecommand{\numfig}[1]{Pics_numerics/#1}
\providecommand{\Nlam}{N_{\lambda}}

\providecommand{\PLap}{P1}
\providecommand{\PVar}{P2}
\providecommand{\PMapLap}{P3}
\providecommand{\PHelm}{P4}
\providecommand{\PMapHelm}{P5}
\providecommand{\PMedium}{P6}
\providecommand{\PConst}{P7}
\providecommand{\PGen}{P9}
\providecommand{\PRough}{P10}
\providecommand{\POsc}{P11}
\providecommand{\PMapCorner}{P12}

\section{Numerical experiments}
\label{sec:numerics}

This section reports numerical experiments for the two variational methods of this paper, the closed-edge
method of Section~\ref{sec:closed} and the lifted method of Section~\ref{sec:lifted}, and compares
them with two classical HPS discretizations. The experiments have three purposes. The first is to
confirm the convergence rates of Theorems~\ref{thm:energy}, \ref{thm:l2}, \ref{thm:lifted_energy}
and~\ref{thm:lifted_l2}. The second is to measure what each design choice costs in accuracy: the variational
coupling against pointwise flux matching, and the removal of independent vertex unknowns against keeping them. The
third is to examine properties that the theory does not cover: boundary data that produce corner
singularities, Helmholtz problems, behavior at high degree and on deep hierarchies, and computational cost.
Only the coercive problems on rectangular patches with scalar diffusion and smooth solutions are covered by
the analysis of Sections~\ref{sec:stability} and~\ref{sec:lifted}.

Further experiments are collected in two appendices. Appendix~\ref{app:lifting_choices} examines the choice of
the lifting and of the trace degree in the lifted method. Appendix~\ref{app:numerics} gives the details of the
error measures and reports experiments on resonances, rough coefficients, conditioning, a Galerkin
alternative to the collocation leaf, and a sparse direct solver, together with further tables.

\subsection{Setup}
\label{sec:num_setup}

\subsubsection*{The four methods}
Table~\ref{tab:num_methods} lists the methods. All four use the same patches: squares carrying a
tensor-product Chebyshev--Lobatto grid of degree $p$, with the differential equation collocated at the
$(p-1)^2$ interior nodes. They differ in the trace unknowns and in how neighboring patches are coupled.
HPS-Cheb is the classical method with Chebyshev edge nodes and the corner nodes dropped~\cite{2012_spectralcomposite,2019_martinsson_fast_direct_solvers}.
HPS-Leg is the classical method with $q+1$ Gauss--Legendre nodes on each edge. vHPS-closed is the method of
Section~\ref{sec:closed}, which uses the node layout of the original scheme~\cite{2012_spectralcomposite} with
the corner nodes retained. vHPS-lifted is the method of Section~\ref{sec:lifted} with the minimum-correction
lifting of Section~\ref{sec:mincorr_lifting} and $\theta=0.2$. The three methods without independent vertex unknowns have
exactly the same skeleton: the same number of unknowns on every edge and the same block sparsity pattern.
vHPS-closed has one additional unknown at each interior vertex of the mesh.

\begin{table}[H]
\centering\small
\begin{tabular}{llll}
\toprule
Label & Coupling & Trace unknowns on an edge & Skeleton unknowns \\
\midrule
HPS-Cheb & pointwise fluxes & $p-1$ Chebyshev nodes, corners dropped & $2m(m-1)(p-1)$ \\
HPS-Leg & pointwise fluxes & $q+1=p-1$ Gauss nodes & $2m(m-1)(p-1)$ \\
vHPS-closed & energy form & trace of degree $p$, corners shared & $2m(m-1)(p-1)+(m-1)^2$ \\
vHPS-lifted & energy form, lifted & $q+1=p-1$ Gauss nodes & $2m(m-1)(p-1)$ \\
\bottomrule
\end{tabular}
\caption{The four methods. The leaf degree is $p$, and the mesh has $m\times m$ square leaves. The skeleton
unknowns are the trace values on the interior edges of the mesh, which are the unknowns of the global
system; values on $\partial\Omega$ are data.}
\label{tab:num_methods}
\end{table}

Throughout, $N=(mp+1)^2$ denotes the total number of points of the composite Chebyshev grid, used as a
common size measure for the four methods. The numbers of independent skeleton unknowns are given in
Table~\ref{tab:num_methods}.

For all four discretizations we use the same hierarchical elimination architecture: a binary tree of boxes, with the
operators of a box formed from those of its two children by eliminating the unknowns on their common
interface. For the two vHPS methods the merge is the Schur complement of Section~\ref{sec:conditioning}; for
coercive problems it is carried out by a Cholesky factorization (Proposition~\ref{prop:spd_merges}), and for
indefinite problems by an LU factorization with partial pivoting. On the indefinite path the computed parent
matrix is symmetric only up to rounding errors, and we replace it by its symmetric part after every merge;
Section~\ref{sec:num_helmholtz} shows why this matters. The energy matrix of a leaf is evaluated
by a tensor-product Gauss rule with $2p+2$ points per direction, and the load functional by a Gauss rule
with $p+3$ points per direction; raising these to $4p+4$ and $2p+2$ changes the computed solutions only at
the level of rounding errors. The four methods are implemented in one \textsc{Matlab} code with dense linear
algebra and without rank-structured compression. For the two variational methods the code can also assemble
the skeleton matrix in sparse form and solve it with a general sparse direct solver
(Section~\ref{sec:num_cost}).

\subsubsection*{Test problems}
Table~\ref{tab:num_problems} lists the problems. The computational domain is the unit square except for \PMapLap{},
\PMapHelm{} and \PMapCorner{}, where the physical domain is the image of the unit square under the map
$X=x_1$, $Y=x_2/\psi(x_1)$ with $\psi(x_1)=1-0.3\sin(6x_1)$, and the equation is solved in the reference
coordinates, where it has a matrix-valued coefficient $A$ with a mixed derivative. For Helmholtz problems
we write $\Nlam$ for the nominal number of wavelengths across the unit square, so that $\kappa\approx 2\pi\Nlam$.

\begin{table}[H]
\centering
\begin{tabular}{lp{0.55\textwidth}p{0.30\textwidth}}
\toprule
 & Problem & Reference solution \\
\midrule
\PLap{} & $-\Delta u=0$ & $u=\cos(2x_1)e^{2x_2}$ \\
\PVar{} & $-\nabla\cdot(a\nabla u)+cu=g$, $a=1+0.2\sin(2\pi x_1)\cos(2\pi x_2)$, $c=1+x_1+x_2$ &
     manufactured,\newline $u=\sin(3x_1+2x_2)$ \\
\POsc{} & the operator of \PVar{} & manufactured,\newline $u=\sin(24x_1+16x_2)$ \\
\PMapLap{} & $-\Delta u=0$ on the mapped domain & $u=\cos(2X)e^{2Y}$ \\
\PHelm{} & $-\Delta u-\kappa^2u=0$ & plane wave\newline $u=\cos(\kappa(0.6x_1+0.8x_2))$ \\
\PMapHelm{} & $-\Delta u-\kappa^2u=0$ on the mapped domain, $\kappa=8$ & plane wave in $(X,Y)$ \\
\PMedium{} & $-\Delta u-\kappa^2b\,u=0$, $b=1-\sin^2(4\pi x_1)\sin^2(4\pi x_2)$, $\kappa=12$, $u=\cos(8x_1)(1-2x_2)$ on $\partial\Omega$ &
     none (timings only) \\
\PConst{} & $-\Delta u+u=0$ and $-\Delta u-\kappa^2u=0$ ($\Nlam=5$), $u=1$ on $\partial\Omega$ & fine numerical solution \\
\PGen{} & $-\Delta u-\kappa^2u=0$ ($\Nlam=25$), $u=\cos(8x_1)(1-2x_2)$ on $\partial\Omega$ & fine numerical solution \\
\PRough{} & $-\nabla\cdot(a\nabla u)+cu=g$ with a rough coefficient $a$ and smooth data; see Appendix~\ref{sec:num_rough} &
     fine numerical solution \\
\PMapCorner{} & on the mapped domain: $-\Delta u-\kappa^2u=0$, $\kappa=8$, $u=1$ on the boundary (\PMapCorner{}a), and $-\Delta u=0$, $u=X^2$ on the boundary (\PMapCorner{}b) &
     fine numerical solution \\
\bottomrule
\end{tabular}
\caption{Test problems. \PLap{}, \PVar{} and \POsc{} are within the scope of the convergence theory. \PMapLap{}, \PMapHelm{} and \PMapCorner{}
have matrix-valued coefficients. \PHelm{}, \PMapHelm{}, \PMedium{}, \PGen{}, \PMapCorner{}a and the Helmholtz variant of \PConst{} are indefinite.}
\label{tab:num_problems}
\end{table}

Where no exact solution is available, the reference is a numerical solution on a much finer discretization
($p=24$ on $64\times64$ or $128\times128$ leaves). We compute two such references independently, one with
vHPS-closed and one with HPS-Cheb, and report the difference between them as the resolution limit of the
experiment.

For the Helmholtz problems on the square, the accuracy that any discretization of the Dirichlet problem can
reach is limited by the distance from $\kappa$ to the Dirichlet eigenvalues $\pi\sqrt{i^2+j^2}$ of the
Laplacian. Unless stated otherwise, we therefore do not take $\kappa=2\pi\Nlam$ itself, but choose $\kappa$
within one percent of that value so that its relative distance $\delta$ to the nearest eigenvalue is as large
as possible, and we report $\delta$. This choice favors all four methods alike.
Section~\ref{sec:num_helmholtz} also reports what happens when the wavenumber is not chosen in this way.

\subsubsection*{Error measures}
Each method yields a polynomial in $Q_p$ on every leaf. We evaluate it, leaf by leaf, at two point sets, which
are the same for all four methods. A tensor-product Gauss grid with $2p+2$ points per direction gives the
relative $L^2$ error and the relative error in the diffusion part of the energy,
$(\sum_\tau\int_{\Omega_\tau} A\nabla e\cdot\nabla e)^{1/2}$. An equispaced grid with $2p+1$ points per direction,
including the edges and corners of the leaf, gives the relative maximum error of the solution and of its
gradient. For the rectangular experiments, all reported errors are relative. Appendix~\ref{sec:num_errors} gives the details, including how the
corner values of HPS-Cheb, which are not unknowns of that method, are obtained.

\subsubsection*{Hardware}
All computations were run in double precision in \textsc{Matlab} R2026b on a workstation with an Intel Core
i7-8700K processor (six cores) and 64~GB of memory. The timings of Section~\ref{sec:num_cost} were taken at the start of
overnight runs, when the machine was otherwise unused; this was not monitored.

\subsection{Convergence rates}
\label{sec:num_rates}

\begin{figure}[H]
\centering
\includegraphics[width=0.6\textwidth]{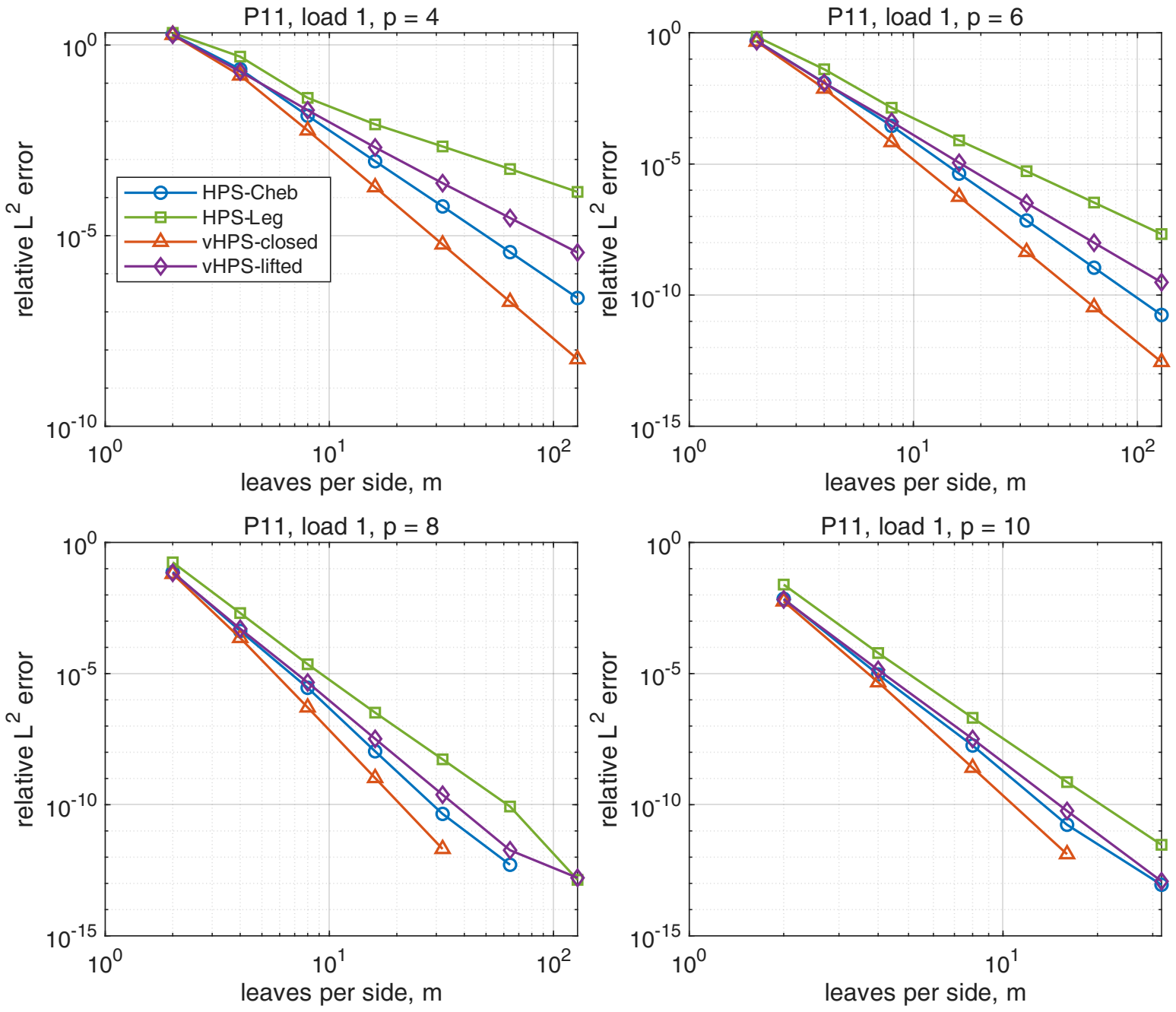}
\caption{Relative $L^2$ error under $h$-refinement on problem \POsc{} for the four methods.}
\label{fig:num_rates}
\end{figure}

We first verify the rates of convergence under $h$-refinement, for $p=4,\dots,10$ on meshes with
$m=2,4,\dots,128$. For the smooth solutions of \PLap{} and \PVar{} the errors of the higher degrees reach the level of
rounding errors after one or two refinements, so the rates are measured on \POsc{}, which has the operator of
\PVar{} and a more oscillatory manufactured solution. Each rate is a least-squares fit over the three finest
meshes on which the error is above the rounding floor. Table~\ref{tab:num_rates} gives the results, and
Figure~\ref{fig:num_rates} shows the $L^2$ errors.

\begin{table}[H]
\centering
\begin{tabular}{c|cc|cc|cc|cc}
\toprule
 & \multicolumn{2}{c|}{vHPS-closed} & \multicolumn{2}{c|}{vHPS-lifted} & \multicolumn{2}{c|}{HPS-Cheb} & \multicolumn{2}{c}{HPS-Leg} \\
$p$ & $L^2$ & energy & $L^2$ & energy & $L^2$ & energy & $L^2$ & energy \\
\midrule
4 & 5.00 (5) & 4.00 (4) & 3.02 (3) & 2.00 (2) & 3.99 (4) & 4.00 (4) & 1.98 & 2.00 \\
5 & 6.00 (6) & 5.00 (5) & 3.98 (4) & 2.99 (3) & 3.97 (4) & 4.02 (4) & 1.96 & 2.15 \\
6 & 6.99 (7) & 6.00 (6) & 5.02 (5) & 3.99 (4) & 5.98 (6) & 6.00 (6) & 3.98 & 4.01 \\
7 & 7.97 (8) & 6.99 (7) & 5.93 (6) & 4.99 (5) & 5.85 (6) & 6.06 (6) & 3.96 & 4.17 \\
8 & 8.87 (9) & 7.97 (8) & 7.11 (7) & 5.96 (6) & 7.99 (8) & 8.01 (8) & 5.95 & 6.01 \\
9 & 9.87 (10) & 8.88 (9) & 7.85 (8) & 6.95 (7) & 8.78 (8) & 8.66 (8) & 5.44 & 6.63 \\
10 & 10.54 (11) & 9.89 (10) & 8.93 (9) & 7.97 (8) & 9.52 (10) & 9.66 (10) & 8.18 & 7.87 \\
\bottomrule
\end{tabular}
\caption{Observed rates of convergence in $h$ on problem \POsc{}. The rates predicted by
Theorems~\ref{thm:energy}, \ref{thm:l2}, \ref{thm:lifted_energy} and~\ref{thm:lifted_l2} are given in
parentheses. The values in parentheses for HPS-Cheb are the rates proved in~\cite{2026_martinsson_HPS_proof}
for certain classical HPS discretizations of the Poisson problem, included here for comparison.
There is no theoretical prediction for HPS-Leg.}
\label{tab:num_rates}
\end{table}

The closed-edge method converges at the rates $h^{p+1}$ in $L^2$ and $h^{p}$ in energy of
Theorems~\ref{thm:l2} and~\ref{thm:energy}, within $0.03$ for $p=4,\dots,7$ and within $0.13$ for $p=8$ and
$9$. At $p=10$ only three meshes lie above the rounding floor and the coarsest of them is pre-asymptotic.
The lifted method converges at the rates $h^{p-1}=h^{q+1}$ and $h^{p-2}=h^{q}$ of
Theorems~\ref{thm:lifted_l2} and~\ref{thm:lifted_energy}, within $0.15$ at every degree. The maximum error
converges at the $L^2$ rate for both methods. The same rates are observed on \PLap{} and \PVar{} for the degrees at
which three meshes lie above the floor (Appendix~\ref{sec:num_rates_smooth}).

HPS-Cheb exhibits the paired rate $h^{2\lfloor p/2\rfloor}$ in $L^2$ and in energy, also established
in~\cite{2026_martinsson_HPS_proof} for certain classical HPS discretizations of the Poisson problem;
on the harmonic solution of \PLap{} it is one order higher at $p=4$ and $5$.
HPS-Leg exhibits the paired rate $h^{2\lfloor (p-2)/2\rfloor}=h^{2\lfloor q/2\rfloor}$, with $q=p-2$, in both
norms.

At equal leaf degree the closed-edge method thus gains over HPS-Cheb one order in $L^2$ for even $p$ and two
for odd $p$, and in energy none for even $p$ and one for odd $p$. The lifted method, which has the same
skeleton as the two classical methods, is one order behind HPS-Cheb in $L^2$ for even $p$ and level with it
for odd $p$, and one or two orders behind in energy. It is one or two orders ahead of HPS-Leg in $L^2$ and up
to one in energy.

\subsection{Smooth solutions at equal mesh}
\label{sec:num_comparison}

\begin{figure}[H]
\centering
\includegraphics[width=0.95\textwidth]{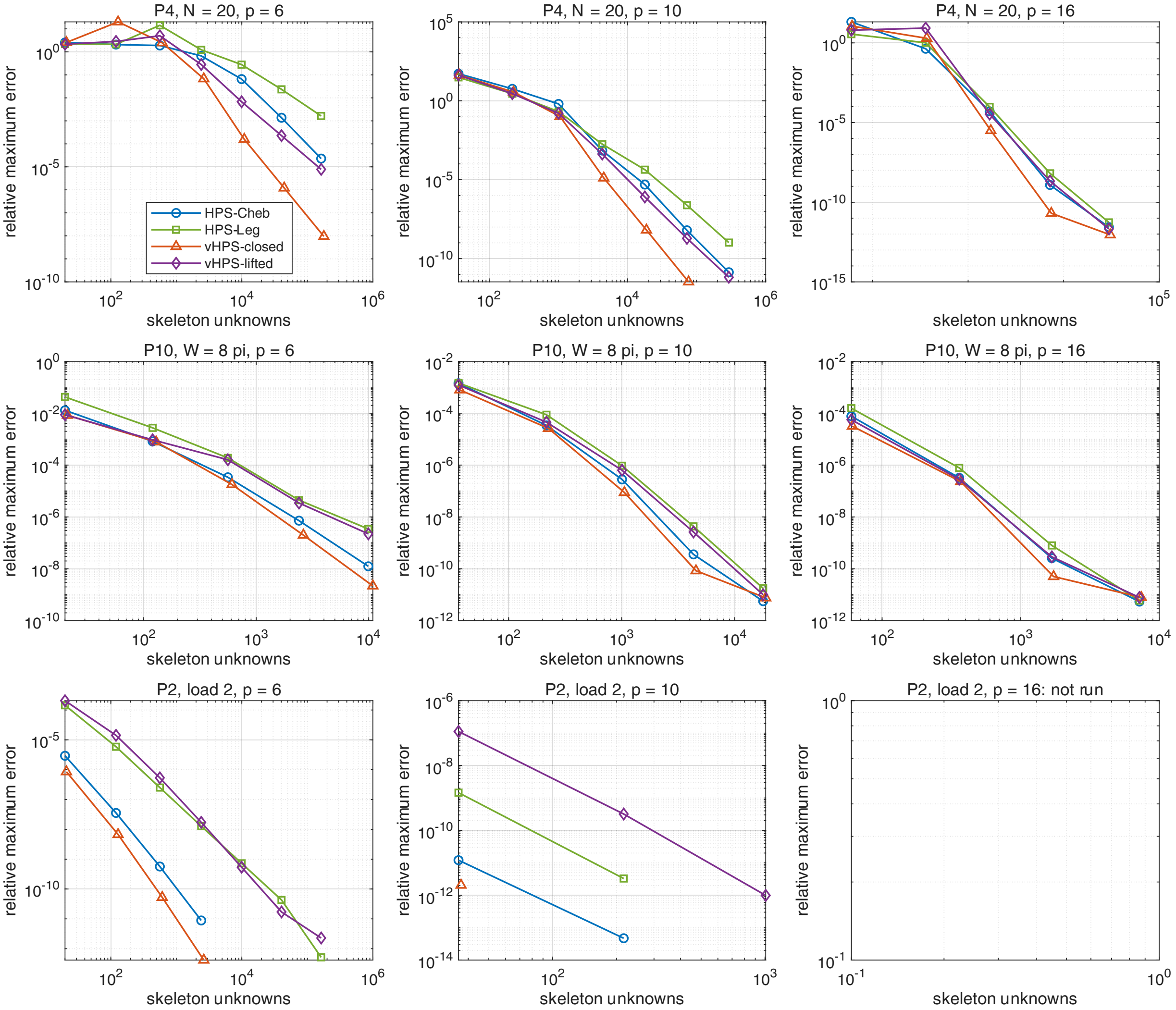}
\caption{Relative maximum error against the number of skeleton unknowns. Rows: \PHelm{} at $\Nlam=20$, \PRough{}, \PVar{}.
Columns: $p=6$, $10$, $16$. A curve ends where the error reaches the rounding floor.}
\label{fig:num_comparison}
\end{figure}

We next compare the errors of the four methods on the same meshes. Figure~\ref{fig:num_comparison} shows
the relative maximum error against the number of skeleton unknowns for $p=6$, $10$ and $16$ on three
problems: the Helmholtz problem \PHelm{} at $\Nlam=20$ ($\delta=\sci{1.4}{-3}$), the rough-coefficient problem \PRough{}
of Appendix~\ref{sec:num_rough}, and the variable-coefficient problem \PVar{}. Table~\ref{tab:num_comparison}
gives selected values.

\begin{table}[H]
\centering
\begin{tabular}{lrrrcccc}
\toprule
Problem & $p$ & $m$ & $N$ & HPS-Cheb & HPS-Leg & vHPS-closed & vHPS-lifted \\
\midrule
\PHelm{} & 6 & 64 & 148\,225 & $\sci{1.4}{-3}$ & $\sci{2.4}{-2}$ & $\sci{1.2}{-6}$ & $\sci{2.3}{-4}$ \\
\PHelm{} & 6 & 128 & 591\,361 & $\sci{2.3}{-5}$ & $\sci{1.6}{-3}$ & $\sci{9.5}{-9}$ & $\sci{7.8}{-6}$ \\
\PHelm{} & 10 & 32 & 103\,041 & $\sci{4.9}{-6}$ & $\sci{4.3}{-5}$ & $\sci{6.5}{-9}$ & $\sci{8.1}{-7}$ \\
\PHelm{} & 10 & 64 & 410\,881 & $\sci{6.2}{-9}$ & $\sci{2.4}{-7}$ & $\sci{3.4}{-12}$ & $\sci{1.9}{-9}$ \\
\PHelm{} & 16 & 16 & 66\,049 & $\sci{1.2}{-9}$ & $\sci{6.5}{-9}$ & $\sci{2.0}{-11}$ & $\sci{2.1}{-9}$ \\
\PRough{} & 6 & 32 & 37\,249 & $\sci{1.2}{-8}$ & $\sci{3.4}{-7}$ & $\sci{2.2}{-9}$ & $\sci{2.2}{-7}$ \\
\PRough{} & 10 & 16 & 25\,921 & $\sci{3.6}{-10}$ & $\sci{4.3}{-9}$ & $\sci{8.4}{-11}$ & $\sci{2.6}{-9}$ \\
\PRough{} & 16 & 8 & 16\,641 & $\sci{2.6}{-10}$ & $\sci{7.9}{-10}$ & $\sci{5.0}{-11}$ & $\sci{2.9}{-10}$ \\
\PVar{} & 6 & 16 & 9\,409 & $\sci{8.8}{-12}$ & $\sci{1.3}{-8}$ & $\sci{4.2}{-13}$ & $\sci{1.7}{-8}$ \\
\PVar{} & 10 & 2 & 441 & $\sci{1.2}{-11}$ & $\sci{1.5}{-9}$ & $\sci{2.0}{-12}$ & $\sci{1.1}{-7}$ \\
\bottomrule
\end{tabular}
\caption{Relative maximum error at selected meshes. The resolution limit of the reference for \PRough{} is
$\sci{2.3}{-11}$.}
\label{tab:num_comparison}
\end{table}

The closed-edge method is the most accurate of the four in all selected comparisons in
Table~\ref{tab:num_comparison}. On the Helmholtz problem its error is two to three orders of magnitude below that of
HPS-Cheb at $p=6$ and $10$, and a factor of $60$ below at $p=16$. On the two coercive problems the margin is
smaller, a factor of $4$ to $20$. It has $(m-1)^2$ more skeleton unknowns than the other three methods, a
relative increase of $(m-1)/(2m(p-1)) \sim 1/2p$ over the skeleton without vertex unknowns.

Among the three methods with the same skeleton, the lifted method
is more accurate than HPS-Cheb on the Helmholtz problem at $p=6$ and $10$, by a factor of $3$ to $6$, and
comparable to it at $p=16$. On the two coercive problems it is less accurate than HPS-Cheb: by a factor of up
to $20$ on \PRough{} and by three to four orders on \PVar{}, the problem with a smooth manufactured solution, to which
Appendix~\ref{sec:num_rough} returns.

These comparisons show how the two families differ in what removing independent vertex unknowns costs. For operators
without mixed derivatives, classical HPS loses nothing by dropping the corner nodes, since they enter no
equation, whereas replacing the Chebyshev edge nodes by Gauss nodes costs accuracy. For the variational
methods, the lifted scheme costs two orders of convergence against the closed-edge method, which on smooth
coercive problems puts it behind HPS-Cheb. On the Helmholtz problem it is ahead of HPS-Cheb all the same, and it needs
fewer unknowns per wavelength (Section~\ref{sec:num_helmholtz}). The rates of convergence on smooth coercive
problems therefore do not predict the behavior on wave problems.

\subsubsection*{Variable coefficients and mapped domains}
Table~\ref{tab:num_maps} reports errors in the solution and in its gradient for the variable-coefficient
problem \PVar{} and for the two problems on the mapped domain. All four methods work on all three problems. The
closed-edge method is the most accurate, by a factor of $16$ to $70$ in the solution against HPS-Cheb, the
more accurate classical method there. In the gradient it is about two orders ahead of the better classical
method on the mapped domain and a factor $1.3$ ahead on \PVar{}. On the mapped domain, where the mixed derivative
makes the corner values of HPS-Cheb part of the method, the lifted method is within a factor $2.2$ of
HPS-Cheb; on \PVar{} it is behind it by three orders.

\begin{table}[H]
\centering\footnotesize
\setlength{\tabcolsep}{2.4pt}
\begin{tabular}{lrrrcccc}
\toprule
Problem & $p$ & $m$ & $N$ & HPS-Cheb & HPS-Leg & vHPS-closed & vHPS-lifted \\
\midrule
\PVar{} & 8 & 8 & 4\,225 & $\sci{2.8}{-13}$ / $\sci{7.6}{-13}$ & $\sci{6.2}{-11}$ / $\sci{5.7}{-9}$ & $\sci{1.5}{-14}$ / $\sci{6.0}{-13}$ & $\sci{8.0}{-10}$ / $\sci{8.2}{-8}$ \\
\PMapLap{} & 8 & 16 & 16\,641 & $\sci{7.6}{-9}$ / $\sci{4.4}{-6}$ & $\sci{2.7}{-8}$ / $\sci{1.6}{-5}$ & $\sci{1.5}{-10}$ / $\sci{3.8}{-8}$ & $\sci{1.7}{-8}$ / $\sci{1.4}{-5}$ \\
\PMapLap{} & 12 & 8 & 9\,409 & $\sci{1.1}{-10}$ / $\sci{1.3}{-7}$ & $\sci{5.3}{-10}$ / $\sci{2.6}{-7}$ & $\sci{7.0}{-12}$ / $\sci{1.4}{-9}$ & $\sci{2.4}{-10}$ / $\sci{2.0}{-7}$ \\
\PMapHelm{} & 8 & 16 & 16\,641 & $\sci{2.7}{-7}$ / $\sci{3.4}{-5}$ & $\sci{9.9}{-7}$ / $\sci{1.7}{-4}$ & $\sci{4.7}{-9}$ / $\sci{4.1}{-7}$ & $\sci{4.8}{-7}$ / $\sci{1.3}{-4}$ \\
\PMapHelm{} & 12 & 8 & 9\,409 & $\sci{2.8}{-8}$ / $\sci{8.4}{-6}$ & $\sci{3.3}{-8}$ / $\sci{1.2}{-5}$ & $\sci{7.4}{-10}$ / $\sci{5.7}{-8}$ & $\sci{2.6}{-8}$ / $\sci{8.6}{-6}$ \\
\PMapHelm{} & 16 & 8 & 16\,641 & $\sci{1.8}{-11}$ / $\sci{1.2}{-8}$ & $\sci{2.1}{-11}$ / $\sci{6.5}{-9}$ & $\sci{2.7}{-13}$ / $\sci{2.7}{-11}$ & $\sci{1.1}{-11}$ / $\sci{4.1}{-9}$ \\
\bottomrule
\end{tabular}
\caption{Relative maximum error of the solution / of its gradient, for variable coefficients (\PVar{}) and on
the mapped domain (\PMapLap{}, \PMapHelm{}).}
\label{tab:num_maps}
\end{table}

\subsection{Realistic boundary data}
\label{sec:num_corners}

The problems above have solutions that are smooth up to the boundary, which requires boundary data that are
the trace of a smooth solution of the equation. For general data the solution has singularities at the
corners of the domain, and these limit the accuracy of any method that does not treat them. This is the
situation in most applications, and it is outside the scope of the convergence theory, which assumes smooth
solutions. We examine it on three sets of problems.

\subsubsection*{Constant data on the square}
Problem \PConst{} prescribes the constant boundary value $u=1$ for the operators $-\Delta+1$ (\PConst{}a) and
$-\Delta-\kappa^2$ at $\Nlam=5$ (\PConst{}b). Table~\ref{tab:num_corners} reports the errors at all sample points and
at the sample points at distance more than $0.1$ from the corners; the two reference solutions differ by
about $\sci{2}{-10}$ in the solution.

\begin{table}[H]
\centering
\begin{tabular}{lrlccc}
\toprule
Problem & $p$ & Sample points and method & $m=4$ & $m=16$ & $m=64$ \\
\midrule
\PConst{}a & 8 & all, four methods & $\sci{2.4}{-6}$ & $\sci{1.5}{-7}$ & $\sci{9.5}{-9}$ \\
\PConst{}a & 16 & all, four methods & $\sci{4.4}{-8}$ & $\sci{2.7}{-9}$ & $\sci{2.5}{-10}$ \\
\PConst{}b & 8 & all, four methods & $\sci{1.4}{-3}$ to $\sci{1.6}{-2}$ & $\sci{2.9}{-5}$ & $\sci{1.8}{-6}$ \\
\PConst{}b & 16 & all, four methods & $\sci{8.3}{-6}$ & $\sci{5.2}{-7}$ & $\sci{3.2}{-8}$ \\
\midrule
\PConst{}b & 8 & away from corners, vHPS-closed & $\sci{1.4}{-3}$ & $\sci{2.7}{-8}$ & $\sci{3.0}{-10}$ \\
\PConst{}b & 8 & away from corners, vHPS-lifted & $\sci{1.2}{-2}$ & $\sci{1.2}{-6}$ & $\sci{3.5}{-10}$ \\
\PConst{}b & 8 & away from corners, HPS-Cheb & $\sci{9.8}{-3}$ & $\sci{8.3}{-7}$ & $\sci{3.4}{-10}$ \\
\PConst{}b & 8 & away from corners, HPS-Leg & $\sci{1.6}{-2}$ & $\sci{2.4}{-5}$ & $\sci{3.9}{-9}$ \\
\bottomrule
\end{tabular}
\caption{Problem \PConst{}, constant Dirichlet data: relative maximum error. Where one value is given for the four
methods, their errors agree to two digits.}
\label{tab:num_corners}
\end{table}

\begin{figure}[H]
\centering
\includegraphics[width=\textwidth]{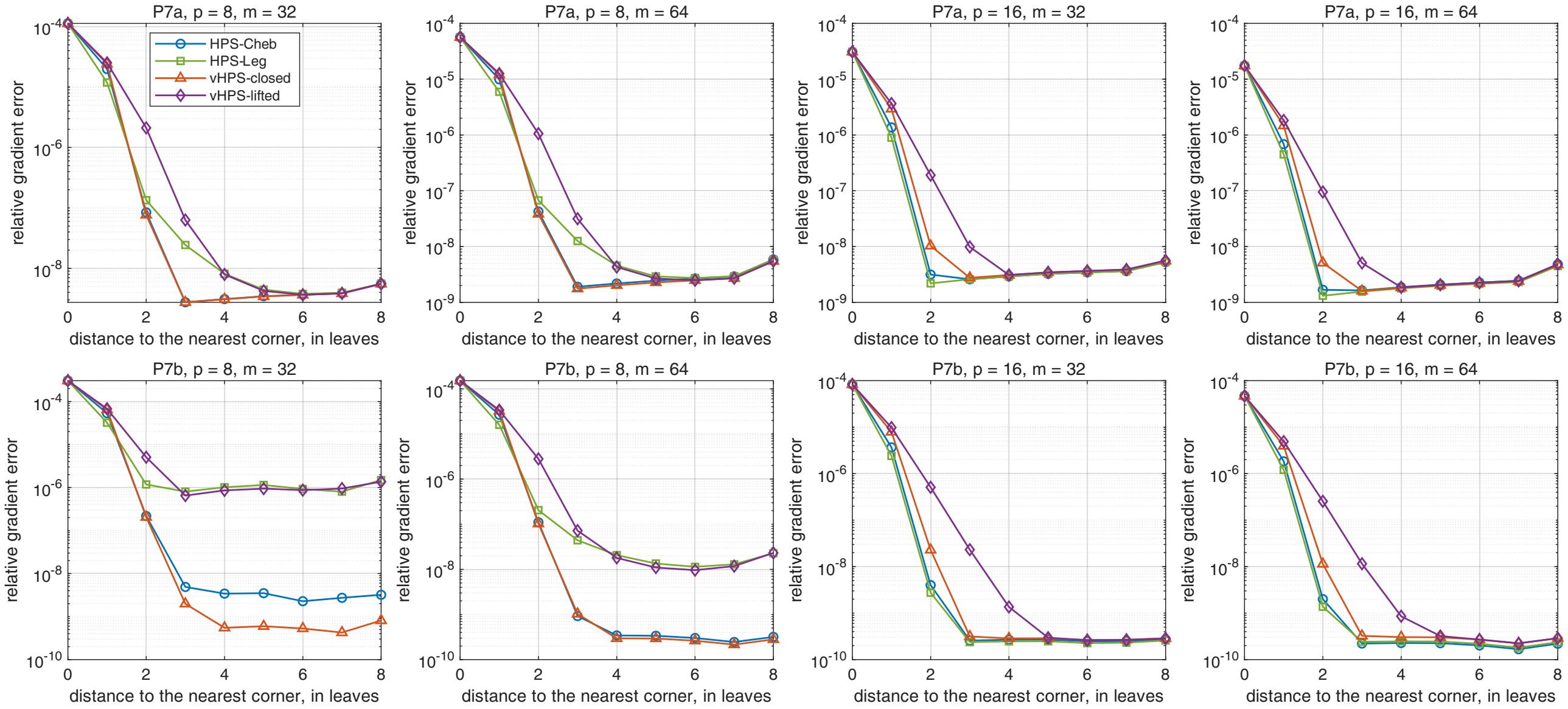}
\caption{Problem \PConst{}: relative maximum error of the gradient as a function of the distance from the nearest
corner of the domain, measured in leaves.}
\label{fig:num_corner_profile}
\end{figure}

At all sample points the four methods have the same error to two digits once the smooth part of the
solution is resolved. The observed rates are $3$ in $L^2$, $2$ in energy, $2$ in the maximum norm and $1$ in the
gradient, at $p=8$ and $16$ and for all four methods: the corner singularity limits all four methods alike. The error is local. Away from the corners it falls to
the resolution limit of the reference, and before that limit is reached the closed-edge method is the most
accurate, as for smooth solutions. Figure~\ref{fig:num_corner_profile} shows how far the corner error
reaches: at $p=16$ the gradient error is at the level of the rest of the domain within three to four leaves
of the corner for HPS-Cheb, HPS-Leg and the closed-edge method, and within five to six leaves for the lifted
method, on meshes of $16\times16$, $32\times32$ and $64\times64$ leaves alike. In the leaves next to the corner
leaf, the gradient errors of the variational methods are larger than those of the classical methods.

\subsubsection*{General Dirichlet data for a Helmholtz problem}
Problem \PGen{} has boundary data that is not the trace of a smooth Helmholtz solution, so the solution has
singularities at the corners of the square, as in a typical boundary value problem. Table~\ref{tab:num_p9}
reports the error at all sample points and at the sample points at distance more than $0.1$ from the
corners; the two reference solutions differ by $\sci{2.7}{-9}$ at all points and by about $\sci{5}{-11}$ away
from the corners. At all points the error is determined by the corner singularities and is the same for
the four methods once the wave is resolved. Away from the corners the methods separate as in the
experiments with smooth solutions: the closed-edge method is one to three orders more accurate than the
others before the resolution limit is reached, and the lifted method is more accurate than both classical
methods by a factor of $6$ to $10$ at $p=10$ and $12$ on $64\times64$ leaves, and comparable to them at
$p=16$.

\begin{table}[H]
\centering\small
\setlength{\tabcolsep}{2.5pt}
\begin{tabular}{rrrcccc}
\toprule
$p$ & $m$ & $N$ & HPS-Cheb & HPS-Leg & vHPS-closed & vHPS-lifted \\
\midrule
8 & 64 & 263\,169 & $\sci{8.7}{-5}$ / $\sci{8.7}{-5}$ & $\sci{9.3}{-4}$ / $\sci{9.3}{-4}$ & $\sci{4.1}{-5}$ / $\sci{1.2}{-7}$ & $\sci{4.1}{-5}$ / $\sci{7.8}{-6}$ \\
10 & 64 & 410\,881 & $\sci{1.6}{-5}$ / $\sci{3.6}{-7}$ & $\sci{1.6}{-5}$ / $\sci{5.6}{-6}$ & $\sci{1.6}{-5}$ / $\sci{3.9}{-10}$ & $\sci{1.6}{-5}$ / $\sci{3.8}{-8}$ \\
12 & 32 & 148\,225 & $\sci{2.0}{-5}$ / $\sci{1.7}{-6}$ & $\sci{2.0}{-5}$ / $\sci{7.7}{-6}$ & $\sci{2.0}{-5}$ / $\sci{7.2}{-9}$ & $\sci{2.0}{-5}$ / $\sci{3.5}{-7}$ \\
12 & 64 & 591\,361 & $\sci{5.2}{-6}$ / $\sci{1.1}{-9}$ & $\sci{5.2}{-6}$ / $\sci{2.2}{-8}$ & $\sci{5.1}{-6}$ / $\sci{4.8}{-11}$ & $\sci{5.1}{-6}$ / $\sci{1.7}{-10}$ \\
16 & 32 & 263\,169 & $\sci{3.0}{-6}$ / $\sci{1.3}{-10}$ & $\sci{3.0}{-6}$ / $\sci{6.3}{-10}$ & $\sci{3.0}{-6}$ / $\sci{4.6}{-11}$ & $\sci{3.0}{-6}$ / $\sci{2.6}{-10}$ \\
20 & 64 & 1\,640\,961 & $\sci{1.1}{-7}$ / $\sci{5.3}{-11}$ & $\sci{1.1}{-7}$ / $\sci{5.5}{-11}$ & $\sci{1.1}{-7}$ / $\sci{4.4}{-11}$ & $\sci{1.1}{-7}$ / $\sci{4.6}{-11}$ \\
\bottomrule
\end{tabular}
\caption{Problem \PGen{} at $\Nlam=25$: relative maximum error at all sample points / at the sample points at
distance more than $0.1$ from the corners of the domain.}
\label{tab:num_p9}
\end{table}

\subsubsection*{The mapped domain}
On the mapped domain of \PMapLap{} and \PMapHelm{} the two upper corners are not right angles, and the corner singularities
are stronger. With boundary data that are not the trace of a smooth solution (problems \PMapCorner{}a and \PMapCorner{}b), all
four methods converge at the same reduced rates, about $2.1$ to $2.7$ in $L^2$ and $1.2$ in energy, and their
errors agree to two digits; see Appendix~\ref{sec:num_mapcorners}.

\subsection{Helmholtz problems}
\label{sec:num_helmholtz}

The theory of this paper does not cover indefinite problems, but the construction applies to them without
change: the energy form is replaced by
$a_\kappa(u,v)=\int_\Omega\nabla u\cdot\nabla v\,\dd x-\kappa^2\int_\Omega uv\,\dd x$, the skeleton matrix
is symmetric and indefinite, and the merges use an LU factorization, followed by the symmetrization
described in Section~\ref{sec:num_setup}. Medium-frequency wave problems, which are hard for iterative
solvers and often call for many solves with the same operator, are the main application of HPS methods, and
the leaf degree $p=20$ is common there. We therefore examine the variational methods on them in some detail.

\subsubsection*{Unknowns per wavelength}
\begin{figure}[H]
\centering
\includegraphics[width=0.7\textwidth]{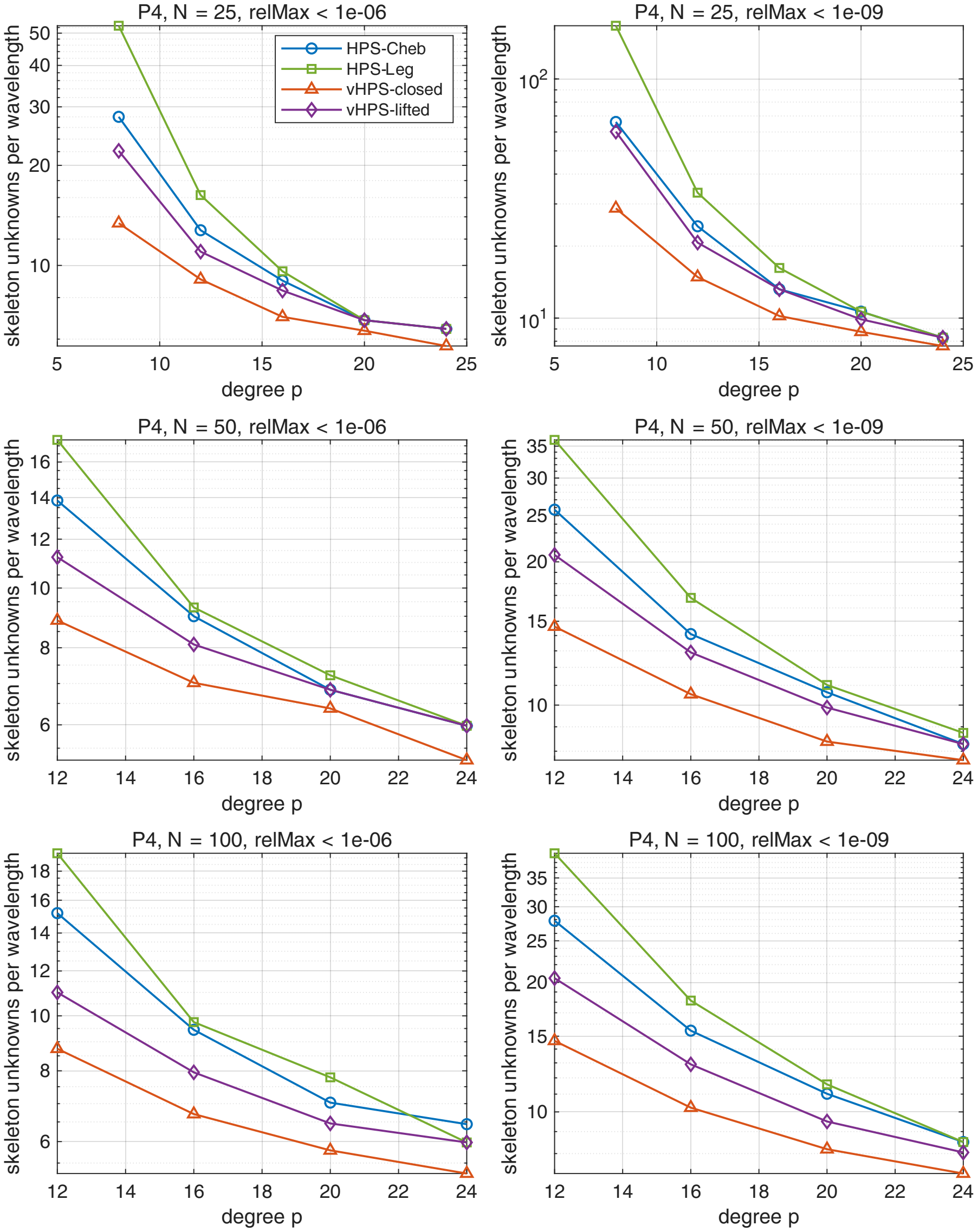}
\caption{Skeleton unknowns per wavelength needed to reach the tolerance, against the leaf degree $p$, for
problem \PHelm{}.}
\label{fig:num_ppw}
\end{figure}

For the plane-wave problem \PHelm{} at $\Nlam=25$, $50$ and $100$, we determine for each method and each degree
the coarsest mesh on which the relative maximum error is below a tolerance, by a search over all integers
$m$. Table~\ref{tab:num_ppw} and Figure~\ref{fig:num_ppw} report the result as the number of skeleton
unknowns per wavelength along a mesh line, which is $m(p-1)/\Nlam$ for the three methods without corner
unknowns and $(mp-1)/\Nlam$ for vHPS-closed. The wavenumbers are those chosen by the rule of
Section~\ref{sec:num_setup}, which keeps them away from the resonances of the square.

\begin{table}[H]
\centering\small
\begin{tabular}{rcrcccc}
\toprule
$\Nlam$ & Tolerance & $p$ & HPS-Cheb & HPS-Leg & vHPS-closed & vHPS-lifted \\
\midrule
25 & $10^{-6}$ & 8 & 28.0 & 52.6 & 13.4 & 22.1 \\
25 & $10^{-6}$ & 12 & 12.8 & 16.3 & 9.1 & 11.0 \\
25 & $10^{-6}$ & 16 & 9.0 & 9.6 & 7.0 & 8.4 \\
25 & $10^{-6}$ & 20 & 6.8 & 6.8 & 6.4 & 6.8 \\
25 & $10^{-6}$ & 24 & 6.4 & 6.4 & 5.7 & 6.4 \\
\midrule
50 & $10^{-6}$ & 12 & 13.9 & 17.4 & 8.9 & 11.2 \\
50 & $10^{-6}$ & 16 & 9.0 & 9.3 & 7.0 & 8.1 \\
50 & $10^{-6}$ & 20 & 6.8 & 7.2 & 6.4 & 6.8 \\
50 & $10^{-6}$ & 24 & 6.0 & 6.0 & 5.3 & 6.0 \\
\midrule
100 & $10^{-6}$ & 12 & 15.2 & 19.4 & 8.8 & 11.0 \\
100 & $10^{-6}$ & 16 & 9.4 & 9.8 & 6.7 & 8.0 \\
100 & $10^{-6}$ & 20 & 7.0 & 7.8 & 5.8 & 6.5 \\
100 & $10^{-6}$ & 24 & 6.4 & 6.0 & 5.3 & 6.0 \\
\midrule
25 & $10^{-9}$ & 8 & 66.1 & 166.9 & 28.8 & 60.2 \\
25 & $10^{-9}$ & 12 & 24.2 & 33.4 & 14.8 & 20.7 \\
25 & $10^{-9}$ & 16 & 13.2 & 16.2 & 10.2 & 13.2 \\
25 & $10^{-9}$ & 20 & 10.6 & 10.6 & 8.8 & 9.9 \\
25 & $10^{-9}$ & 24 & 8.3 & 8.3 & 7.6 & 8.3 \\
\midrule
50 & $10^{-9}$ & 12 & 25.7 & 36.1 & 14.6 & 20.7 \\
50 & $10^{-9}$ & 16 & 14.1 & 16.8 & 10.5 & 12.9 \\
50 & $10^{-9}$ & 20 & 10.6 & 11.0 & 8.4 & 9.9 \\
50 & $10^{-9}$ & 24 & 8.3 & 8.7 & 7.7 & 8.3 \\
\midrule
100 & $10^{-9}$ & 12 & 27.8 & 39.9 & 14.6 & 20.5 \\
100 & $10^{-9}$ & 16 & 15.4 & 18.1 & 10.2 & 12.9 \\
100 & $10^{-9}$ & 20 & 11.0 & 11.6 & 8.2 & 9.5 \\
100 & $10^{-9}$ & 24 & 8.5 & 8.5 & 7.2 & 8.1 \\
\bottomrule
\end{tabular}
\caption{Skeleton unknowns per wavelength needed to reach a relative maximum error below the tolerance,
problem \PHelm{}. The distances to the nearest eigenvalue are $\delta=\sci{1.1}{-3}$, $\sci{3.5}{-4}$ and
$\sci{1.3}{-4}$ for $\Nlam=25$, $50$ and $100$. The degree $p=8$ was searched at $\Nlam=25$ only.}
\label{tab:num_ppw}
\end{table}

The closed-edge method needs the fewest unknowns per wavelength at every wavenumber, degree and tolerance,
and the lifted method needs fewer than both classical methods or ties with the better one. In the regime
$p=20$, a tolerance of $10^{-9}$ at $\Nlam=100$ is reached with $8.2$ unknowns per wavelength by the
closed-edge method and $9.5$ by the lifted method, against $11.0$ for HPS-Cheb and $11.6$ for HPS-Leg, that
is, with $26$ and $14$ percent fewer. At $p=12$ the differences are larger: $14.6$ and $20.5$ against $27.8$
and $39.9$. They shrink as $p$ grows; at $p=24$ the four methods need between $7.2$ and $8.5$ unknowns per
wavelength for $10^{-9}$ and between $5.3$ and $6.4$ for $10^{-6}$. For the two variational methods the counts
change by at most a few percent from $\Nlam=25$ to $\Nlam=100$, so no pollution effect is visible at these
sizes; for the classical methods at $p=12$ they grow by $10$ to $20$ percent over the same range.

Converting these counts to the common grid-point measure $N=(mp+1)^2$ accounts for the different edge
layouts. At $p=20$, $\Nlam=100$ and tolerance $10^{-9}$, the closed-edge method needs about $0.50$ times as
many grid points as HPS-Cheb, and the lifted method about $0.74$ times;
Section~\ref{sec:num_cost} relates this to the cost of the build.

\subsubsection*{Wavenumbers taken as they come}
A merge of two boxes involves the solution of Dirichlet problems on the boxes of the hierarchy. When $\kappa$
is close to a Dirichlet eigenvalue of one of these boxes, and not only of $\Omega$ itself, the corresponding
merge is ill-conditioned. This sensitivity is a property of formulations based on Dirichlet traces, classical
and variational alike, and is removed by working with impedance traces~\cite{2013_martinsson_ItI}, which is the
subject of ongoing work. For variable coefficients there is no simple way to choose the wavenumber so as to
avoid such resonances, so we examine what happens when nothing is done to avoid them.
Table~\ref{tab:num_asis} summarizes the errors for \PHelm{} at $100$ equally spaced wavenumbers in
$[0.99,1.01]\cdot2\pi\cdot40$, used as they come, with $p=20$ on $32\times32$ and on $30\times30$ leaves. The
distances $\delta$ to the nearest eigenvalue of the square lie between $\sci{4.2}{-6}$ and $\sci{3.8}{-4}$. The
mesh with $32\times32$ leaves has only boxes whose eigenvalues are eigenvalues of the square; the mesh with
$30\times30$ leaves has boxes of several different sizes. Each problem is solved by the hierarchical solver of
all four methods and, for the two variational methods, also by a sparse direct solve of the same skeleton
system. The sparse path uses the same leaf Dirichlet solves, but does not explicitly construct Dirichlet
maps on the prescribed larger boxes of the HPS hierarchy.

\begin{table}[H]
\centering\small
\begin{tabular}{rlccc}
\toprule
$m$ & Method & Median & 90th percentile & Maximum \\
\midrule
32 & HPS-Cheb & $\sci{3.2}{-12}$ & $\sci{3.3}{-11}$ & $\sci{7.4}{-9}$ \\
32 & HPS-Leg & $\sci{3.1}{-12}$ & $\sci{4.0}{-11}$ & $\sci{7.0}{-9}$ \\
32 & vHPS-closed & $\sci{3.0}{-12}$ & $\sci{5.0}{-11}$ & $\sci{2.3}{-9}$ \\
32 & vHPS-lifted & $\sci{3.0}{-12}$ & $\sci{3.8}{-11}$ & $\sci{2.3}{-9}$ \\
32 & vHPS-closed, sparse & $\sci{2.2}{-12}$ & $\sci{8.2}{-12}$ & $\sci{7.4}{-11}$ \\
32 & vHPS-lifted, sparse & $\sci{2.4}{-12}$ & $\sci{9.7}{-12}$ & $\sci{8.3}{-11}$ \\
\midrule
30 & HPS-Cheb & $\sci{5.0}{-12}$ & $\sci{3.9}{-11}$ & $\sci{5.7}{-10}$ \\
30 & HPS-Leg & $\sci{4.5}{-12}$ & $\sci{3.1}{-11}$ & $\sci{1.0}{-9}$ \\
30 & vHPS-closed & $\sci{2.4}{-12}$ & $\sci{2.2}{-11}$ & $\sci{5.2}{-10}$ \\
30 & vHPS-lifted & $\sci{2.5}{-12}$ & $\sci{1.7}{-11}$ & $\sci{4.6}{-10}$ \\
30 & vHPS-closed, sparse & $\sci{1.2}{-12}$ & $\sci{4.9}{-12}$ & $\sci{4.9}{-11}$ \\
30 & vHPS-lifted, sparse & $\sci{1.6}{-12}$ & $\sci{6.1}{-12}$ & $\sci{5.8}{-11}$ \\
\bottomrule
\end{tabular}
\caption{Problem \PHelm{} at $100$ wavenumbers near $\Nlam=40$, $p=20$ ($N=410\,881$ for $m=32$, $361\,201$ for $m=30$):
statistics of the relative maximum error.}
\label{tab:num_asis}
\end{table}

\begin{figure}[H]
\centering
\includegraphics[width=0.9\textwidth]{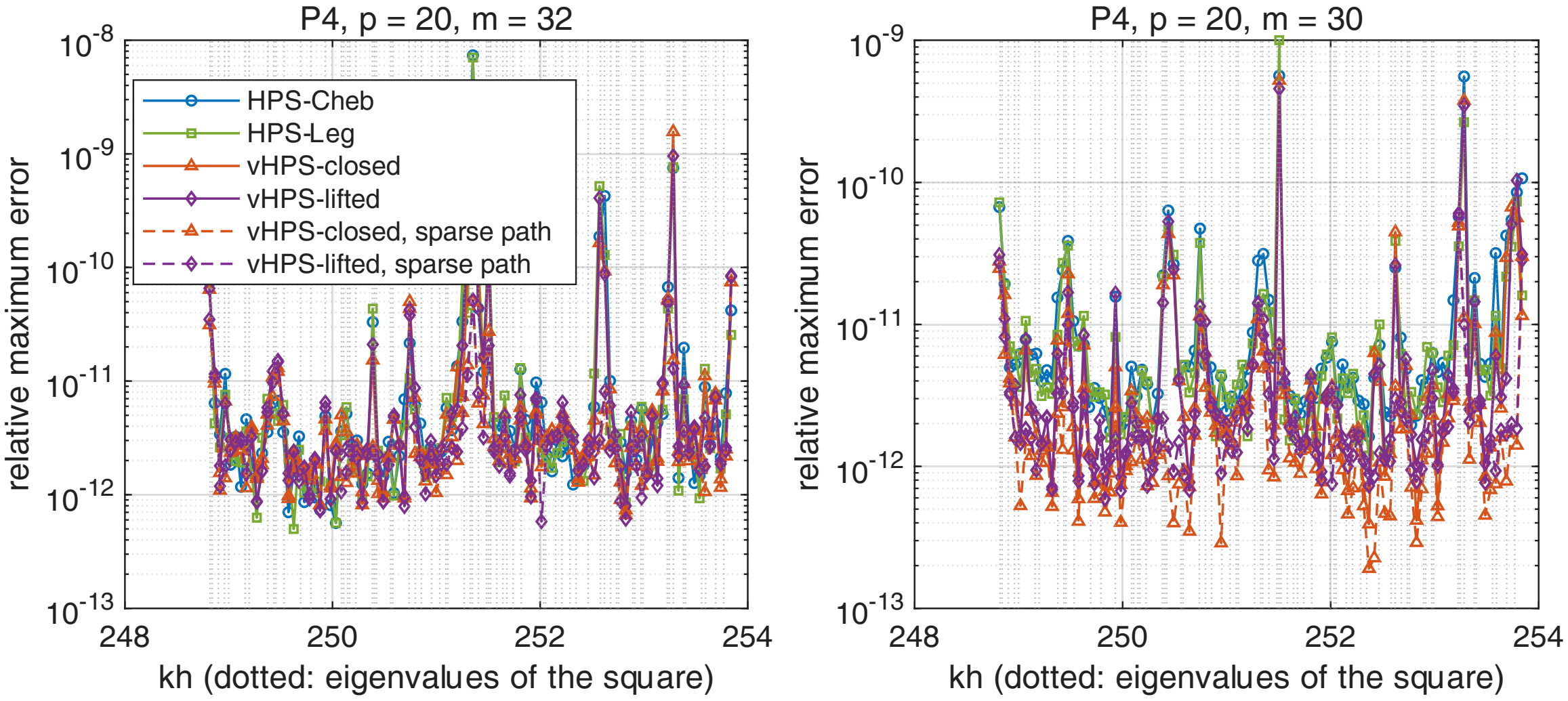}
\caption{Relative maximum error against $\kappa$ for the $100$ wavenumbers of Table~\ref{tab:num_asis}. Dotted
lines mark eigenvalues of the square.}
\label{fig:num_asis}
\end{figure}

With wavenumbers taken as they come, the hierarchical solvers of the variational methods are as accurate as
those of the classical methods: their median errors are $\sci{2.4}{-12}$ to $\sci{3.0}{-12}$, against
$\sci{3.1}{-12}$ to $\sci{5.0}{-12}$, and their worst errors over the $100$ wavenumbers are $\sci{2.3}{-9}$ and
$\sci{5.2}{-10}$ on the two meshes, against $\sci{7.4}{-9}$ and $\sci{1.0}{-9}$. For both variational methods, the sparse solve
reduces the error by up to two orders of magnitude at the worst wavenumbers. The classical hierarchical
solvers exhibit similar losses of accuracy at these wavenumbers. The comparison of the two solvers for
the same variational skeleton system points to hierarchical elimination with Dirichlet traces as the
source of the additional loss near box resonances. We use meshes with $m$ a power of two in
the convergence experiments, so that every box has only eigenvalues of the square, whose distance to $\kappa$ is
controlled by the rule of Section~\ref{sec:num_setup}.

Appendix~\ref{sec:num_resonance} follows the error as $\kappa$ approaches a single eigenvalue. In these scans it grows like
$1/\delta$ for all methods when only the square is resonant, and like $1/\delta^2$ for all four hierarchical
solvers when the resonance is shared by several levels of boxes. The appendix also shows that the
symmetrization of the merged matrices described in Section~\ref{sec:num_setup} is essential for the
variational methods.

\subsubsection*{The largest problem}
The largest problem we solved is the plane-wave problem \PHelm{} at $\Nlam=400$ with $p=20$ on $256\times256$
leaves, which has $5121$ points per side, $N=26.2$ million points in total and $2.5$ million skeleton unknowns,
or about $12$ skeleton unknowns per wavelength. The wavenumber is $\kappa=2507.4$, with $\delta=\sci{1.07}{-5}$.
Table~\ref{tab:num_largest} gives the results.

\begin{table}[H]
\centering
\begin{tabular}{lcccc}
\toprule
 & HPS-Cheb & HPS-Leg & vHPS-closed & vHPS-lifted \\
\midrule
Relative maximum error & $\sci{1.8}{-10}$ & $\sci{5.4}{-10}$ & $\sci{1.8}{-11}$ & $\sci{2.2}{-11}$ \\
Relative $L^2$ error & $\sci{5.9}{-11}$ & $\sci{1.9}{-10}$ & $\sci{5.0}{-12}$ & $\sci{5.4}{-12}$ \\
Relative maximum error of the gradient & $\sci{1.4}{-10}$ & $\sci{7.4}{-10}$ & $\sci{2.5}{-11}$ & $\sci{4.9}{-10}$ \\
Build time (s) & 407 & 398 & 567 & 745 \\
Solve time (s) & 3.02 & 1.65 & 1.76 & 1.62 \\
Storage (GiB) & 24.0 & 24.0 & 25.6 & 24.0 \\
\bottomrule
\end{tabular}
\caption{Problem \PHelm{} at $\Nlam=400$, $p=20$, $256\times256$ leaves, $N=26\,224\,641$ points. The times of
HPS-Cheb come from a separate run, made after its error evaluation was corrected, and are rough.}
\label{tab:num_largest}
\end{table}

All four methods solve the problem, in seven to thirteen minutes for the build and two to three seconds for a
solve. The two variational methods are about ten times more accurate than the two classical methods in the
solution. In the gradient the closed-edge method is five times more accurate than HPS-Cheb, and the lifted
method three times less accurate.
Table~\ref{tab:num_largest2} adds two more wavenumbers at the same size and one at $\Nlam=200$ on
$128\times128$ leaves, where the variational methods were also solved by the sparse path.

\begin{table}[H]
\centering\small
\begin{tabular}{rrrccccc}
\toprule
$\Nlam$ & $\kappa$ & $\delta$ & HPS-Cheb & HPS-Leg & vHPS-closed & vHPS-lifted & vHPS-closed, sparse \\
\midrule
300 & 1888.06 & $\sci{2.1}{-5}$ & $\sci{1.5}{-11}$ & $\sci{1.5}{-11}$ & $\sci{1.8}{-11}$ & $\sci{1.5}{-11}$ & \\
400 & 2515.00 & $\sci{1.1}{-6}$ & $\sci{3.9}{-10}$ & $\sci{1.1}{-9}$ & $\sci{7.1}{-11}$ & $\sci{7.1}{-11}$ & \\
200 & 1261.61 & $\sci{3.5}{-5}$ & $\sci{3.1}{-10}$ & $\sci{1.0}{-9}$ & $\sci{2.9}{-12}$ & $\sci{2.0}{-11}$ & $\sci{1.9}{-12}$ \\
\bottomrule
\end{tabular}
\caption{Problem \PHelm{} at further wavenumbers: relative maximum error. $p=20$; $256\times256$ leaves
($N=26\,224\,641$) for $\Nlam=300$ and $400$, $128\times128$ leaves ($N=6\,558\,721$) for $\Nlam=200$. At
$\Nlam=400$ the wavenumber was taken at the median distance to the eigenvalues within one percent of $2\pi\cdot400$,
not by the rule of Section~\ref{sec:num_setup}.}
\label{tab:num_largest2}
\end{table}

At $\Nlam=300$ all four methods reach $\sci{1.5}{-11}$ to $\sci{1.8}{-11}$; at the other two wavenumbers the
variational methods are $5$ to $100$ times more accurate than the classical ones. At $\Nlam=200$ the
hierarchical solve of the closed-edge method is within a factor of $1.5$ of the sparse solve of the same
system.

\subsection{Rounding errors: deep hierarchies and high degree}
\label{sec:num_stability}

We now examine the level at which the error stagnates once the discretization error is below the level of
rounding errors, which we call the rounding floor, as a function of the depth of the hierarchy and of the
leaf degree. We use the Laplace problem \PLap{}, on which all leaves are identical, and the two problems on the
mapped domain, \PMapLap{} (coercive) and \PMapHelm{} (indefinite, $\kappa=8$), on which all leaves differ.

\subsubsection*{Deep hierarchies}
\begin{figure}[H]
\centering
\includegraphics[width=0.9\textwidth]{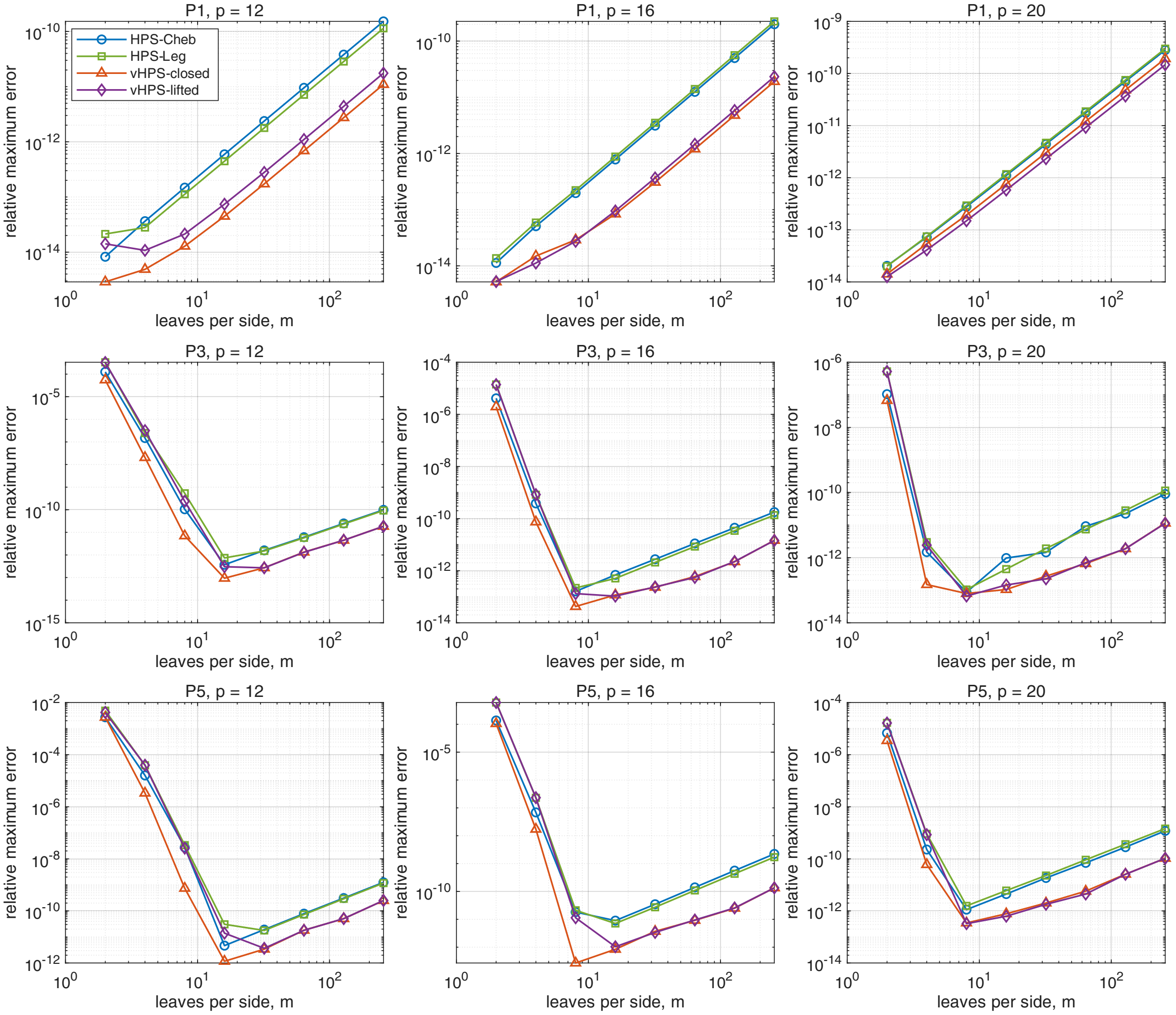}
\caption{Rounding floor against the number of leaves per side, for \PLap{}, \PMapLap{} and \PMapHelm{} at $p=12$, $16$ and $20$.}
\label{fig:num_floor_m}
\end{figure}

Table~\ref{tab:num_floor_m} and Figure~\ref{fig:num_floor_m} show the rounding floor on meshes up to
$256\times256$ leaves at $p=16$; the results at $p=12$ and $p=20$ are similar except as noted below.

\begin{table}[H]
\centering
\begin{tabular}{llcccc}
\toprule
Problem & Method & $m=16$ & $m=64$ & $m=128$ & $m=256$ \\
\midrule
\PLap{} & HPS-Cheb & $\sci{7.8}{-13}$ & $\sci{1.3}{-11}$ & $\sci{5.0}{-11}$ & $\sci{2.0}{-10}$ \\
\PLap{} & HPS-Leg & $\sci{8.8}{-13}$ & $\sci{1.4}{-11}$ & $\sci{5.6}{-11}$ & $\sci{2.2}{-10}$ \\
\PLap{} & vHPS-closed & $\sci{8.4}{-14}$ & $\sci{1.2}{-12}$ & $\sci{4.8}{-12}$ & $\sci{1.9}{-11}$ \\
\PLap{} & vHPS-lifted & $\sci{9.5}{-14}$ & $\sci{1.5}{-12}$ & $\sci{5.8}{-12}$ & $\sci{2.3}{-11}$ \\
\midrule
\PMapLap{} & HPS-Cheb & $\sci{6.9}{-13}$ & $\sci{1.1}{-11}$ & $\sci{4.4}{-11}$ & $\sci{1.8}{-10}$ \\
\PMapLap{} & HPS-Leg & $\sci{5.0}{-13}$ & $\sci{8.4}{-12}$ & $\sci{3.4}{-11}$ & $\sci{1.4}{-10}$ \\
\PMapLap{} & vHPS-closed & $\sci{1.2}{-13}$ & $\sci{5.9}{-13}$ & $\sci{2.2}{-12}$ & $\sci{1.5}{-11}$ \\
\PMapLap{} & vHPS-lifted & $\sci{1.1}{-13}$ & $\sci{5.5}{-13}$ & $\sci{2.2}{-12}$ & $\sci{1.4}{-11}$ \\
\midrule
\PMapHelm{} & HPS-Cheb & $\sci{9.0}{-12}$ & $\sci{1.4}{-10}$ & $\sci{5.6}{-10}$ & $\sci{2.2}{-9}$ \\
\PMapHelm{} & HPS-Leg & $\sci{7.1}{-12}$ & $\sci{1.1}{-10}$ & $\sci{4.3}{-10}$ & $\sci{1.7}{-9}$ \\
\PMapHelm{} & vHPS-closed & $\sci{8.4}{-13}$ & $\sci{9.2}{-12}$ & $\sci{2.5}{-11}$ & $\sci{1.3}{-10}$ \\
\PMapHelm{} & vHPS-lifted & $\sci{1.0}{-12}$ & $\sci{9.5}{-12}$ & $\sci{2.6}{-11}$ & $\sci{1.3}{-10}$ \\
\bottomrule
\end{tabular}
\caption{Rounding floor (relative maximum error) at $p=16$ on meshes of $m\times m$ leaves. The total
numbers of points are $N=66\,049$, $1\,050\,625$, $4\,198\,401$ and $16\,785\,409$ for $m=16$, $64$, $128$
and $256$.}
\label{tab:num_floor_m}
\end{table}

For the two classical methods the floor grows by a factor of $4$ with every doubling of $m$ on all three
problems, in step with the growth of the condition number of the skeleton system
(Appendix~\ref{sec:num_conditioning}). For the two variational methods the same holds on \PLap{}. On \PMapLap{} and \PMapHelm{}
their floor grows more slowly: at $p=16$ and $20$ it grows by a factor of $80$ to $170$ over the range from
$m=16$ to $m=256$, against about $250$ for the classical methods, with an irregular growth between $2.7$ and
$6.6$ per doubling.

On the two problems with differing leaves, the floor of the variational methods is lower than that of the
classical methods by a factor of $5$ to $22$ at $m=256$, at all three degrees. On \PLap{} the difference depends
on the degree: a factor of $6$ to $14$ at $p=12$ and $16$, and $2$ at most at $p=20$. A separate examination of the
skeleton system for \PLap{} shows that the floor error is produced by the rounding errors in the entries of the
skeleton matrix and lies almost entirely along its lowest eigenvector; when all leaves are identical their
rounding errors are identical too and add up coherently, so that the level of the floor depends on a single
rounding error per degree.

\subsubsection*{High degree}
On $16\times16$ leaves we ran every degree from $4$ to $30$; Appendix~\ref{sec:num_floor_p} gives the figure and
the table. No method loses stability up to $p=30$: every run completes, every Cholesky factorization in the merges of
the variational methods succeeds, and on $16\times16$ leaves no floor exceeds $10^{-10}$. On the two
problems with differing leaves, the floor of the variational methods is flatter in $p$ and lower at high
degree: neighboring degrees differ by a factor of at most $6.3$, against $9$ to $25$ for the classical
methods, and at $p=30$ the floors of the variational methods are a factor of $40$ to $70$ below those of
the classical methods. On \PLap{} and \PHelm{}, where all leaves are identical, the floors of the four methods are
comparable, and all of them scatter by factors of $10$ to $65$ between neighboring degrees.

In summary, the rounding floor of the variational methods is never clearly above that of the classical
methods in these experiments, and on problems whose leaves differ it is lower by about one order of
magnitude at every mesh size from $16\times16$ to $256\times256$ leaves. The growth of the floor with the
depth of the hierarchy is the same for all four methods on the finest meshes.

\subsection{Computational cost}
\label{sec:num_cost}

Table~\ref{tab:num_cost} reports the cost of the four methods for the variable-medium Helmholtz problem \PMedium{} on
$128\times128$ and $256\times256$ leaves. The build stage constructs the solution operators of all boxes; it
consists of the leaf computations and the merges. The solve stage applies the stored operators to given
boundary data. Each time is the fastest of several repetitions (three at $m=128$, two at $m=256$). The code
allocates the storage of all retained operators before they are computed.

\begin{table}[H]
\centering\small
\begin{tabular}{rrrlrrrrr}
\toprule
$p$ & $m$ & $N$ & Method & Leaves (s) & Merges (s) & Build (s) & Solve (s) & Storage (GiB) \\
\midrule
12 & 128 & 2\,362\,369 & HPS-Cheb & 6.0 & 5.9 & 13.9 & 0.18 & 1.47 \\
12 & 128 & 2\,362\,369 & HPS-Leg & 6.4 & 5.8 & 14.3 & 0.17 & 1.47 \\
12 & 128 & 2\,362\,369 & vHPS-closed & 9.6 & 13.3 & 24.9 & 0.19 & 1.65 \\
12 & 128 & 2\,362\,369 & vHPS-lifted & 11.9 & 8.5 & 22.6 & 0.16 & 1.47 \\
\midrule
12 & 256 & 9\,443\,329 & HPS-Cheb & 25.8 & 34.0 & 68.2 & 0.80 & 6.30 \\
12 & 256 & 9\,443\,329 & HPS-Leg & 31.9 & 40.1 & 82.0 & 0.68 & 6.30 \\
12 & 256 & 9\,443\,329 & vHPS-closed & 42.1 & 115.8 & 167.0 & 0.84 & 7.11 \\
12 & 256 & 9\,443\,329 & vHPS-lifted & 80.4 & 68.9 & 159.4 & 0.71 & 6.30 \\
\midrule
20 & 128 & 6\,558\,721 & HPS-Cheb & 35.3 & 21.1 & 60.9 & 0.41 & 5.68 \\
20 & 128 & 6\,558\,721 & HPS-Leg & 38.0 & 19.8 & 62.4 & 0.40 & 5.68 \\
20 & 128 & 6\,558\,721 & vHPS-closed & 55.8 & 31.9 & 92.2 & 0.43 & 6.07 \\
20 & 128 & 6\,558\,721 & vHPS-lifted & 68.5 & 29.0 & 102.3 & 0.40 & 5.68 \\
\midrule
20 & 256 & 26\,224\,641 & HPS-Cheb & 197.9 & 184.9 & 401.2 & 1.72 & 23.97 \\
20 & 256 & 26\,224\,641 & HPS-Leg & 218.2 & 158.3 & 395.6 & 1.67 & 23.97 \\
20 & 256 & 26\,224\,641 & vHPS-closed & 307.8 & 258.3 & 584.7 & 1.75 & 25.65 \\
20 & 256 & 26\,224\,641 & vHPS-lifted & 493.2 & 230.4 & 742.2 & 1.63 & 23.97 \\
\bottomrule
\end{tabular}
\caption{Cost for problem \PMedium{}: time of the leaf computations and of the merges, total time of the build
(which also includes the construction of the tree and the allocation of storage), time of one solve, and
storage of the retained operators.}
\label{tab:num_cost}
\end{table}

The solve times of the four methods agree within $25$ percent at $p=12$ and within $7$ percent at $p=20$. The
storage is identical for the three methods with the same skeleton and $7$ to $13$ percent larger for the
closed-edge method. The test problem has zero body load, so none of the four methods retains body-load
operators in these runs. The storage savings at internal nodes from the transpose relation in Section~\ref{sec:conditioning}
are therefore not reflected in these measurements. Since the test problem is indefinite, the merge timings
also do not measure the benefits of positive definite elimination discussed in the same section.
The build of the variational methods takes $1.5$ to $1.85$ times as long as that of
HPS-Cheb on $128\times128$ leaves, and $1.5$ to $2.5$ times on $256\times256$ leaves. Most of the additional
time is spent on the leaves, where the variational methods assemble the energy matrix in addition to solving
the collocation problem. Appendix~\ref{sec:num_timings} reports the smaller meshes and lists features of the
timings on the largest mesh that we do not understand.

\subsubsection*{A sparse direct solver in place of the merges}
For the two variational methods the skeleton system can also be assembled as a sparse matrix and factored by
a general sparse direct solver; the leaf computations are the same in both cases.
Table~\ref{tab:num_cost_sparse} compares the merge stage with \textsc{Matlab}'s backslash, which uses the
multifrontal solver MA57 for this symmetric indefinite matrix.

\begin{table}[H]
\centering\small
\begin{tabular}{lrrrrrrr}
\toprule
 & & & & \multicolumn{2}{c}{Time (s)} & \multicolumn{2}{c}{Peak memory (GB)} \\
Method & $p$ & $m$ & $N$ & merges & sparse factorization & hierarchical & sparse \\
\midrule
vHPS-closed & 12 & 128 & 2\,362\,369 & 13.1 & 6.5 & 3.1 & 4.9 \\
vHPS-closed & 12 & 256 & 9\,443\,329 & 110.3 & 32.7 & 10.7 & 18.2 \\
vHPS-closed & 20 & 128 & 6\,558\,721 & 32.3 & 18.9 & 8.7 & 13.8 \\
vHPS-closed & 20 & 256 & 26\,224\,641 & 254.0 & -- & 33.9 & -- \\
\midrule
vHPS-lifted & 12 & 128 & 2\,362\,369 & 8.1 & 5.5 & 3.0 & 4.4 \\
vHPS-lifted & 12 & 256 & 9\,443\,329 & 55.0 & 26.2 & 9.9 & 16.0 \\
vHPS-lifted & 20 & 128 & 6\,558\,721 & 29.3 & 17.1 & 8.1 & 12.8 \\
vHPS-lifted & 20 & 256 & 26\,224\,641 & 231.0 & -- & 31.6 & -- \\
\bottomrule
\end{tabular}
\caption{The merge stage of the hierarchical solver against the factorization of the same skeleton matrix
by \textsc{Matlab}'s sparse direct solver (backslash), for problem \PHelm{} at $\Nlam=20$. The peak memory is that of
the whole computation. The sparse solver was not run at $p=20$ on $256\times256$ leaves, where its peak memory
was estimated to exceed the limit of $40$ GB that we set.}
\label{tab:num_cost_sparse}
\end{table}

The sparse solver factors the skeleton matrix $1.5$ to $3.4$ times faster than our merge stage; on a coercive
problem, where it uses a sparse Cholesky factorization, it is $3.5$ to $6$ times faster
(Appendix~\ref{sec:num_sparse}). A subsequent solve costs about the same with the two approaches, $0.2$ to
$1$ second on the meshes where both were run. The two approaches are equally accurate here. The hierarchical solver needs less
memory, by a factor of $1.5$ to $1.7$ in the peak, and it solves the problem with $p=20$ on $256\times256$
leaves within $34$ GB. The corresponding sparse runs were omitted because their estimated peak memory
exceeded our $40$ GB limit. Our merge stage is written for
clarity in dense \textsc{Matlab} code and has not been tuned, so the comparison shows what a general sparse
solver achieves on the same system and is not a statement about hierarchical solvers in general. The
classical methods have no sparse path in our code.

\subsubsection*{Cost at equal accuracy}
At equal accuracy the comparison between the methods is different from that of Table~\ref{tab:num_cost}, since
the variational methods need fewer points (Section~\ref{sec:num_helmholtz}). If the cost of the build grows
like $N^{3/2}$, the factor of $0.50$ in the number of grid points needed by the closed-edge method at $p=20$
and $\Nlam=100$ for $10^{-9}$ offsets a build that is $1.5$ to $1.85$ times slower, and the estimated build
cost at equal accuracy is about $0.53$ to $0.65$ times that of HPS-Cheb; for the lifted method the two effects about cancel. This is an
estimate from the measurements, not a measurement.

\subsection{Triangular patches and local refinement}
\label{sec:num_triangles_main}

The formulation is not tied to tensor-product rectangular patches. The skeleton assembly only requires a local trace-to-solution map and a local energy matrix on each patch. Appendix~\ref{app:triangular} describes a closed-edge triangular discretization based on total-degree polynomials. On a polygonal S-bend with a smooth manufactured solution, the absolute $L^2$ error decreases to about $10^{-12}$ at degree $p=6$ on a fixed mesh of $1024$ triangles.

To illustrate local refinement, we also solve a problem on an L-shaped domain with an exact reentrant-corner singularity. We compare a quasi-uniform mesh of $138$ triangles with a mesh of $246$ triangles refined toward the corner. The latter gives absolute $L^2$ errors smaller by factors of $2.2$ to $9.4$ for $p=3,4,6,8$. Figures~\ref{fig:tri-lshape-mesh} and~\ref{fig:tri-lshape-singular} show the refined mesh and the errors. The two meshes have different numbers of triangles, so this is not a comparison at equal computational cost.

\section{Discussion and outlook}
\label{sec:discussion}

By replacing the pointwise flux equilibrium conditions of classical HPS
with a variational equation on the mesh skeleton, we obtain a
discretization that inherits the symmetry and, for coercive problems,
the positive definiteness of the continuous problem. The local spectral
collocation solves and the hierarchical direct solver architecture of
classical HPS are retained. The variational formulation provides a
basis for rigorous stability and convergence analysis, and positive
definiteness is preserved throughout the hierarchical elimination.

Both the closed-edge and lifted formulations attain convergence of
order $h^q$ in energy and $h^{q+1}$ in $L^2$ for smooth solutions of
the scalar-diffusion problems considered in our analysis. Here $q$
denotes the degree of the independent trace data, with leaf degree
$p=q$ for the closed-edge formulation and $p=q+2$ for the lifted
formulation. The closed-edge formulation is generally the more
accurate at equal leaf degree, while the lifted formulation retains
the block sparsity pattern of corner-free classical HPS.

The numerical experiments demonstrate that the variational
formulations retain the high accuracy and computational efficiency
of classical HPS. Both methods work well at high polynomial degrees,
and on problems with nonidentical leaves they typically exhibit
substantially lower rounding-error floors than classical HPS.
For the Helmholtz problems tested, the variational formulations often
attain a prescribed accuracy on coarser meshes, which can offset the
additional cost of building the local operators. The symmetric
skeleton systems can also be solved efficiently using general-purpose
sparse direct solvers.

The compression experiments in Appendix~\ref{app:schur_compress}
indicate that both variational formulations retain the rank structure
exploited by accelerated classical HPS solvers. Although the numerical
ranks are somewhat higher, their dependence on accuracy and separator
size is similar over the range tested. Developing rank-structured
direct solvers for vHPS and extending the formulations and their
analysis to three dimensions are natural next steps. The lifted
formulation is particularly attractive in three dimensions, where
organizing the independent trace unknowns exclusively on open faces,
without separate edge and corner variables, simplifies the structure
of the hierarchical elimination.

For Helmholtz problems, the use of Dirichlet traces makes both
classical and variational HPS susceptible to artificial resonances
on boxes in the hierarchy. We are currently developing a variational
formulation based on impedance traces to address this difficulty.

The variational coupling is not tied to a particular patch geometry
or local discretization. The experiments on triangular meshes in
Appendix~\ref{app:triangular} demonstrate the potential for treating
more general domains and for local refinement near singularities.
Extending the convergence theory to such meshes and developing
efficient high-order local solvers are subjects of ongoing work.

\subsection*{Use of generative AI}
In preparing this article, the authors used generative AI tools
(ChatGPT and Codex from OpenAI, and Claude from Anthropic) to assist
with mathematical analysis, software development, numerical
experimentation, and the preparation of the manuscript.
The authors take full responsibility for its contents.

\appendix

\section{Local collocation estimates on rectangular patches}
\label{app:local}

This appendix supplies the local estimates used in Theorems~\ref{thm:energy} and~\ref{thm:lifted_energy}. We work with the scalar-diffusion model \eqref{eq:scalar_diffusion_common}, smooth coefficients, fixed degree $p\ge2$, and tensor-product Chebyshev--Lobatto collocation. The patches are axis-aligned rectangles with aspect ratios bounded by $C_{\rm ar}$. The local arguments concern a single patch and use only this bound. Constants may depend on $p$, $C_{\rm ar}$, and the coefficient bounds, but not on the patch diameter.

\subsection*{A reference-element inverse estimate}

Let $\widehat K=(-1,1)^2$. Write the side lengths of a patch $\Omega_\tau$ as $2\rho_{\tau,1}$ and $2\rho_{\tau,2}$, and let $x_\tau$ be its center. The affine map and aspect parameter are
\begin{equation}
\label{eq:rect_affine_map}
 F_\tau(\widehat x)
 =x_\tau+\diag(\rho_{\tau,1},\rho_{\tau,2})\widehat x,
 \qquad
 \vartheta_\tau=\left(\frac{\rho_{\tau,1}}{\rho_{\tau,2}}\right)^2.
\end{equation}
Thus $h_\tau=2(\rho_{\tau,1}^2+\rho_{\tau,2}^2)^{1/2}$, both half-side lengths are comparable to $h_\tau$, and $C_{\rm ar}^{-2}\le\vartheta_\tau\le C_{\rm ar}^2$.

Let $D_p^{(2)}$ be the one-dimensional Chebyshev--Lobatto second-derivative matrix restricted to the interior nodes after homogeneous Dirichlet values have been eliminated. Its eigenvalues $\lambda_i$ are real, negative, and distinct~\cite{gottlieb_lustman_1983}; see also~\cite[Sec.~2]{weideman_trefethen_1988}. With a tensor ordering in which $D_p^{(2)}\otimes I$ differentiates in the first coordinate, the reference matrix for the scaled frozen Laplacian is
\begin{equation}
\label{eq:ref_poisson_matrix_appendix}
 B_\Delta(\vartheta)
 =-\bigl(D_p^{(2)}\otimes I+\vartheta I\otimes D_p^{(2)}\bigr).
\end{equation}
Its eigenvalues are $-\lambda_i-\vartheta\lambda_j>0$ for every $\vartheta>0$. Hence $B_\Delta(\vartheta)$ is nonsingular. For fixed $p$, its inverse depends continuously on $\vartheta$, so it is uniformly bounded on the compact interval $[C_{\rm ar}^{-2},C_{\rm ar}^2]$. Finite-dimensional norm equivalence therefore gives
\begin{equation}
\label{eq:ref_inverse_poisson_appendix}
 \|\widehat v_p\|_{H^1(\widehat K)}
 \le C\|B_\Delta(\vartheta_\tau)\widehat v_I\|_{\ell^2},
 \qquad \widehat v_p\in Q_p(\widehat K)\cap H^1_0(\widehat K),
\end{equation}
where $\widehat v_I$ denotes the interior nodal values. The constant is uniform over the allowed aspect ratios; no limit in $p$ is involved.

For $v_p\in Q_p(\Omega_\tau)\cap H^1_0(\Omega_\tau)$, put $\widehat v_p=v_p\circ F_\tau$ and define the scaled variable-coefficient matrix by
\begin{equation}
\label{eq:scaled_local_matrix_appendix}
 \widehat B_\tau\widehat v_I
 =\rho_{\tau,1}^2\{\calL v_p(x_i)\}_{i\in J_\tau^{\rm int}}.
\end{equation}
Expanding $\calL=-a\Delta-\nabla a\cdot\nabla+c$ gives
\begin{equation}
\label{eq:local_matrix_perturb_appendix}
 \widehat B_\tau=a(x_\tau)B_\Delta(\vartheta_\tau)+\calE_\tau,
 \qquad
 \|\calE_\tau\|_2\le Ch_\tau.
\end{equation}
Indeed, the variation of $a$ across $\Omega_\tau$ is $O(h_\tau)$; the scaled first-derivative coefficients contain the factors $\rho_{\tau,1}$ and $\rho_{\tau,1}^2/\rho_{\tau,2}$, both $O(h_\tau)$; and the reaction term is multiplied by $\rho_{\tau,1}^2=O(h_\tau^2)$. All reference differentiation matrices have fixed size, and the aspect-ratio bound makes these estimates uniform.

Since $a(x_\tau)\ge a_0>0$, the frozen matrices are uniformly invertible. The elementary perturbation bound for matrix inverses gives $h_0>0$ such that, whenever $h_\tau\le h_0$,
\begin{equation}
\label{eq:scaled_inverse_appendix}
 \|\widehat v_p\|_{H^1(\widehat K)}
 \le C\|\widehat B_\tau\widehat v_I\|_{\ell^2},
 \qquad \widehat v_p\in Q_p(\widehat K)\cap H^1_0(\widehat K).
\end{equation}
Both $C$ and $h_0$ are uniform in $\tau$. Scaling back to the physical rectangle, using bounded aspect ratios and $\rho_{\tau,1}\asymp h_\tau$, yields
\begin{equation}
\label{eq:local_inverse_appendix}
 \|v_p\|_{a,\tau}
 \le C h_\tau^2\|\{\calL v_p(x_i)\}_{i\in J_\tau^{\rm int}}\|_{\ell^2(J_\tau^{\rm int})},
 \qquad v_p\in Q_p(\Omega_\tau)\cap H^1_0(\Omega_\tau).
\end{equation}
This proves local solvability and the zero-boundary inverse estimate used in the main text.

\subsection*{Interpolation and residual estimates}

Let $\Pi_\tau u\in Q_p(\Omega_\tau)$ be the tensor-product Chebyshev--Lobatto interpolant of $u$ on $\Omega_\tau$. Its trace is exactly the closed-edge trace interpolant used in the skeleton space, so
\begin{equation}
\label{eq:Pi_trace_appendix}
 \gamma(\Pi_\tau u) = I^{\partial}_{p,\tau}(\gamma(u)).
\end{equation}
For $u\in C^2(\overline{\Omega_\tau})\cap W^{p+1,\infty}(\Omega_\tau)$ and fixed $p$, the affine-family Lagrange interpolation estimates of Ciarlet~\cite[Thms.~3.1.5--3.1.6]{ciarlet_1978}, equivalently the tensor-product Chebyshev interpolation estimates in Canuto, Hussaini, Quarteroni, and Zang~\cite[Ch.~6]{canuto_hussaini_quarteroni_zang_2006}, give, for $m=0,1,2$,
\begin{equation}
\label{eq:interp_winf_appendix}
 \max_{|\alpha|=m}\|D^\alpha(u-\Pi_\tau u)\|_{L^\infty(\Omega_\tau)}
 \le C h_\tau^{p+1-m}\|u\|_{W^{p+1,\infty}(\Omega_\tau)}.
\end{equation}
In particular, since $|\Omega_\tau|^{1/2}\asymp h_\tau$ under the aspect-ratio bound,
\begin{equation}
\label{eq:interp_energy_appendix}
 \|u-\Pi_\tau u\|_{a,\tau}
 \le C h_\tau^{p+1}\|u\|_{W^{p+1,\infty}(\Omega_\tau)}.
\end{equation}

The same interpolation estimate controls the strong residual. Put $w=u-\Pi_\tau u$. For the simplified scalar-diffusion model \eqref{eq:scalar_diffusion_common},
\begin{equation}
\label{eq:residual_expansion_appendix}
 \calL w = -a\Delta w - \nabla a\cdot\nabla w + cw.
\end{equation}
Using \eqref{eq:interp_winf_appendix} with $m=0,1,2$ and the coefficient bounds gives
\begin{equation}
\label{eq:residual_winf_appendix}
 \|\calL(u-\Pi_\tau u)\|_{L^\infty(\Omega_\tau)}
 \le C h_\tau^{p-1}\|u\|_{W^{p+1,\infty}(\Omega_\tau)}.
\end{equation}
This estimate motivates the $W^{p+1,\infty}$ regularity used here: point collocation asks for pointwise control of the differentiated interpolation error.

\subsection*{Completion of the local reconstruction estimate}

Let $R_\tau u\in Q_p(\Omega_\tau)$ be the exact-trace local collocation reconstruction: it has boundary trace $I^{\partial}_{p,\tau}(\gamma(u))$ and satisfies
\begin{equation}
\label{eq:R_colloc_appendix}
 \calL R_\tau u(x_i)=\calL u(x_i),
 \qquad i\in J_\tau^{\rm int}.
\end{equation}
Set
\begin{equation}
 e_\tau=R_\tau u-\Pi_\tau u.
\end{equation}
By \eqref{eq:Pi_trace_appendix}, $e_\tau\in Q_p(\Omega_\tau)\cap H^1_0(\Omega_\tau)$. At the interior collocation nodes,
\begin{equation}
\label{eq:error_residual_appendix}
 \calL e_\tau(x_i)
 =\calL(u-\Pi_\tau u)(x_i),
 \qquad i\in J_\tau^{\rm int}.
\end{equation}
Applying the inverse estimate \eqref{eq:local_inverse_appendix}, using \eqref{eq:residual_winf_appendix}, and observing that the number of interior collocation nodes depends only on $p$, we obtain
\begin{align}
\label{eq:eK_bound_appendix_new}
 \|e_\tau\|_{a,\tau}
 &\le C h_\tau^2
 \|\{\calL(u-\Pi_\tau u)(x_i)\}_{i\in J_\tau^{\rm int}}\|_{\ell^2(J_\tau^{\rm int})} \\
 &\le C h_\tau^{p+1}\|u\|_{W^{p+1,\infty}(\Omega_\tau)}.
\end{align}
Together with \eqref{eq:interp_energy_appendix}, this yields the local estimate
\begin{equation}
\label{eq:local_reconstruction_winf_appendix}
 \|u-R_\tau u\|_{a,\tau}
 \le C h_\tau^{p+1}\|u\|_{W^{p+1,\infty}(\Omega_\tau)}.
\end{equation}

Summing this local estimate gives the global bound used in Theorem~\ref{thm:energy}, as shown in its proof.

\subsection*{Two consequences used in the lifted analysis}

The analysis of the lifted formulation in Section~\ref{sec:lifted} uses two further consequences of the arguments above. Both concern a rectangular patch $\Omega_\tau$ with bounded aspect ratio and $h_\tau\le h_0$.

\emph{Reduced regularity.} The regularity index $p+1$ enters the estimates above only through the interpolation estimate \eqref{eq:interp_winf_appendix}. If $u\in C^2(\overline{\Omega_\tau})\cap W^{s,\infty}(\Omega_\tau)$ for an integer $2\le s\le p+1$, the same estimate holds with $h_\tau^{s-m}\|u\|_{W^{s,\infty}(\Omega_\tau)}$ on the right-hand side, and the remaining steps are unchanged. Hence
\begin{align}
\label{eq:interp_reduced}
 \seminorm{u-\Pi_\tau u}_{H^1(\Omega_\tau)}+h_\tau^{-1}\|u-\Pi_\tau u\|_{L^2(\Omega_\tau)}
 &\le C h_\tau^{s}\|u\|_{W^{s,\infty}(\Omega_\tau)},\\
\label{eq:local_reconstruction_reduced}
 \|u-R_\tau u\|_{a,\tau}
 &\le C h_\tau^{s}\|u\|_{W^{s,\infty}(\Omega_\tau)}.
\end{align}

\emph{Stability of the extension.} The collocation harmonic extension is bounded, uniformly in the patch size, in the scaled trace norm \eqref{eq:scaled_trace_norm}.

\begin{lemma}[Stability of the collocation harmonic extension]
\label{lem:extension_stability}
Assume the scalar-diffusion model \eqref{eq:scalar_diffusion_common} with smooth coefficients, fixed $p\ge2$, and a rectangular patch $\Omega_\tau$ with the aspect-ratio bound above and $h_\tau\le h_0$. Then, for every $\xi\in M_p(\partial\Omega_\tau)$,
\begin{equation}
\label{eq:extension_stability}
 \|H_\tau^{\rm col}\xi\|_{a,\tau}\le C\,\|\xi\|_{1/2,\partial\Omega_\tau},
\end{equation}
with $C$ independent of $h_\tau$.
\end{lemma}

\begin{proof}
Let $v=H_\tau^{\rm col}\xi$ and $\widehat v=v\circ F_\tau$. Split the nodal values of $\widehat v$ on the reference Chebyshev--Lobatto grid into the interior values $\widehat v_I$ and the boundary values $\widehat v_B$; the latter are the nodal values of the pulled-back trace $\widehat\xi$. Multiplying the collocation equations $\calL v(x_i)=0$ by $\rho_{\tau,1}^2$, as in \eqref{eq:scaled_local_matrix_appendix}, gives
\begin{equation}
 \widehat B_\tau\widehat v_I+\widehat B_{\tau,B}\,\widehat v_B=0,
\end{equation}
where $\widehat B_\tau$ is the matrix \eqref{eq:scaled_local_matrix_appendix} and $\widehat B_{\tau,B}$ collects the columns of the same scaled collocation operator that act on the boundary values. The matrix $\widehat B_{\tau,B}$ is assembled from fixed reference differentiation matrices, bounded coefficients, and the bounded aspect parameter, so $\|\widehat B_{\tau,B}\|_2\le C$. By \eqref{eq:scaled_inverse_appendix}, $\widehat B_\tau$ is invertible with $\|\widehat B_\tau^{-1}\|_2\le C$ for $h_\tau\le h_0$. Hence $\|\widehat v_I\|_{\ell^2}\le C\|\widehat v_B\|_{\ell^2}$. Norm equivalence on the fixed finite-dimensional spaces $Q_p(\widehat K)$ and $M_p(\partial\widehat K)$ now gives
\begin{equation}
 \|\widehat v\|_{H^1(\widehat K)}
 \le C\bigl(\|\widehat v_I\|_{\ell^2}+\|\widehat v_B\|_{\ell^2}\bigr)
 \le C\|\widehat v_B\|_{\ell^2}
 \le C\|\widehat\xi\|_{H^{1/2}(\partial\widehat K)}.
\end{equation}
Scaling back to $\Omega_\tau$, the energy norm $\|v\|_{a,\tau}$ is bounded by $C\|\widehat v\|_{H^1(\widehat K)}$, and $\|\widehat\xi\|_{H^{1/2}(\partial\widehat K)}$ is equivalent to $\|\xi\|_{1/2,\partial\Omega_\tau}$. This proves \eqref{eq:extension_stability}.
\end{proof}

\section{Triangular patch experiments}
\label{app:triangular}

We describe a triangular leaf solver for the closed-edge formulation and test it on two polygonal domains: an S-bend with a smooth solution and an L-shaped domain with a reentrant-corner singularity. These experiments lie outside the scope of the rectangular-patch convergence theory.

\subsection{Closed-edge triangular vHPS discretization}

On a triangular patch $\Omega_\tau$, we use the space $\PP_p(\Omega_\tau)$ of total-degree polynomials of degree at most $p$. The trace is represented by the Chebyshev--Lobatto nodes on each edge, with the vertex values shared. There are $3p$ distinct trace nodes, leaving
\[
 \dim\PP_p(\Omega_\tau)-3p
 =\frac{(p+1)(p+2)}2-3p=\frac{(p-1)(p-2)}2
\]
interior collocation equations. This is the dimension of the bubble space $\lambda_1\lambda_2\lambda_3\PP_{p-3}(\Omega_\tau)$ for $p\ge3$, where $\lambda_1,\lambda_2,\lambda_3$ are the barycentric coordinates.

\begin{figure}[H]
 \centering
 \includegraphics[width=0.36\textwidth]{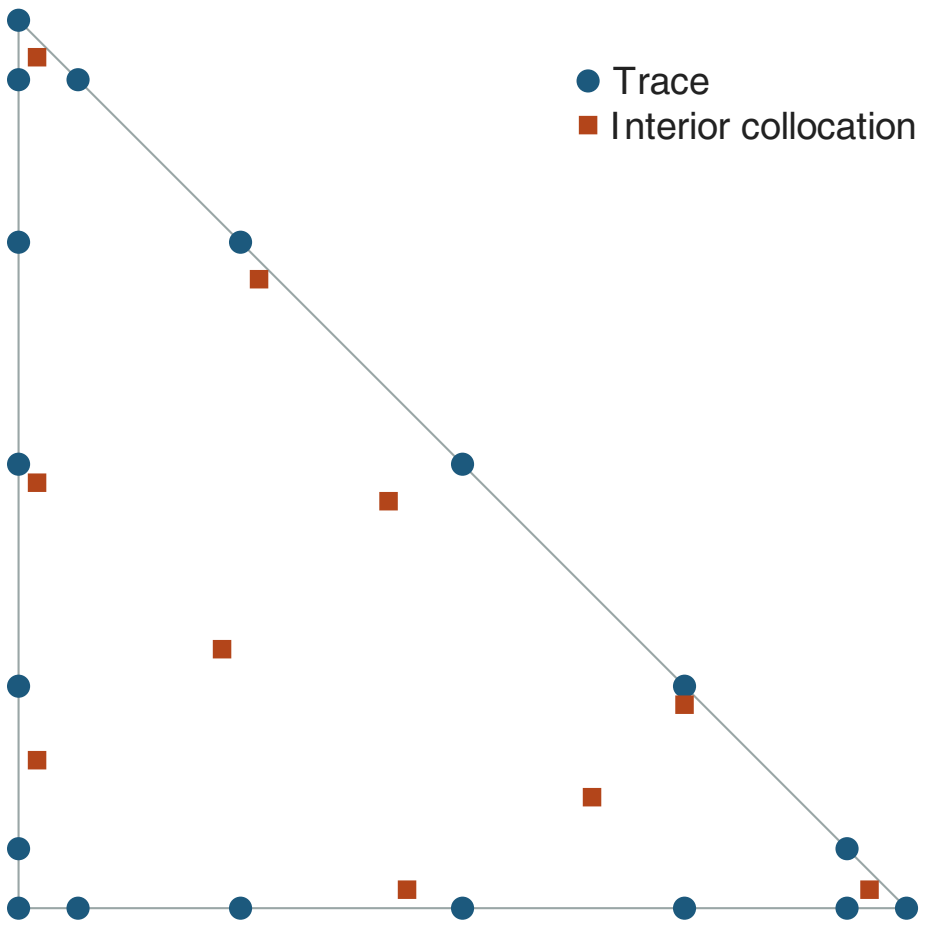}
 \caption{Reference triangular patch at $p=6$, with $18$ distinct Chebyshev--Lobatto trace nodes and $10$ interior collocation nodes selected by pivoted QR.}
 \label{fig:tri-reference-nodes}
\end{figure}

On the reference triangle $\{(r,s):r>0,\ s>0,\ r+s<1\}$, we construct an $L^2$-orthonormal polynomial basis by orthonormalizing the total-degree monomials. We form a basis for the bubble space from the null space of the trace evaluation matrix in these coordinates. We evaluate the negative reference Laplacian of the bubble basis on the candidate lattice $(i,j)/(8p)$, with $i,j$ positive integers and $i+j<8p$. Column-pivoted QR of the transpose of the resulting evaluation matrix selects $(p-1)(p-2)/2$ interior collocation nodes. The selected nodes are fixed for each degree and mapped affinely to every physical triangle, where we collocate the physical differential operator $-\Delta+1$. Figure~\ref{fig:tri-reference-nodes} shows the nodes for $p=6$.

The local solution operator and particular solution are obtained by imposing the trace values and the interior collocation equations. In the modal coordinates, the local energy matrix and load vector are computed by quadrature. The skeleton matrix and right-hand side are then formed as in Section~\ref{sec:closed}, with local matrix $\mtx{A}_\tau=\mtx{S}_\tau^T\mtx{K}_\tau\mtx{S}_\tau$. Adjacent triangles share the degrees of freedom on their common edge, including the endpoints. We use Duffy-product Gauss quadrature of order $\max(18,2p+8)$ in each coordinate for assembly and $\max(26,2p+12)$ for error measurement. Unlike the rectangular experiments, we report absolute quadrature $L^2$ errors and the maximum absolute error sampled at the interior error quadrature points.

\subsection{Smooth manufactured solution on an S-bend}

\begin{figure}[H]
 \centering
 \includegraphics[width=0.72\textwidth]{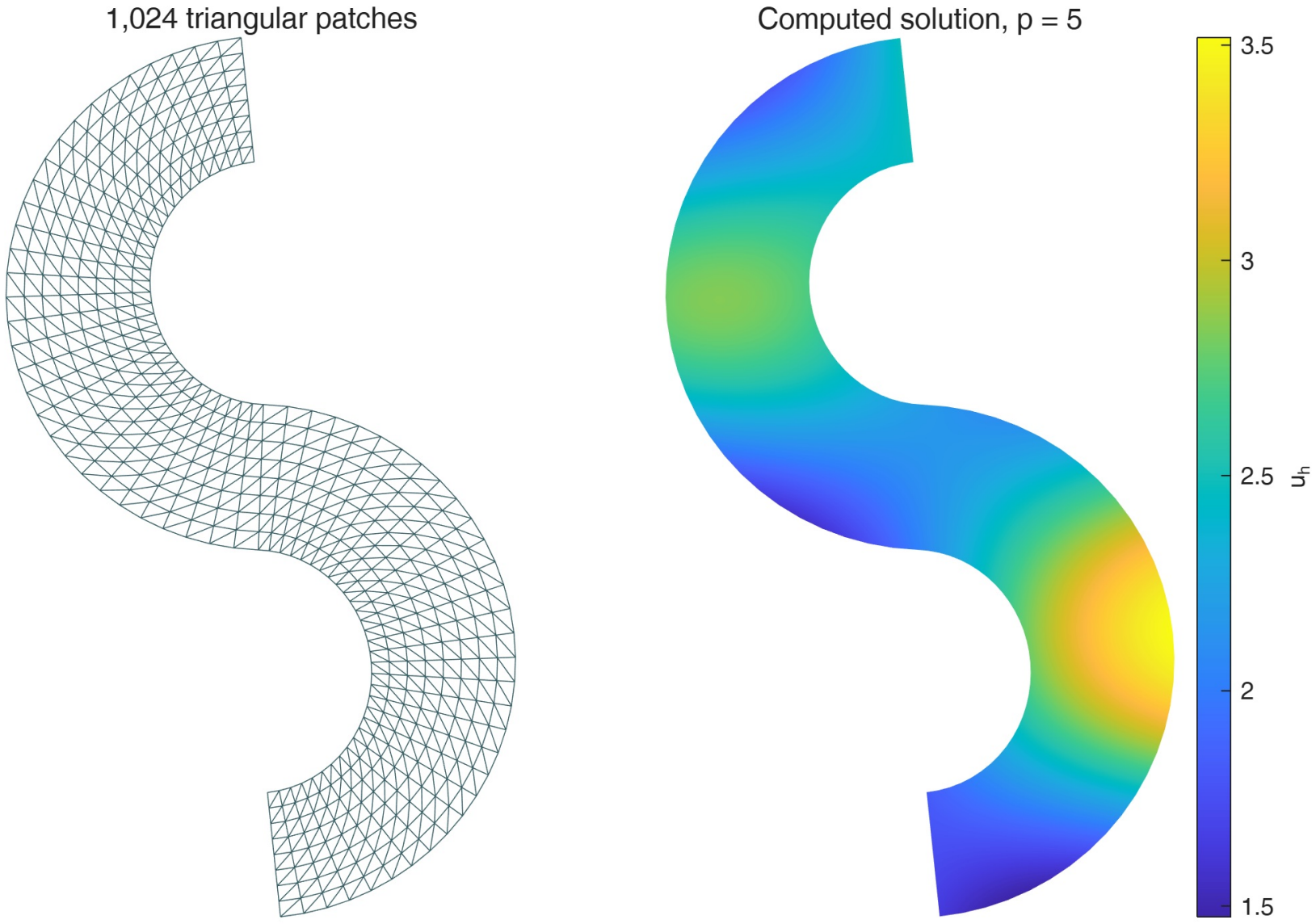}
 \caption{Triangular S-bend mesh with $1024$ patches (left) and the computed smooth manufactured solution at $p=5$ (right).}
 \label{fig:tri-sbend-mesh}
\end{figure}

We solve $-\Delta u+u=g$ on a polygonal S-bend with forcing and Dirichlet data taken from the smooth solution
\[
 u(x,y)=\exp(x+0.5y)+\sin(2\pi x)\cos(3\pi y).
\]
A strip of $64$ longitudinal and $8$ transverse cells gives $1024$ triangles. The minimum angle is $29.7^\circ$, and the longest edge has length $0.0301$, slightly less than one quarter of the minimum strip width. Figure~\ref{fig:tri-sbend-mesh} shows the mesh and a computed solution.

\begin{figure}[H]
 \centering
 \includegraphics[width=0.52\textwidth]{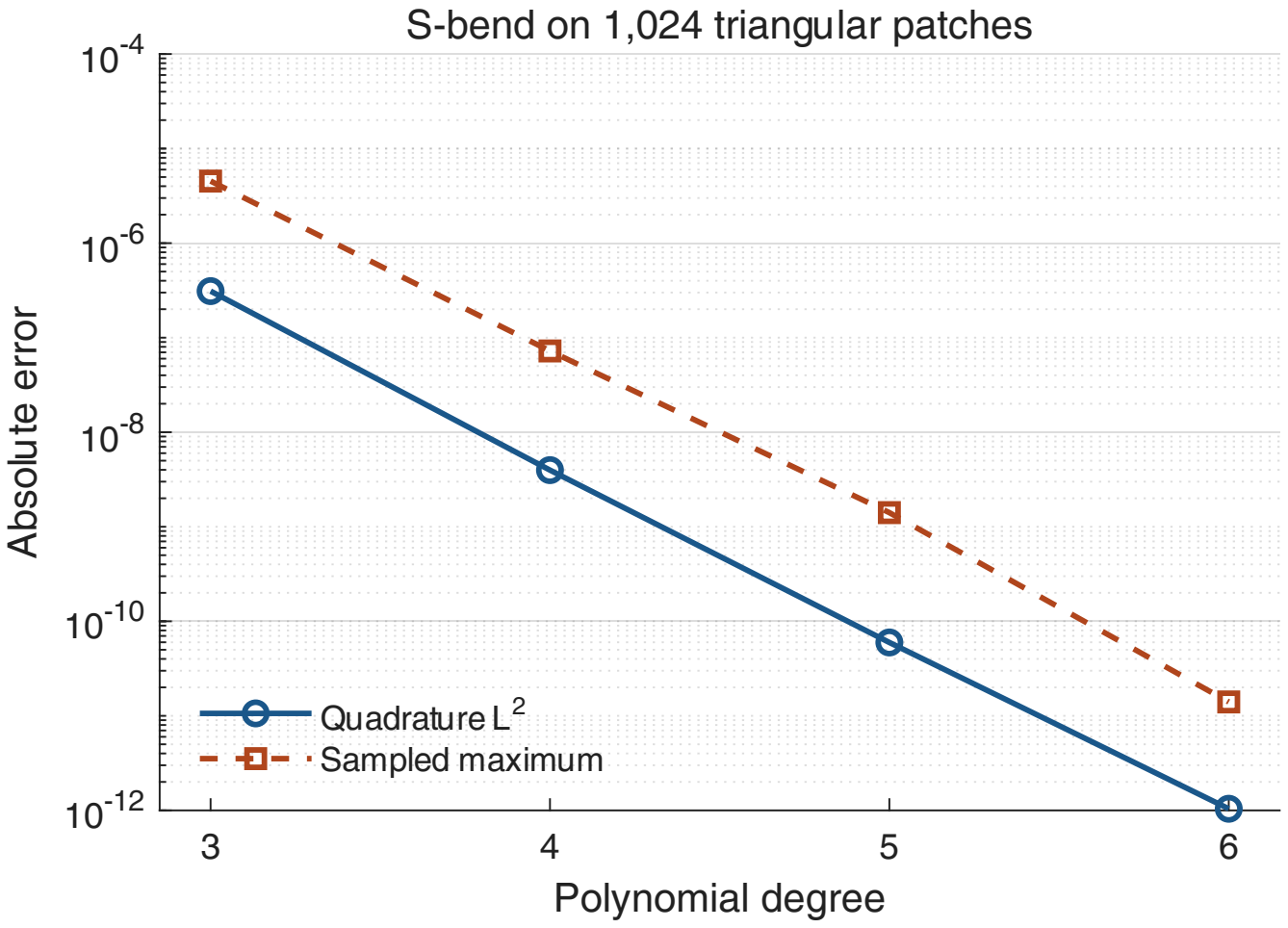}
 \caption{Absolute quadrature $L^2$ error and sampled maximum error for increasing degree on the fixed S-bend mesh.}
 \label{fig:tri-sbend-convergence}
\end{figure}

Figure~\ref{fig:tri-sbend-convergence} shows the errors for $p=3,4,5,6$. The $L^2$ errors are $3.11\cdot10^{-7}$, $3.97\cdot10^{-9}$, $5.97\cdot10^{-11}$, and $1.04\cdot10^{-12}$, respectively. The sampled maximum errors decrease from $4.53\cdot10^{-6}$ at $p=3$ to $1.40\cdot10^{-11}$ at $p=6$.

\subsection{Reentrant-corner singularity on an L-shaped domain}

We next solve $-\Delta u+u=g$ on an L-shaped polygonal domain. The exact solution is
\[
 u(r,\theta)=r^{2/3}\sin(2\theta/3),
\]
where polar coordinates are centered at the reentrant corner and $\theta$ is measured counterclockwise from the upward ray into the domain. The function is harmonic away from the corner, so $g=u$ and the Dirichlet data are given by its trace.

\begin{figure}[H]
 \centering
 \includegraphics[width=0.8\textwidth]{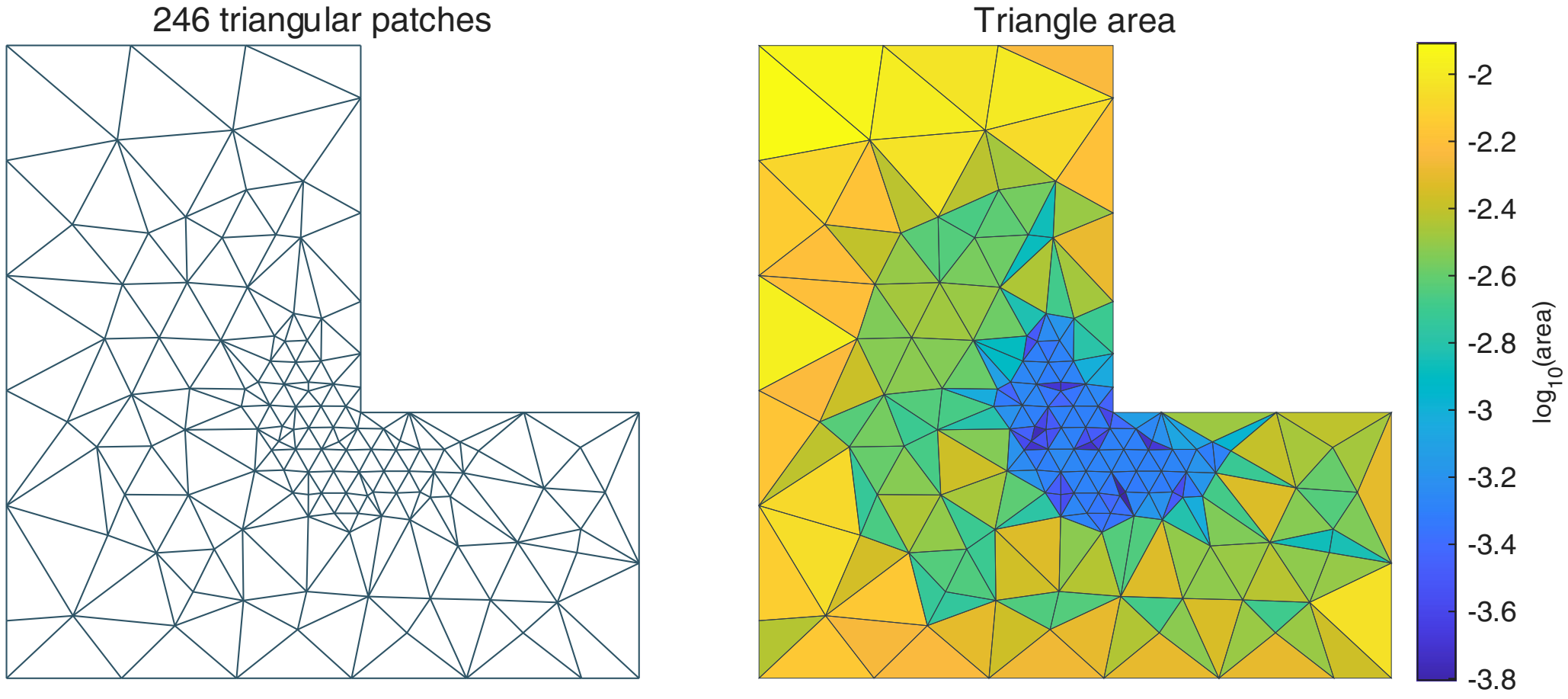}
 \caption{Corner-refined L-shaped mesh (left) and the base-10 logarithm of the triangle areas (right).}
 \label{fig:tri-lshape-mesh}
\end{figure}

\begin{figure}[H]
 \centering
 \includegraphics[width=0.72\textwidth]{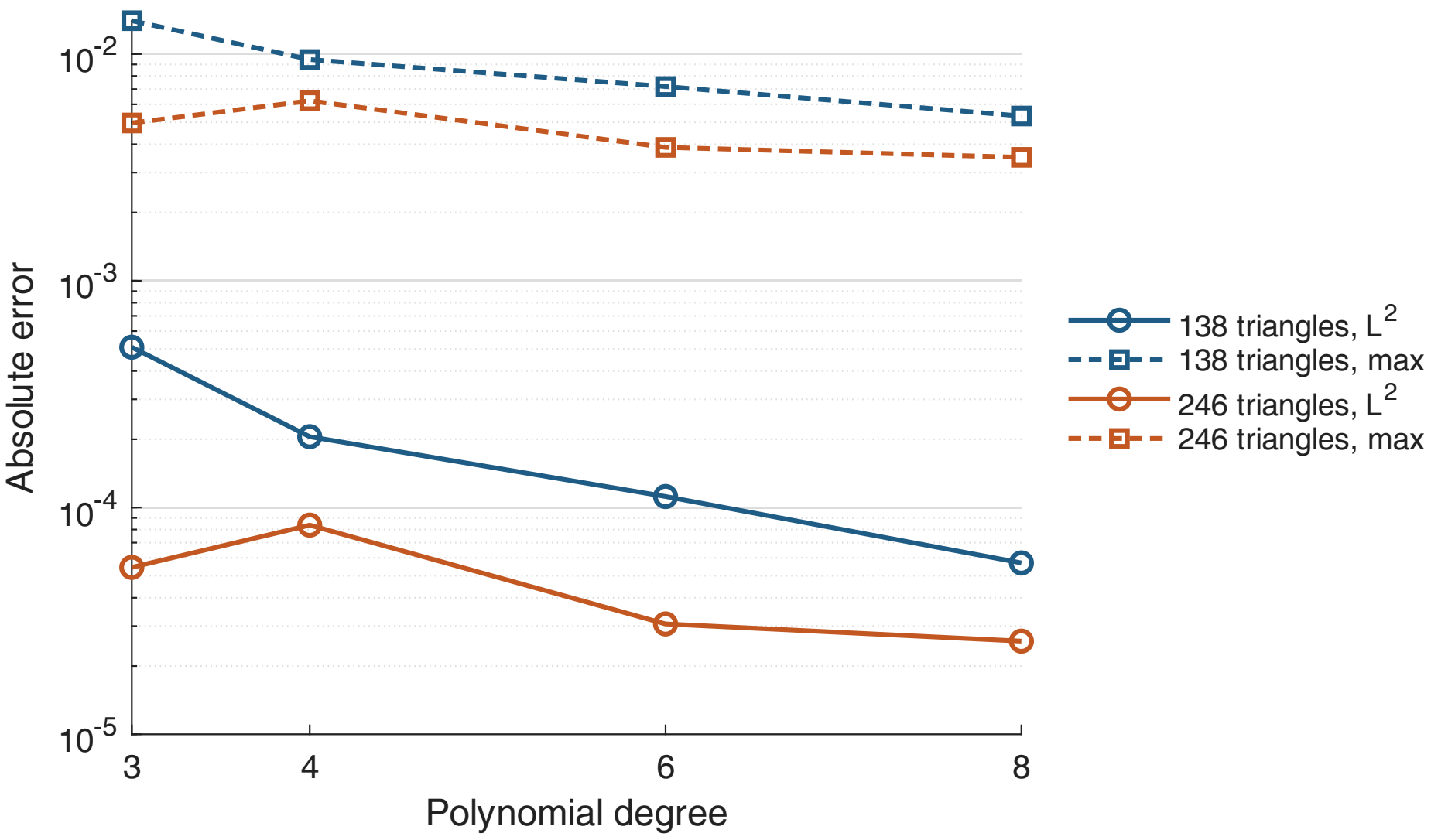}
 \caption{Absolute $L^2$ and sampled maximum errors for the exact reentrant-corner singularity on the quasi-uniform and corner-refined meshes.}
 \label{fig:tri-lshape-singular}
\end{figure}

\begin{figure}[H]
 \centering
 \includegraphics[width=0.84\textwidth]{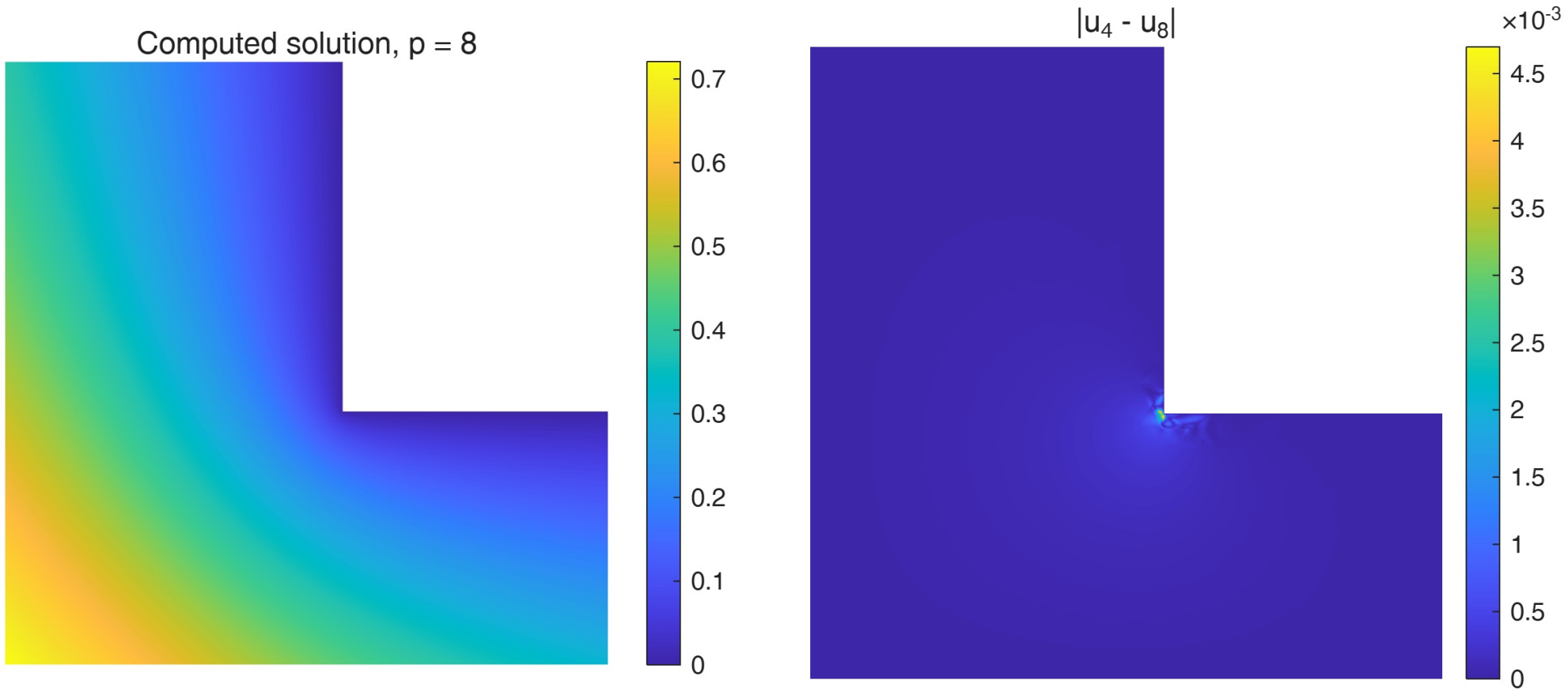}
 \caption{Computed $p=8$ solution (left) and pointwise absolute difference $|u_4-u_8|$ (right) on the $246$-triangle mesh.}
 \label{fig:tri-lshape-singular-fields}
\end{figure}

We compare two separately generated meshes, a quasi-uniform mesh of $138$ triangles and a mesh of $246$ triangles refined toward the reentrant corner (Figure~\ref{fig:tri-lshape-mesh}). Figure~\ref{fig:tri-lshape-singular} reports the errors for $p=3,4,6,8$. The ratios of the quasi-uniform to the refined-mesh $L^2$ errors are $9.36$, $2.45$, $3.65$, and $2.21$, respectively. At $p=3$ the error decreases from $5.09\cdot10^{-4}$ to $5.44\cdot10^{-5}$, and at $p=8$ from $5.70\cdot10^{-5}$ to $2.57\cdot10^{-5}$. On the refined mesh the error is larger at $p=4$ than at $p=3$, although the refined mesh improves the result at every tested degree. Figure~\ref{fig:tri-lshape-singular-fields} shows the computed solution and a degree-to-degree difference on the refined mesh.

These experiments illustrate the geometric flexibility of the closed-edge formulation. The global coupling is unchanged when the rectangular collocation solver is replaced by a triangular one, and the use of triangles permits refinement near a singularity.

\section{The lifting: alternatives and the trace degree}\label{app:lifting_choices}

This appendix reports two experiments on the design of the lifted method of Section~\ref{sec:lifted}: the
choice of the lifting, and the choice of the trace degree relative to the leaf degree. The setup is that of
Section~\ref{sec:num_setup}.

\subsection{The lifting}
Table~\ref{tab:num_lifting} compares five liftings in the lifted method: the minimum-correction lifting of
Section~\ref{sec:mincorr_lifting} with $\theta=0$, $0.2$ and $1$; a corner-averaged lifting, which sets each
corner value to the average of the two edge polynomials extrapolated to the corner and takes on each edge
the polynomial of degree $q+2$ through the $q+1$ Gauss values and the two corner values; and the boundary
reconstruction of HPS-Leg used as a lifting, which interpolates each edge with degree $q$ and then
overwrites the corner values with the average of the two extrapolations.

\begin{table}[H]
\centering\small
\setlength{\tabcolsep}{4pt}
\begin{tabular}{lrrrccccc}
\toprule
Problem & $p$ & $m$ & $N$ & $\theta=0$ & $\theta=0.2$ & $\theta=1$ & corner-averaged & HPS-Leg reconstruction \\
\midrule
\PVar{} & 8 & 8 & 4\,225 & $\sci{1.10}{-9}$ & $\sci{7.99}{-10}$ & $\sci{7.88}{-10}$ & $\sci{7.40}{-10}$ & $\sci{3.08}{-3}$ \\
\PVar{} & 8 & 32 & 66\,049 & $\sci{1.83}{-13}$ & $\sci{1.60}{-13}$ & $\sci{1.29}{-13}$ & $\sci{1.22}{-13}$ & $\sci{7.75}{-4}$ \\
\PHelm{} & 8 & 16 & 16\,641 & $\sci{8.99}{-7}$ & $\sci{8.38}{-7}$ & $\sci{8.34}{-7}$ & $\sci{8.18}{-7}$ & $\sci{3.37}{-2}$ \\
\PHelm{} & 8 & 32 & 66\,049 & $\sci{8.82}{-9}$ & $\sci{7.28}{-9}$ & $\sci{7.23}{-9}$ & $\sci{7.02}{-9}$ & $\sci{2.43}{-2}$ \\
\PHelm{} & 16 & 4 & 4\,225 & $\sci{2.16}{-9}$ & $\sci{2.16}{-9}$ & $\sci{2.16}{-9}$ & $\sci{2.15}{-9}$ & $\sci{1.96}{-2}$ \\
\bottomrule
\end{tabular}
\caption{Relative maximum error of the lifted method with five liftings. \PHelm{} is at $\Nlam=5$.}
\label{tab:num_lifting}
\end{table}

The first four liftings match the Gauss values of the edge unknowns and give very similar errors.
The condition numbers of the skeleton matrix agree within two percent. The corner-averaged lifting, which has no
parameter, gives the smallest error in all five tests. The HPS-Leg reconstruction does not match the
Gauss values once the corner values are overwritten, and with it the method converges with first order
only. The proof of Lemma~\ref{lem:lifted_jump_orthogonality} relies on the lifting preserving the Gauss values.

\subsection{The trace degree}
The lifted method uses the trace degree $q=p-2$. Table~\ref{tab:num_tracedegree} reports the observed rates
of convergence on \PHelm{} when the leaf degree $p=8$ is kept fixed and the trace degree is lowered. Reducing $q$
from $6$ to $5$ and then to $4$ costs about two orders of convergence at each step. These results favor
$q=p-2$. The remark on
the choice of the leaf degree in Section~\ref{sec:mincorr_lifting} shows that $q=p-1$ is not possible.

\begin{table}[H]
\centering
\begin{tabular}{cccc}
\toprule
Trace degree $q$ & $L^2$ & Energy & Maximum \\
\midrule
6 & 7.1 & 6.0 & 6.8 \\
5 & 4.9 & 3.9 & 4.9 \\
4 & 2.9 & 1.9 & 3.0 \\
3 & 2.3 & 2.1 & 1.1 \\
\bottomrule
\end{tabular}
\caption{Observed rates of convergence of the lifted method on \PHelm{} ($\Nlam=2$) with the leaf degree $p=8$ fixed
and the trace degree lowered from $q=p-2=6$.}
\label{tab:num_tracedegree}
\end{table}

\section{Schur-complement compressibility}
\label{app:schur_compress}

We compare the compressibility of the Schur complements of HPS-Cheb, vHPS-closed, and vHPS-lifted for the Laplace equation on the unit square. On a uniform $m\times m$ patch mesh, we impose homogeneous exterior Dirichlet data and eliminate all free skeleton unknowns except those on the central vertical separator. Denote the resulting matrix by $\mtx{C}$ and its dimension by $n_S$. At leaf degree $p$, we have $n_S=m(p-1)$ for HPS-Cheb and vHPS-lifted, and $n_S=mp-1$ for vHPS-closed. The lifted method uses $q=p-2$ and the minimum-correction lifting with $\theta=0.2$.

We form the Schur complements without compression, then compress $\mtx{C}/\norm{\mtx{C}}_2$ in an HBS format. The leaves of the compression tree are aligned with complete spectral panels; for the closed-edge method, a shared vertex is assigned to the panel immediately below it. At each non-root node, we choose the larger of the numerical ranks of the off-diagonal row and column spaces, using a singular-value threshold $\varepsilon$ relative to $\norm{\mtx{C}}_2$. We report the arithmetic mean and maximum of the ranks over the non-root nodes and the relative spectral-norm error $\norm{\mtx{C}-\mtx{C}_{\rm comp}}_2/\norm{\mtx{C}}_2$ of the reconstructed matrix.

\begin{figure}[H]
\centering
\includegraphics[width=0.66\textwidth]{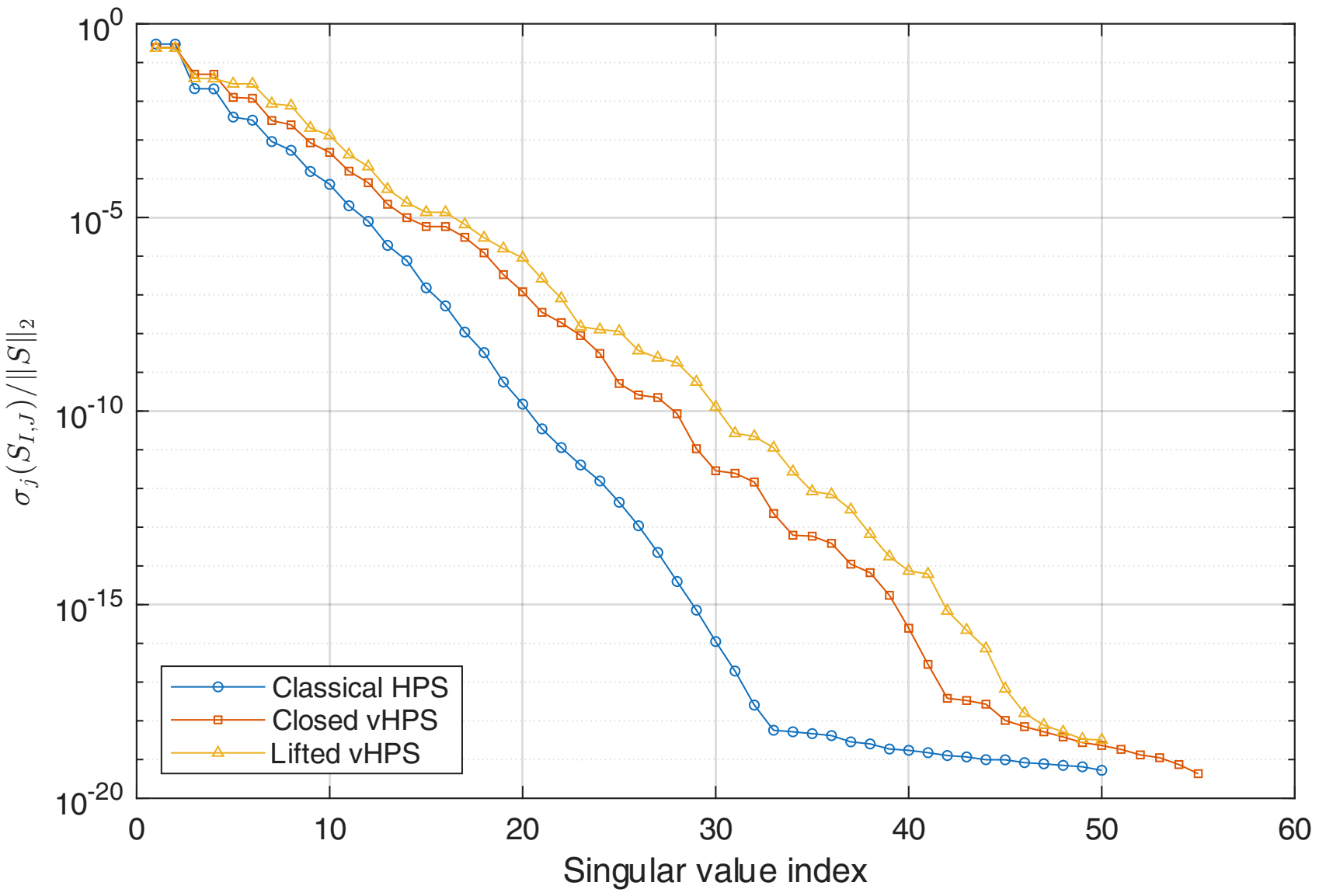}
\caption{Singular values of the off-diagonal block coupling separator panels 11 through 15 to the remaining panels, for $p=11$ and $m=40$. Singular values are divided by the spectral norm of the full separator matrix. The block is $50\times350$ for HPS-Cheb and vHPS-lifted, and $55\times384$ for vHPS-closed.}
\label{fig:schur_svals_hps_vhps}
\end{figure}

\paragraph{Singular-value decay.} Figure~\ref{fig:schur_svals_hps_vhps} shows the singular values of a representative off-diagonal block for $p=11$ and $m=40$. At a threshold of $10^{-12}$ relative to the full separator norm, the ranks are 24, 32, and 34 for HPS-Cheb, vHPS-closed, and vHPS-lifted, respectively.

\paragraph{Dependence on accuracy and polynomial degree.} We take $p=5,7,9,13,17$ and $m=104,64,48,32,24$, respectively, so that the separator dimension is approximately constant (384--416 for the two corner-free methods, 407--519 for vHPS-closed). The compression tree has eight leaves in all cases. We test six tolerances from $10^{-3}$ to $10^{-12}$; Table~\ref{tab:schur_fixed_acc} gives the range of average ranks over the five degrees for four representative tolerances. All three methods exhibit approximately logarithmic growth of the ranks in $1/\varepsilon$. The absolute rank increase for the variational formulations is smaller at lower accuracies. The achieved global relative errors lie between $0.47\varepsilon$ and $1.50\varepsilon$ across the six tolerances.

\begin{table}[H]
\centering
\begin{tabular}{rccc}
\toprule
$\varepsilon$ & HPS-Cheb & vHPS-closed & vHPS-lifted \\
\midrule
$10^{-3}$ & 4.7 & 6.3--6.6 & 6.3--7.9 \\
$10^{-6}$ & 10.1--11.4 & 11.9--14.7 & 12.3--17.0 \\
$10^{-9}$ & 15.0--16.0 & 19.0--22.2 & 18.3--24.3 \\
$10^{-12}$ & 19.6--20.1 & 24.3--28.0 & 24.1--30.9 \\
\bottomrule
\end{tabular}
\caption{Ranges of average HBS ranks over the five leaf degrees $p=5,7,9,13,17$ at each of four requested compression tolerances. The three methods use identical patch meshes at each degree.}
\label{tab:schur_fixed_acc}
\end{table}

To check whether the larger separator dimension accounts for the ranks of vHPS-closed, we repeat its experiments with $m=80,56,40,32,24$, respectively, which gives separator dimensions closer to those of the corner-free methods. Its average rank lies strictly between those of HPS-Cheb and vHPS-lifted in 28 of the 30 degree/tolerance combinations (with one tie and one slight reversal relative to vHPS-lifted).

\begin{figure}[H]
\centering
\includegraphics[width=0.92\textwidth]{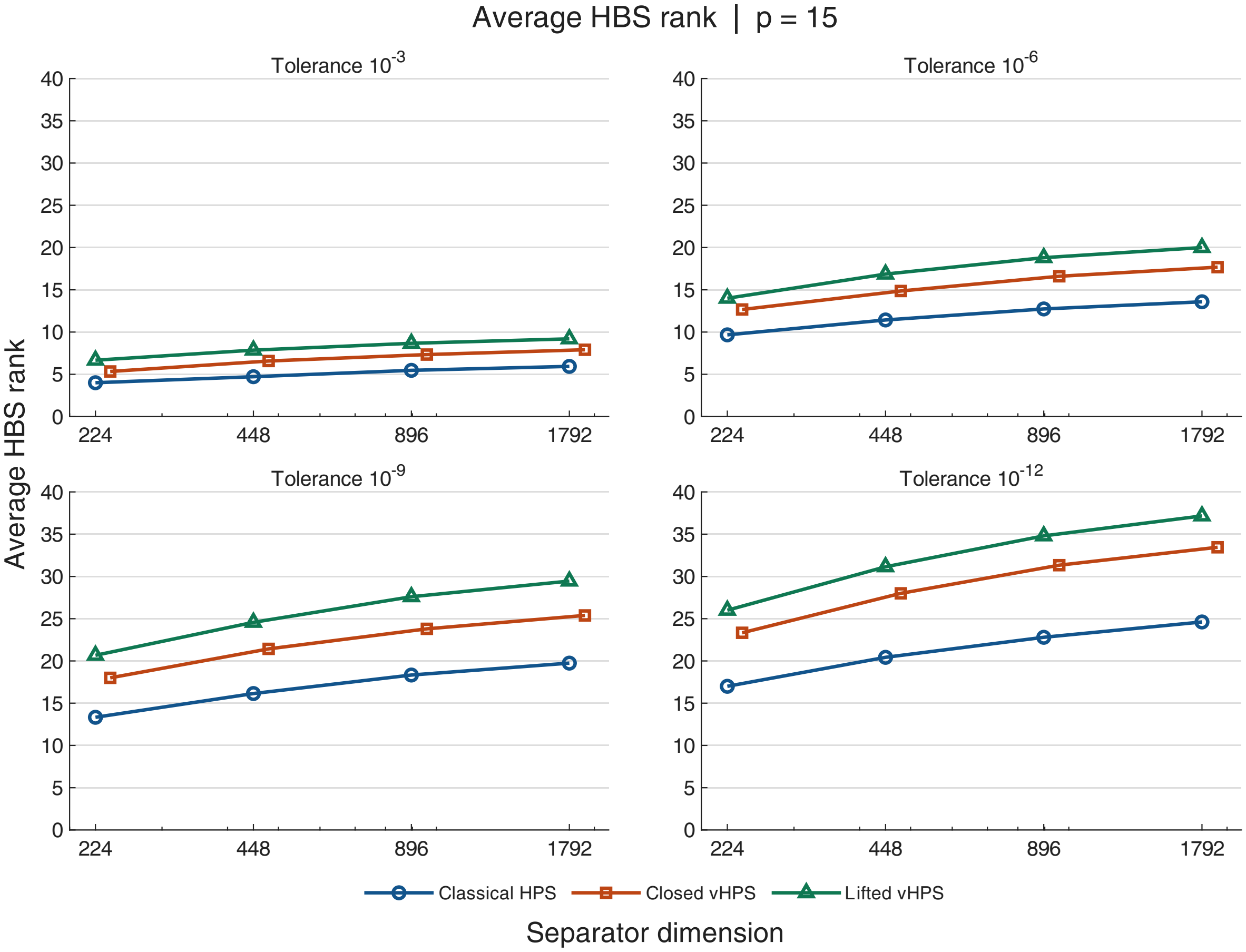}
\caption{Average HBS ranks versus separator dimension for $p=15$ and $m=16,32,64,128$, at four requested compression tolerances. Each compression leaf contains four spectral panels.}
\label{fig:schur_rank_size}
\end{figure}

\paragraph{Dependence on separator size.} We fix $p=15$ and increase $m$ from 16 to 128 by successive doublings. To keep the size of a compression leaf fixed, we group four consecutive spectral panels in each leaf, giving 4, 8, 16, and 32 leaves. The largest separator has 1792 unknowns for the corner-free methods and 1919 for vHPS-closed. For this sweep we form the uncompressed Schur complement by successive elimination of interfaces between strips, exploiting the uniform mesh and constant coefficients. Figure~\ref{fig:schur_rank_size} shows the average ranks at four tolerances. At $\varepsilon=10^{-12}$, increasing the separator dimension eightfold raises the average ranks from 17.0 to 24.6, from 23.3 to 33.5, and from 26.0 to 37.2, respectively. The maximum ranks grow from 24 to 33, from 33 to 42, and from 36 to 48. Over the entire size sweep, including all six tolerances, the global relative compression errors lie between $0.62\varepsilon$ and $1.55\varepsilon$.

The variational formulations require somewhat larger ranks than classical HPS, but their ranks exhibit similar growth with accuracy and separator size over the range tested. These results support the use of rank-structured acceleration for both formulations; they do not establish the asymptotic complexity of an accelerated vHPS solver.

\section{Further numerical experiments}\label{app:numerics}

This appendix supplements Section~\ref{sec:numerics}. The setup and the notation are those of
Section~\ref{sec:num_setup}.

\subsection{Error measures and reference solutions}
\label{sec:num_errors}
For each method, the computed solution on a leaf is a polynomial in $Q_p$ once its boundary values are
known on that leaf: directly for vHPS-closed, from the lifted trace for vHPS-lifted, and from the
boundary reconstruction that is part of HPS-Leg. For HPS-Cheb the corner values enter no
collocation equation for operators without mixed derivatives. On the mapped domains, the mixed derivative
requires corner values in the leaf solve. We obtain each such value by averaging the two polynomial
extrapolations from the adjacent edges of the leaf. For error evaluation on all domains, we give each interior
vertex the average of two interpolants, along the horizontal and the vertical mesh line through it, each
through the $p-1$ edge nodes on both sides of the vertex, and each boundary vertex its Dirichlet value.
Extrapolating instead from the edges of one leaf, which is the simplest choice, has an error of order
$h^{p-1}$ and would lower the observed rates of HPS-Cheb by one order for even $p$ in $L^2$ and by up to two
orders in energy. For HPS-Leg the corner values have no visible effect, since its own error is of lower
order. We evaluate this polynomial
on every leaf at two point sets, which are the same for all four methods. A tensor-product Gauss grid with
$2p+2$ points per direction gives the relative $L^2$ error and the relative error in the diffusion part of
the energy, $(\sum_\tau\int_{\Omega_\tau} A\nabla e\cdot\nabla e)^{1/2}$. An equispaced grid with $2p+1$ points per
direction, including the edges and corners of the leaf, gives the relative maximum error of the solution
and of its gradient. Each leaf is sampled with its
own polynomial, so for the nonconforming methods both one-sided values on an edge are counted. All reported
errors are relative.

For HPS-Leg the boundary reconstruction is part of the method: the Chebyshev boundary values of a leaf are
interpolated from the Gauss values of each edge with degree $q$, and they enter the leaf solve. The two
integrated errors are computed with the Gauss weights of the leaf, and the maximum errors are taken over the
equispaced points of all leaves. Where a result is reported ``away from the corners'', it is the maximum over
the sample points at distance more than $0.1$ from the nearest corner of the domain.

\subsection{Convergence rates on the smoother problems}
\label{sec:num_rates_smooth}
Table~\ref{tab:num_rates_smooth} gives the observed rates on \PLap{} and \PVar{}, on which the higher degrees reach the
rounding floor too soon for a fit. They agree with the rates on \POsc{} in Table~\ref{tab:num_rates}, except that
on the harmonic solution of \PLap{} the rates of HPS-Cheb at $p=4$ and $5$ are one order higher.

\begin{table}[H]
\centering\small
\begin{tabular}{lc|cc|cc|cc|cc}
\toprule
 & & \multicolumn{2}{c|}{vHPS-closed} & \multicolumn{2}{c|}{vHPS-lifted} & \multicolumn{2}{c|}{HPS-Cheb} & \multicolumn{2}{c}{HPS-Leg} \\
Problem & $p$ & $L^2$ & energy & $L^2$ & energy & $L^2$ & energy & $L^2$ & energy \\
\midrule
\PLap{} & 4 & 5.00 & 4.00 & 2.99 & 2.00 & 4.99 & 4.00 & 2.00 & 2.00 \\
\PLap{} & 5 & 5.97 & 4.99 & 3.99 & 3.00 & 5.93 & 4.99 & 2.00 & 2.01 \\
\PLap{} & 6 & 6.98 & 5.98 & 5.08 & 4.00 & 5.89 & 5.96 & 5.03 & 4.00 \\
\PLap{} & 7 & -- & 6.95 & 6.77 & 6.00 & 5.68 & 6.13 & 6.00 & 5.61 \\
\PLap{} & 8 & -- & -- & 6.76 & 5.94 & -- & -- & 5.65 & 6.00 \\
\midrule
\PVar{} & 4 & 5.00 & 4.00 & 3.00 & 2.00 & 3.86 & 3.97 & 2.00 & 2.00 \\
\PVar{} & 5 & 6.00 & 5.00 & 4.00 & 3.00 & 3.99 & 4.00 & 2.00 & 2.01 \\
\PVar{} & 6 & 7.00 & 6.00 & 4.90 & 3.99 & 5.97 & 6.00 & 4.01 & 4.02 \\
\PVar{} & 7 & 7.98 & 6.99 & 6.15 & 5.66 & 5.85 & 6.26 & 3.98 & 4.16 \\
\PVar{} & 8 & -- & 8.00 & 6.24 & 5.56 & 7.94 & 7.99 & 5.86 & 6.00 \\
\bottomrule
\end{tabular}
\caption{Observed rates of convergence in $h$ on problems \PLap{} and \PVar{} (second manufactured solution). A dash
means that fewer than three meshes lie above the rounding floor.}
\label{tab:num_rates_smooth}
\end{table}

\subsection{A scan of the wavenumber through a resonance}
\label{sec:num_resonance}
This experiment follows the error as the wavenumber approaches a Dirichlet eigenvalue, for \PHelm{} with $p=16$ on
$16\times16$ leaves. Each problem is solved by the hierarchical solver of all four methods and, for the two
variational methods, also by a sparse direct solve of the same skeleton system.
The wavenumber $\kappa=\lambda(1+d)$ approaches a Dirichlet eigenvalue $\lambda$ of the unit square for
$|d|=10^{-2},\dots,10^{-8}$. Table~\ref{tab:num_scan} shows two targets: (a) $\lambda=\pi\sqrt{15^2+13^2}$, which is
an eigenvalue of the square but not of any smaller box of the hierarchy, and (b) $\lambda=20\pi=\pi\sqrt{16^2+12^2}$,
which is also an eigenvalue of the boxes of the next two levels.

\begin{table}[H]
\centering\small
\begin{tabular}{crccccc}
\toprule
Target & $d$ & HPS-Cheb & HPS-Leg & vHPS-closed & vHPS-lifted & vHPS-closed, sparse \\
\midrule
(a) & $10^{-4}$ & $\sci{1.2}{-11}$ & $\sci{6.9}{-11}$ & $\sci{1.4}{-11}$ & $\sci{7.9}{-12}$ & $\sci{1.4}{-11}$ \\
(a) & $10^{-6}$ & $\sci{2.5}{-9}$ & $\sci{4.3}{-9}$ & $\sci{2.1}{-10}$ & $\sci{6.5}{-10}$ & $\sci{1.8}{-10}$ \\
(a) & $10^{-8}$ & $\sci{3.6}{-7}$ & $\sci{1.0}{-6}$ & $\sci{5.3}{-8}$ & $\sci{1.4}{-7}$ & $\sci{4.2}{-8}$ \\
\midrule
(b) & $10^{-4}$ & $\sci{6.9}{-11}$ & $\sci{9.7}{-11}$ & $\sci{4.9}{-11}$ & $\sci{4.4}{-11}$ & $\sci{1.3}{-11}$ \\
(b) & $10^{-6}$ & $\sci{1.6}{-6}$ & $\sci{3.7}{-7}$ & $\sci{2.4}{-7}$ & $\sci{8.3}{-7}$ & $\sci{2.2}{-9}$ \\
(b) & $10^{-8}$ & $\sci{1.5}{-2}$ & $\sci{1.9}{-3}$ & $\sci{8.6}{-3}$ & $\sci{2.2}{-3}$ & $\sci{2.4}{-7}$ \\
\bottomrule
\end{tabular}
\caption{Problem \PHelm{} with $\kappa=\lambda(1+d)$, $p=16$, $16\times16$ leaves ($N=66\,049$): relative maximum error.
The values for $d<0$ are similar.}
\label{tab:num_scan}
\end{table}

\begin{figure}[H]
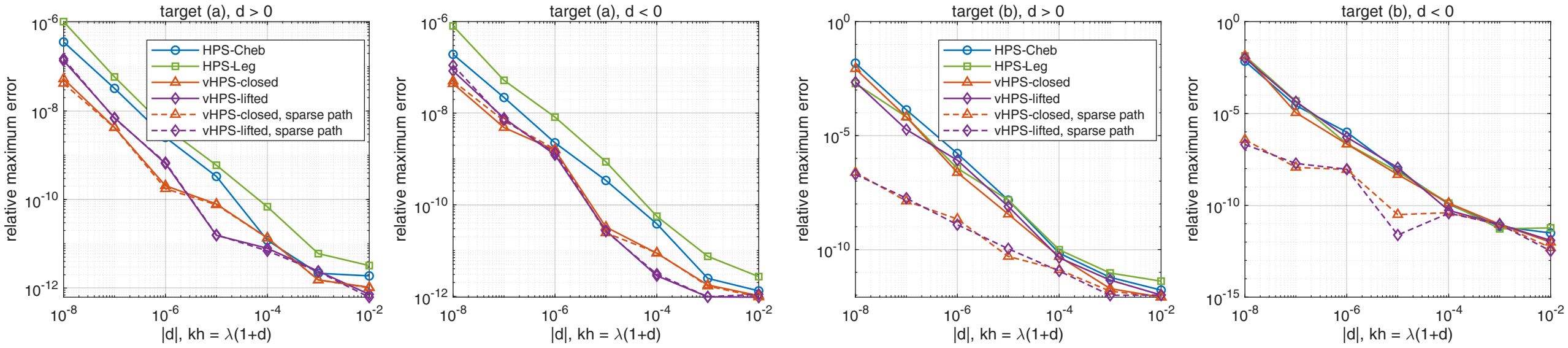

\centering
\includegraphics[width=0.49\textwidth]{\numfig{E19_final_target_a.pdf}}\hfill
\includegraphics[width=0.49\textwidth]{\numfig{E19_final_target_b.pdf}}
\caption{Relative maximum error against $|d|$ for $\kappa=\lambda(1+d)$, targets (a) (left) and (b) (right).}
\label{fig:num_scan}
\end{figure}

In these scans, near a resonance of the square alone, the error of every method grows approximately like
$1/|d|$, consistent with the conditioning of the global problem. The variational methods generally give
smaller errors than the classical ones as the resonance is approached. Near a resonance shared by several levels of the hierarchy, the error of all
four hierarchical solvers grows like $1/d^2$ and reaches $10^{-3}$ to $10^{-2}$ at $|d|=10^{-8}$, while the
sparse solve of the same system still grows like $1/|d|$ only.

\subsubsection*{The symmetrization of the merged matrices}
The symmetrization after each merge on the indefinite path is essential for the results of Section~\ref{sec:num_helmholtz}. In a first version
of our code, which kept the parent matrix as computed, its small asymmetric part was passed up the hierarchy
and amplified at every box near a resonance. On the $100$ wavenumbers of Table~\ref{tab:num_asis} the median
error of the variational methods was then $\sci{1.2}{-10}$ to $\sci{3.0}{-10}$, and the worst $\sci{7.4}{-2}$, at
a wavenumber where the sparse solve of the same system gave $\sci{2}{-11}$. Replacing the parent matrix by its
symmetric part, as in all results reported here, costs nothing and removes this loss.

\subsection{Rough coefficients}
\label{sec:num_rough}

\begin{figure}[H]
\centering
\includegraphics[width=\textwidth]{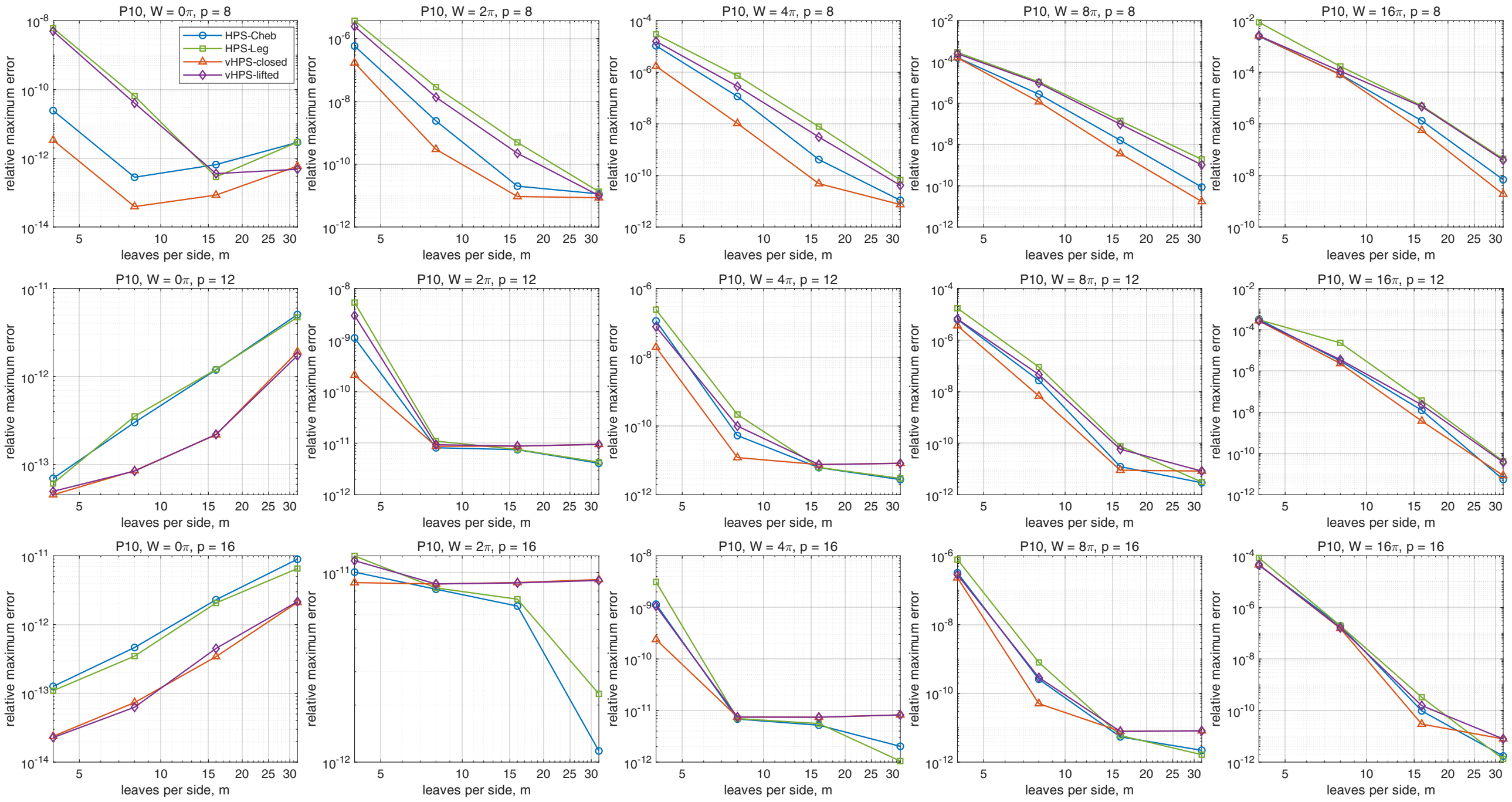}
\caption{Problem \PRough{}: relative maximum error for the four values of the coefficient frequency $W$.}
\label{fig:num_rough}
\end{figure}

To examine the effect of a coefficient that varies rapidly on the scale of a leaf, we consider problem \PRough{},
\begin{equation}
\label{eq:num_p10}
-\nabla\cdot(a\nabla u)+cu=g,\qquad
a=1+0.2\,\chi(x)\sin(Wx_1)\cos(Wx_2),\qquad \chi(x)=\bigl(16x_1(1-x_1)x_2(1-x_2)\bigr)^2,
\end{equation}
with $c=1+x_1+x_2$, the load $g=(14+x_1+x_2)\sin(3x_1+2x_2)$ and the Dirichlet data
$\sin(3x_1+2x_2)$. The load and the boundary data are smooth and do not depend on the frequency $W$ of the
coefficient, and for $W=0$ the solution is $\sin(3x_1+2x_2)$. The solution is not prescribed; it is as
rough as the coefficient makes it. The factor $\chi$ removes the oscillation near $\partial\Omega$, so that
corner singularities are negligible. Table~\ref{tab:num_rough} and Figure~\ref{fig:num_rough} report the
errors for $W=2\pi,\dots,16\pi$; the resolution limit of the reference is $\sci{2.3}{-11}$.

\begin{table}[H]
\centering
\begin{tabular}{crrrcccc}
\toprule
$W$ & $p$ & $m$ & $N$ & HPS-Cheb & HPS-Leg & vHPS-closed & vHPS-lifted \\
\midrule
$2\pi$ & 8 & 8 & 4\,225 & $\sci{2.4}{-9}$ & $\sci{2.9}{-8}$ & $\sci{3.0}{-10}$ & $\sci{1.3}{-8}$ \\
$4\pi$ & 8 & 16 & 16\,641 & $\sci{4.1}{-10}$ & $\sci{7.8}{-9}$ & $\sci{4.8}{-11}$ & $\sci{3.1}{-9}$ \\
$8\pi$ & 8 & 16 & 16\,641 & $\sci{1.6}{-8}$ & $\sci{1.4}{-7}$ & $\sci{3.6}{-9}$ & $\sci{9.6}{-8}$ \\
$8\pi$ & 12 & 8 & 9\,409 & $\sci{2.7}{-8}$ & $\sci{9.0}{-8}$ & $\sci{6.8}{-9}$ & $\sci{4.6}{-8}$ \\
$16\pi$ & 8 & 32 & 66\,049 & $\sci{6.9}{-9}$ & $\sci{4.4}{-8}$ & $\sci{1.9}{-9}$ & $\sci{3.9}{-8}$ \\
$16\pi$ & 12 & 16 & 37\,249 & $\sci{1.3}{-8}$ & $\sci{3.7}{-8}$ & $\sci{3.8}{-9}$ & $\sci{2.3}{-8}$ \\
$16\pi$ & 16 & 16 & 66\,049 & $\sci{9.7}{-11}$ & $\sci{3.3}{-10}$ & $\sci{3.0}{-11}$ & $\sci{1.6}{-10}$ \\
\bottomrule
\end{tabular}
\caption{Problem \PRough{}, a rough coefficient with smooth data: relative maximum error.}
\label{tab:num_rough}
\end{table}

The closed-edge method is the most accurate at every $W$, by a factor of $3$ to $9$ in the table against
HPS-Cheb, which is the more accurate of the two classical methods. The lifted method lies between the two
classical methods: a factor of $1.6$ to $11$ behind HPS-Cheb and up to a factor of $2.5$ ahead of HPS-Leg. No method breaks
down as $W$ grows; all four lose accuracy at the same pace, since the solution itself becomes rough.

The situation is different when the solution is prescribed to be smooth and the load is computed from it,
as in \PVar{}. The load then inherits the roughness of the coefficient. With the coefficient of \PVar{} at frequency
$W$ in place of $2\pi$ and the solution $\sin(3x_1+2x_2)$, on $4\times4$ leaves at $p=8$, the error of
HPS-Cheb stays at $\sci{2.3}{-11}$ to $\sci{2.5}{-11}$ and that of HPS-Leg at $\sci{5}{-9}$ to $\sci{6}{-9}$ for
all $W$ from $0$ to $16\pi$. The error
of the closed-edge method is $\sci{3.4}{-12}$ up to $W=4\pi$, $\sci{4.3}{-11}$ at $8\pi$ and $\sci{3.1}{-7}$
at $16\pi$. The error of the lifted method grows from $\sci{5.0}{-9}$ at $W=0$ to $\sci{3.1}{-7}$ at $4\pi$
and $\sci{3.9}{-4}$ at $16\pi$. This is consistent with the analysis: the constant in the consistency
estimate of Lemma~\ref{lem:lifted_consistency} involves derivatives of the coefficient up to order $q$,
since the flux $a\,\partial_nu$ must be approximated by polynomials on each edge, whereas the collocation
equations of the classical methods involve the coefficient only through its values at the nodes. This
explains the large gap between the lifted method and HPS-Cheb on \PVar{} in Section~\ref{sec:num_comparison}.
A solution that is much smoother than the coefficient does not arise from smooth data, and on \PRough{} the gap is
a factor of $20$ at most. The load functional must be integrated with a quadrature rule that
resolves the load; evaluating it through the degree-$p$ nodal interpolant of the load makes the
closed-edge method sensitive to $W$ as well.

\subsection{The rounding floor against the leaf degree}
\label{sec:num_floor_p}
\begin{figure}[H]
\centering
\includegraphics[width=0.85\textwidth]{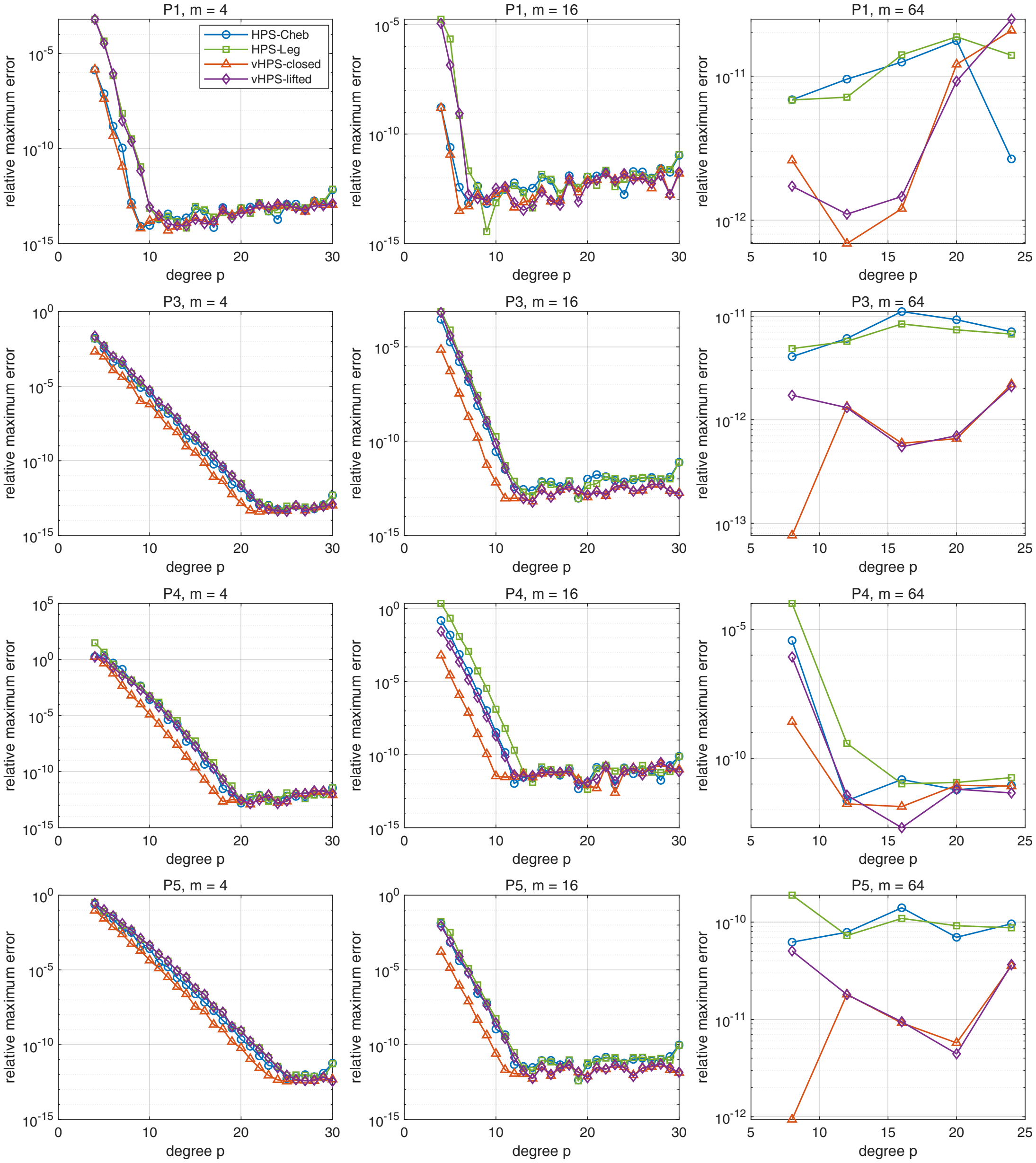}
\caption{Relative maximum error against the leaf degree $p$, for every degree from $4$ to $30$, on \PLap{}, \PMapLap{},
\PMapHelm{} and \PHelm{} ($\Nlam=5$).}
\label{fig:overres}
\end{figure}

Figure~\ref{fig:overres} and Table~\ref{tab:num_floor_p} show the rounding floor on $16\times16$ leaves for
every degree from $4$ to $30$.

\begin{table}[H]
\centering\small
\begin{tabular}{llccc}
\toprule
Problem & Method & Range for $p=14,\dots,29$ & $p=30$ & Largest ratio between neighboring degrees \\
\midrule
\PLap{} & HPS-Cheb & $\sci{9.0}{-14}$ to $\sci{2.7}{-12}$ & $\sci{1.1}{-11}$ & 14 \\
\PLap{} & HPS-Leg & $\sci{4.3}{-14}$ to $\sci{2.4}{-12}$ & $\sci{1.2}{-11}$ & 34 \\
\PLap{} & vHPS-closed & $\sci{8.4}{-14}$ to $\sci{2.3}{-12}$ & $\sci{1.6}{-12}$ & 14 \\
\PLap{} & vHPS-lifted & $\sci{5.4}{-14}$ to $\sci{1.6}{-12}$ & $\sci{1.9}{-12}$ & 17 \\
\midrule
\PMapLap{} & HPS-Cheb & $\sci{9.4}{-14}$ to $\sci{1.7}{-12}$ & $\sci{7.5}{-12}$ & 10 \\
\PMapLap{} & HPS-Leg & $\sci{8.8}{-14}$ to $\sci{1.3}{-12}$ & $\sci{7.4}{-12}$ & 8.8 \\
\PMapLap{} & vHPS-closed & $\sci{6.4}{-14}$ to $\sci{4.9}{-13}$ & $\sci{1.8}{-13}$ & 4.3 \\
\PMapLap{} & vHPS-lifted & $\sci{5.7}{-14}$ to $\sci{5.1}{-13}$ & $\sci{1.5}{-13}$ & 4.8 \\
\midrule
\PMapHelm{} & HPS-Cheb & $\sci{4.3}{-13}$ to $\sci{1.6}{-11}$ & $\sci{9.6}{-11}$ & 19 \\
\PMapHelm{} & HPS-Leg & $\sci{3.9}{-13}$ to $\sci{1.4}{-11}$ & $\sci{9.2}{-11}$ & 25 \\
\PMapHelm{} & vHPS-closed & $\sci{5.5}{-13}$ to $\sci{5.2}{-12}$ & $\sci{1.4}{-12}$ & 6.2 \\
\PMapHelm{} & vHPS-lifted & $\sci{5.5}{-13}$ to $\sci{5.0}{-12}$ & $\sci{1.4}{-12}$ & 6.2 \\
\midrule
\PHelm{} & HPS-Cheb & $\sci{4.6}{-13}$ to $\sci{1.8}{-11}$ & $\sci{7.8}{-11}$ & 24 \\
\PHelm{} & HPS-Leg & $\sci{4.3}{-13}$ to $\sci{1.9}{-11}$ & $\sci{7.7}{-11}$ & 26 \\
\PHelm{} & vHPS-closed & $\sci{2.4}{-13}$ to $\sci{2.4}{-11}$ & $\sci{9.8}{-12}$ & 65 \\
\PHelm{} & vHPS-lifted & $\sci{9.9}{-13}$ to $\sci{2.9}{-11}$ & $\sci{6.9}{-12}$ & 9.2 \\
\bottomrule
\end{tabular}
\caption{Rounding floor (relative maximum error) on $16\times16$ leaves as a function of the leaf degree.
\PHelm{} is at $\Nlam=5$. The total number of points is $N=(16p+1)^2$, from $50\,625$ at $p=14$ to $231\,361$ at $p=30$.}
\label{tab:num_floor_p}
\end{table}

\subsection{Conditioning of the skeleton system}
\label{sec:num_conditioning}

\begin{figure}[H]
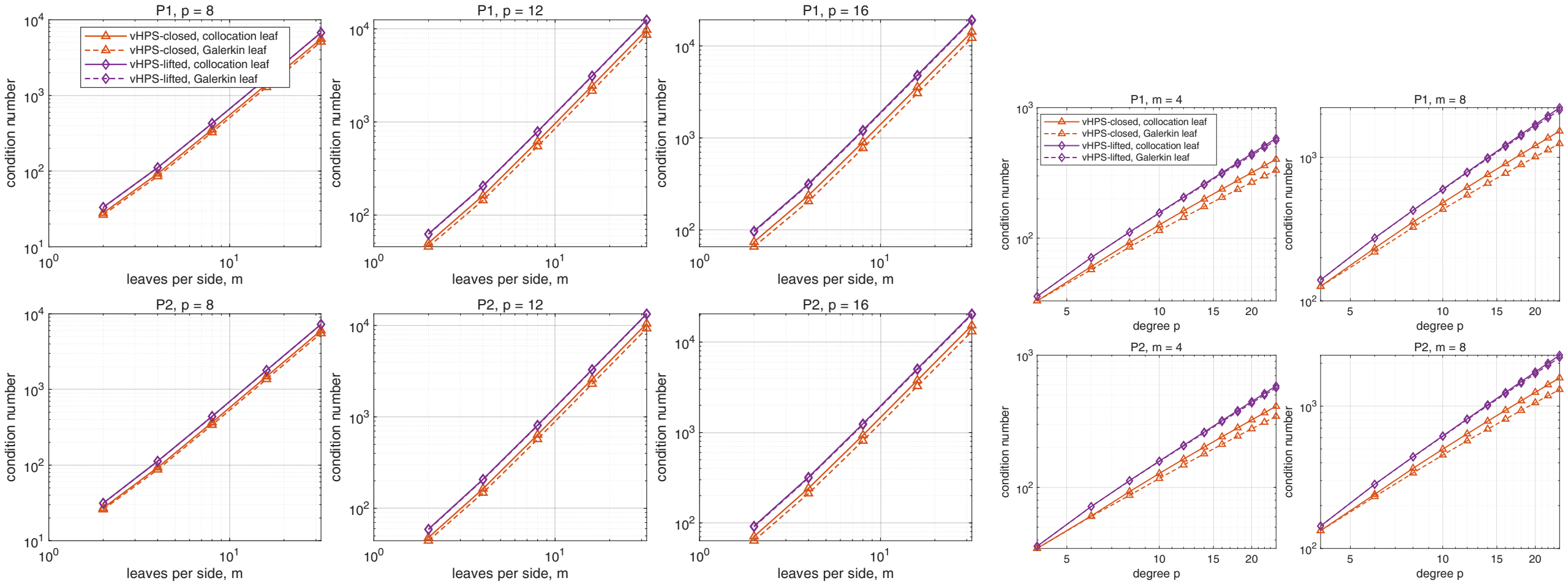

\centering
\includegraphics[width=0.62\textwidth]{\numfig{E6_final_cond_m.pdf}}\hfill
\includegraphics[width=0.36\textwidth]{\numfig{E6_final_cond_p.pdf}}
\caption{Condition number of the skeleton matrix against the number of leaves per side (left) and against
the leaf degree (right).}
\label{fig:num_cond}
\end{figure}

Table~\ref{tab:num_cond} and Figure~\ref{fig:num_cond} report the spectral condition number of the skeleton
matrix $\mtx{A}_{\rm int}$ of the two variational methods for the coercive problems \PLap{} and \PVar{}.

\begin{table}[H]
\centering
\begin{tabular}{lrlcccc}
\toprule
Problem & $p$ & Method & $m=2$ & $m=8$ & $m=32$ & $m=64$ \\
\midrule
\PLap{} & 8 & vHPS-closed & 28 & 354 & $\sci{5.6}{3}$ & $\sci{2.2}{4}$ \\
\PLap{} & 8 & vHPS-lifted & 33 & 428 & $\sci{6.8}{3}$ & $\sci{2.7}{4}$ \\
\PLap{} & 16 & vHPS-closed & 74 & 903 & $\sci{1.4}{4}$ & $\sci{5.7}{4}$ \\
\PLap{} & 16 & vHPS-lifted & 97 & $\sci{1.2}{3}$ & $\sci{1.9}{4}$ & $\sci{7.7}{4}$ \\
\PVar{} & 16 & vHPS-closed & 71 & 934 & $\sci{1.5}{4}$ & $\sci{6.2}{4}$ \\
\PVar{} & 16 & vHPS-lifted & 92 & $\sci{1.3}{3}$ & $\sci{2.1}{4}$ & $\sci{8.3}{4}$ \\
\bottomrule
\end{tabular}
\caption{Spectral condition number of the skeleton matrix $\mtx{A}_{\rm int}$.}
\label{tab:num_cond}
\end{table}

The condition number grows by a factor of $4.0$ with every doubling of $m$, that is, like $h^{-2}$, as for
a second-order elliptic operator on the patch grid. It grows about linearly in $p$: on $8\times8$ leaves for
\PLap{} it is $126$, $354$, $903$ and $1520$ at $p=4$, $8$, $16$ and $24$ for the closed-edge method, and $140$,
$428$, $1210$ and $2220$ for the lifted method. The lifted method is $1.2$ to $1.5$ times worse conditioned
than the closed-edge method. Diagonal scaling of the matrix changes these numbers by less than $30$ percent.

\subsection{Collocation leaf against Galerkin leaf}
\label{sec:num_galerkin}
Section~\ref{sec:sem} observes that the closed-edge method differs from a statically condensed spectral
element method only in how the interior of a patch is resolved. We compare the two by replacing the
collocation extension and the collocation particular solution of a leaf by their Galerkin counterparts,
computed from the same energy matrix, in both variational methods. Over all runs with errors above
$10^{-11}$, the median ratio of the errors of the Galerkin and the collocation leaf is $1.00$ for the lifted
method, in the solution and in the gradient. For the closed-edge method it is $0.77$ in the solution and $1.37$
in the gradient: the Galerkin leaf is somewhat more accurate in the solution and less accurate in the
gradient. The number of unknowns per wavelength needed on \PHelm{} is the same for the two leaves in seven of ten
cases and differs by one to three leaves per side in the other three. The Galerkin leaf lowers the condition number of the skeleton matrix by
$7$ to $18$ percent for the closed-edge method and by less than $4$ percent for the lifted method. The two
leaves thus give similar accuracy and conditioning in these tests. The collocation leaf keeps the leaf computation of classical HPS
and gives the local solution operator directly in nodal form.

\subsection{The sparse direct solver in full}
\label{sec:num_sparse}

For the two variational methods the skeleton system can also be assembled as a sparse matrix and solved with
a general sparse direct solver; the leaf computations are the same in both cases. Table~\ref{tab:num_sparse}
compares, for the closed-edge method, the merge stage of the hierarchical solver with the factorization
of the same skeleton matrix by \textsc{Matlab}'s sparse solvers: backslash with its default choices
(CHOLMOD for \PLap{}, MA57 for \PHelm{}), a factorization in the elimination order of the hierarchical solver (Cholesky
for \PLap{}; backslash with the automatic reordering switched off for \PHelm{}), and UMFPACK. The lifted method gives the
same picture. The classical methods have no sparse path in our code.

\begin{table}[H]
\centering\small
\begin{tabular}{lrrrcccc}
\toprule
Problem & $p$ & $m$ & $N$ & Hierarchical & Backslash & Hierarchical order & UMFPACK \\
\midrule
\PLap{} & 12 & 128 & $2\,362\,369$ & 8.8 / 3.0 & 2.1 / 3.8 & 2.7 / 6.1 & 9.9 / 8.3 \\
\PLap{} & 12 & 256 & $9\,443\,329$ & 61.7 / 10.5 & 9.9 / 13.5 & 14.4 / 24.5 & 53.6 / 34.6 \\
\PLap{} & 20 & 128 & $6\,558\,721$ & 20.6 / 8.5 & 5.9 / 10.7 & 8.2 / 17.2 & 31.5 / 23.4 \\
\PLap{} & 20 & 256 & $26\,224\,641$ & 158.7 / 33.4 & (43) & (72) & (102) \\
\midrule
\PHelm{} & 12 & 128 & $2\,362\,369$ & 13.1 / 3.1 & 6.5 / 4.9 & 5.3 / 5.3 & 10.1 / 8.3 \\
\PHelm{} & 12 & 256 & $9\,443\,329$ & 110.3 / 10.7 & 32.7 / 18.2 & 28.3 / 19.8 & 53.0 / 34.6 \\
\PHelm{} & 20 & 128 & $6\,558\,721$ & 32.3 / 8.7 & 18.9 / 13.8 & 16.5 / 14.9 & 31.5 / 23.3 \\
\PHelm{} & 20 & 256 & $26\,224\,641$ & 254.0 / 33.9 & (55) & (60) & (102) \\
\bottomrule
\end{tabular}
\caption{vHPS-closed: time in seconds of the merges or of the sparse factorization / peak memory of the
process in GB. A value in brackets is the extrapolated peak memory of a case that was not run because it
had an estimated peak above $40$ GB. \PHelm{} is at $\Nlam=20$.}
\label{tab:num_sparse}
\end{table}

On the coercive problem, backslash factors the skeleton matrix $3.5$ to $6$ times faster than our merge stage;
on the Helmholtz problem the best sparse variant is $2$ to $4$ times faster. On \PHelm{}, backslash and the
factorization in the hierarchical order are as accurate as the hierarchical solver, while UMFPACK and
\textsc{Matlab}'s \texttt{ldl} with its own ordering are up to $65$ times less accurate. The hierarchical solver has the lowest measured peak memory: on
$256\times256$ leaves at $p=20$ it fits in $34$ GB, while every sparse variant was estimated to require $43$ GB or more. The
elimination order of the hierarchical solver produced the least fill of the orders tried on \PLap{}. Our merge
stage is written for clarity, in dense \textsc{Matlab} code, and has not been tuned; the comparison shows what
a general sparse solver achieves on the same system, not a limit of the hierarchical solver.

\subsection{Timings on all meshes}
\label{sec:num_timings}
Table~\ref{tab:num_time} reports the build time for problem \PMedium{} on meshes from $32\times32$ to $256\times256$
leaves, and Table~\ref{tab:num_solve} the solve time and the storage on the finest mesh. Each time is the
fastest of several repetitions (five up to $m=64$, three at $m=128$, two at $m=256$), which agree within $1$
to $8$ percent.

\begin{table}[H]
\centering\small
\begin{tabular}{rrrcccccc}
\toprule
$p$ & $m$ & $N$ & HPS-Cheb & HPS-Leg & vHPS-closed & vHPS-lifted & closed / Cheb & lifted / Cheb \\
\midrule
12 & 32 & 148\,225 & 0.70 & 0.73 & 1.11 & 1.02 & 1.59 & 1.47 \\
12 & 64 & 591\,361 & 3.00 & 3.16 & 4.90 & 4.64 & 1.64 & 1.55 \\
12 & 128 & 2\,362\,369 & 13.9 & 14.3 & 24.9 & 22.6 & 1.79 & 1.62 \\
12 & 256 & 9\,443\,329 & 68.2 & 82.0 & 167.0 & 159.4 & 2.45 & 2.34 \\
20 & 32 & 410\,881 & 3.07 & 3.48 & 5.33 & 5.65 & 1.74 & 1.84 \\
20 & 64 & 1\,640\,961 & 13.8 & 14.2 & 22.6 & 22.6 & 1.64 & 1.65 \\
20 & 128 & 6\,558\,721 & 60.9 & 62.4 & 92.2 & 102.3 & 1.51 & 1.68 \\
20 & 256 & 26\,224\,641 & 401.2 & 395.6 & 584.7 & 742.2 & 1.46 & 1.85 \\
\bottomrule
\end{tabular}
\caption{Build time in seconds for problem \PMedium{}, and its ratio to the build time of HPS-Cheb.}
\label{tab:num_time}
\end{table}

\begin{table}[H]
\centering
\begin{tabular}{rlcccc}
\toprule
$p$ & & HPS-Cheb & HPS-Leg & vHPS-closed & vHPS-lifted \\
\midrule
12 & solve time (s) & 0.80 & 0.68 & 0.84 & 0.71 \\
12 & storage (GiB) & 6.30 & 6.30 & 7.11 & 6.30 \\
20 & solve time (s) & 1.72 & 1.67 & 1.75 & 1.63 \\
20 & storage (GiB) & 23.97 & 23.97 & 25.65 & 23.97 \\
\bottomrule
\end{tabular}
\caption{Solve time and storage of the retained operators on $256\times256$ leaves, problem \PMedium{}. The total
numbers of points are $N=9\,443\,329$ at $p=12$ and $N=26\,224\,641$ at $p=20$.}
\label{tab:num_solve}
\end{table}

\subsection{Corner singularities on the mapped domain}
\label{sec:num_mapcorners}
On the mapped domain of \PMapLap{} and \PMapHelm{} the corners at the top are not right angles. We solve two problems there
with boundary data that are not the trace of a smooth solution: \PMapCorner{}a, $-\Delta u-\kappa^2u=0$ with $\kappa=8$
and $u=1$ on the boundary, and \PMapCorner{}b, $-\Delta u=0$ with $u=X^2$ on the boundary, for $p=8$ and $16$ on meshes of
$4\times4$ to $32\times32$ leaves, against references at $p=24$ on $64\times64$ leaves. All four methods converge
at the same reduced rates: $2.1$ to $2.7$ in $L^2$, $1.2$ in energy and in the maximum norm, and $0.2$ to $0.4$ in
the gradient, which is consistent with a corner singularity $r^{a}$ with $a\approx1.2$. The errors at all
points agree to two digits for the four methods, for example a relative maximum error of $\sci{2.3}{-5}$ for
\PMapCorner{}a at $p=16$ on $32\times32$ leaves ($N=263\,169$). Away from the corners the closed-edge method is again the
most accurate, together with the lifted method at $p=16$, by a factor of about $2$ in the maximum norm against
the better classical method.

\begin{table}[H]
\centering\small
\setlength{\tabcolsep}{2.25pt}
\begin{tabular}{lrrcccc}
\toprule
Problem & $p$ & $N$ & HPS-Cheb & HPS-Leg & vHPS-closed & vHPS-lifted \\
\midrule
\PMapCorner{}a & 8 & 66\,049 & $\sci{1.3}{-4}$ / $\sci{2.9}{-6}$ & $\sci{1.3}{-4}$ / $\sci{7.2}{-6}$ & $\sci{1.3}{-4}$ / $\sci{1.7}{-6}$ & $\sci{1.3}{-4}$ / $\sci{1.9}{-6}$ \\
\PMapCorner{}a & 16 & 263\,169 & $\sci{2.3}{-5}$ / $\sci{1.2}{-7}$ & $\sci{2.3}{-5}$ / $\sci{1.8}{-7}$ & $\sci{2.3}{-5}$ / $\sci{8.9}{-8}$ & $\sci{2.3}{-5}$ / $\sci{8.9}{-8}$ \\
\PMapCorner{}b & 8 & 66\,049 & $\sci{1.8}{-5}$ / $\sci{3.5}{-7}$ & $\sci{1.8}{-5}$ / $\sci{8.7}{-7}$ & $\sci{1.8}{-5}$ / $\sci{2.1}{-7}$ & $\sci{1.8}{-5}$ / $\sci{2.3}{-7}$ \\
\PMapCorner{}b & 16 & 263\,169 & $\sci{3.2}{-6}$ / $\sci{1.5}{-8}$ & $\sci{3.2}{-6}$ / $\sci{2.2}{-8}$ & $\sci{3.2}{-6}$ / $\sci{1.1}{-8}$ & $\sci{3.2}{-6}$ / $\sci{1.1}{-8}$ \\
\bottomrule
\end{tabular}
\caption{Corner singularities on the mapped domain, $32\times32$ leaves: relative maximum error at all sample
points / at the sample points at distance more than $0.1$, in reference coordinates, from the corners.}
\label{tab:num_mapcorners}
\end{table}

\end{document}